\documentclass[pdflatex,sn-mathphys-num]{sn-jnl}

\usepackage{graphicx}%
\usepackage{multirow}%
\usepackage{amsmath,amssymb,amsfonts}%
\usepackage{amsthm}%
\usepackage{mathrsfs}%
\usepackage[title]{appendix}%
\usepackage{xcolor}%
\usepackage{textcomp}%
\usepackage{manyfoot}%
\usepackage{booktabs}%
\usepackage{lmodern}
\usepackage{algorithm}%
\usepackage{algorithmicx}%
\usepackage{algpseudocode}%
\usepackage{listings}%
\usepackage{stmaryrd}

\newtheorem{theorem}{Theorem}[section]
\newtheorem{definition}[theorem]{Definition}
\newtheorem{lemma}[theorem]{Lemma}
\newtheorem{corollary}[theorem]{Corollary}
\newtheorem{proposition}[theorem]{Proposition}
\newtheorem{remark}[theorem]{Remark}

\begin{document}

\title[Non-genericity of mean curvature flow singularities modeled on area-minimizing quadratic cones]{Non-genericity of mean curvature flow singularities modeled on area-minimizing quadratic cones}


\author*[1]{\fnm{Junyoung} \sur{Park}}\email{jp2453@math.rutgers.edu}

\affil*[1]{\orgdiv{Department of Mathematics}, \orgname{Rutgers University}, \orgaddress{\street{110 Frelinghuysen
Road}, \city{Piscataway}, \postcode{08854-8019}, \state{NJ}, \country{USA}}}


\abstract{We show that the multiplicity one area-minimizing quadratic cones do not arise as a singularity model for mean curvature flow of generic closed hypersurface in all dimensions. This is a consequence of our second main result which classifies `one-sided' ancient unit-regular integral Brakke flows asymptotic to an area-minimizing quadratic cone $\Sigma$ at spacetime infinity.}




\maketitle
\tableofcontents
\section{Introduction}
A smooth one-parameter family of hypersurfaces $\mathcal{M} = (M_t)_{t \in I}$ moves by mean curvature if the normal velocity is equal to the mean curvature, i.e.,
\begin{equation*}
    (\partial_tx_t)^{\perp} = \Vec{H}(x_t) = -H_t\nu _t.
\end{equation*}
Heuristically, mean curvature flow is a heat equation acting on hypersurfaces; hence, the surface will improve its regularity and geometry as it evolves forward in time. However, due to the nonlinearity of the equation, the flow is bound to develop singularities in finite time and cannot be continued further in the smooth setting in many important cases such as the evolution of closed embedded hypersurfaces. In order to overcome this issue, several notions of flowing through singularities have been constructed, most notably Brakke flows and level set flows which are weak solutions of mean curvature flow \cite{brakke2015motion, evans1991motion, chen1999uniqueness, ilmanen1994elliptic}, and mean curvature flow with surgery \cite{huisken2009mean, brendle2016mean, haslhoferklener}. A natural question is if these flows through singularities are unique and how one relates to the other. It turns out that a key step towards resolving these fundamental questions is obtaining a precise understanding of singularity formation. \\

A common way to studying the singularity formation is to run a blowup analysis. For a given flow $\mathcal{M} = (M_t)_{t \in I}$ and a singular point $X_0 = (x_0, t_0) \in \textup{sing}(\mathcal{M}) $, one can choose a sequence of scales $\lambda_i \to 0$ and define a sequence of flows
\begin{equation}\label{definition of dilation}
    \mathcal{M}^i = \mathcal{D}_{\lambda_i}(\mathcal{M} - X_0) = (\lambda_i^{-1}(M_{t_0 + \lambda_i^2t} - x_0))_{t \in \lambda_i^{-2}(I - t_0)},
\end{equation}
which is obtained by recentering the flow at $X_0$ and parabolically dilating by $\lambda_i^{-1}$. Then by compactness theorems for flows (e.g. \cite{ilmanen1994elliptic}), one can obtain a subsequential limit flow. Moreover, by Huisken's monotonicity formula \cite{huisken1990asymptotic, ilmanen2026lectures}, the limit flow $\mathcal{M}^{\infty}\lfloor \{t < 0\} = (M^{\infty}_t)_{t \in (-\infty, 0)}$ is a self-shrinking flow, i.e.,
\begin{equation*}
    M^{\infty}_t = \sqrt{-t}M^{\infty}_{-1} \text{ for }t < 0.
\end{equation*}
Such flow is called the tangent flow of $\mathcal{M}$ at $X_0$. In principle, it is a first order approximation of the original flow at the singular point; hence, it provides a finer information of the flow near the singular point. Understanding the tangent flow is often the first step towards singularity analysis.\\

Singularities of mean curvature flow are by now well understood in several special cases. In the one dimensional case, Gage-Hamilton and Grayson \cite{gage1986heat, grayson1987heat} showed that an embedded closed curve always shrinks down to a round point in finite time. In higher dimensions, Huisken \cite{huisken1984flow} showed that closed convex hypersurfaces shrink to a round point in finite time. In the mean convex case, the singularities are all modeled on multiplicity one shrinking spheres or cylinders \cite{huisken1999mean, huisken2009mean, white2000size, white2003nature, white2015subsequent, andrews2012noncollapsing, haslhofer2017mean, haslhoferklener}. By using the finer information on singularity formation, one can further deduce uniqueness of weak solutions and relations between various notions of flows through singularities. \\

When we move away from these special cases, things become much more complicated as there could be various exotic singularities. Indeed, one can construct infinitely many geometrically distinct self-shrinkers even in $\mathbf{R}^3$ (see for instance \cite{angenent1992shrinking, 10.1215/00127094-2795108, buzano2025noncompact, ketover2016self}). As a consequence, flows can exhibit pathological behaviors when flowing through these types of complicated singularities. For instance, there can be more than one flows through singularities, i.e., the level set flow can fatten, or flows can undergo unexpected topological changes such as the increase of genus \cite{angenent2002fattening, lee2024closed, hoffman2026expanders, chen2026genus}. These examples suggest that studying all possible singularities might not be feasible, and one should instead focus on the generic singularities to mean curvature flow.\\

A well-known conjecture in this direction is due to Huisken (Problem N in \cite{ilmanen1994elliptic}). The conjecture asserts that generic mean curvature flow only encounters spherical or cylindrical singularities. Combining with extensive recent work concerning local geometry near cylindrical singularities (see for instance \cite{colding2016singular,  choi2022ancientlowentropy,ancientasymptotical,Sun2025-ek,Sun2025-jy, bamler2025pde, bamler2025classification, szekelyhidi2026nondegenerate,Choi2026-tm,DanielsHolgateHershkovitsSzekelyhidi2026Generic}), the conjecture would imply that generic mean curvature flows have much better uniqueness and partial regularity properties compared to arbitrary flows. \\

There has been many progress towards this conjecture. The first breakthrough is due to Colding-Minicozzi \cite{coldingminicozzi}. They showed that only the sphere and cylinders are entropy stable self-shrinkers, which provides strong evidence that the conjecture is true. In the case of surfaces in $\mathbf{R}^3$, a series of works of Chodosh-Choi-Mantoulidis-Schulze \cite{Chodosh2024-qv,Chodosh2023-yl} together with the resolution of the multiplicity one conjecture by Bamler-Kleiner \cite{bamler2023multiplicity} imply that one can avoid any nonspherical or noncylindrical singularities by slightly perturbing the initial data. There are analogous results in higher dimensions under the assumption that the entropy of the initial data is sufficiently small \cite{10.1215/00127094-2023-0034, chodosh2025mean}. There are also results of similar flavor showing that one can perturb away from certain types of non-generic singularities \cite{sun2021initial, SunXue2025Generic}. \\

There is a special class of non-generic singularity models, namely the non-flat minimal cones. Although it is unknown whether every non-flat minimal cone can arise as a singularity model of a closed embedded mean curvature flow, by the work of Vel\'azquez \cite{velazquez1994curvature} and Liu \cite{liu2024blow}, all area-minimizing quadratic cones indeed arise as singularity models of closed embedded flows. As such, one must first deal with at least this special class of minimal cones in order to obtain Huisken's conjecture for mean curvature flow with generic initial data in high dimensions. In \cite{chodosh2025mean}, the entropy bound was chosen so that there are no non-flat minimal cones with entropy less than the prescribed bound. One main goal of this paper is to deal with these minimal quadratic cone singularities without an entropy bound. \\

We first set up some notation and definitions needed to state the main results of this paper. We first recall the definition of entropy.
\begin{definition}[Colding-Minicozzi entropy, \cite{coldingminicozzi}]\label{definition of entropy}The entropy of $M^d \subset \mathbf{R}^{d+1}$ is defined as
\begin{equation*}
    \lambda(M) := \sup_{x_0 \in \mathbf{R}^{d+1}, \\ t_0 > 0}\int_{M^d}\frac{1}{(4\pi t_0)^{d/2}}e^{-\frac{|x - x_0|^2}{4t_0}}d\mathcal{H}^d(x).
\end{equation*}
\end{definition}
We now define the area-minimizing quadratic cones.
\begin{definition}[Minimal quadratic cones]\label{definition of dimension and quadratic cone}
For $n,m \geq 2$, we define $\Sigma = \Sigma_{n,m}$ to be the $O(n) \times O(m)$-symmetric area-minimizing quadratic cone defined by
\begin{equation*}
    \Sigma_{n,m} := \{(x,y) \in \mathbf{R}^n\times \mathbf{R}^m\ | \ (m-1)|x|^2 = (n-1)|y|^2\}.
\end{equation*}
 We also define $d = n+m-1$ to be the dimension of $\Sigma$.
\end{definition}
\begin{remark}\label{remark on entropy bound of the quadratic cone}
    By the area-minimizing assumption, either $n,m \geq 2, \ n+m \geq 9$ or $(n,m) = (3,5), (4,4), (5,3)$. Also, by Appendix A in \cite{bernstein2025lower}, the minimal quadratic cones in Definition \ref{definition of dimension and quadratic cone} has entropy
    \begin{equation*}
         \lambda(\Sigma_{n,m}) = \frac{\sigma_{n-1}\sigma_{m-1}}{\sigma_{n+m-2}}(\frac{n-1}{n+m-2})^{\frac{n-1}{2}}(\frac{m-1}{n+m-2})^{\frac{m-1}{2}}.
    \end{equation*}
    In particular, every area-minimizing quadratic cone satisfies $\lambda(\Sigma) < 2$.
\end{remark}
We now setup notations for parabolic ball and singular sets of mean curvature flow.
\begin{definition}[Parabolic distance and ball]\label{definition of parabolic balls} 
    For each $X = (x,t), X' = (x',t') \in \mathbf{R}^{d+1}\times \mathbf{R}$, we define the parabolic distance between $X$ and $X'$ by
    \begin{equation*}
        |X - X'| := \max \{ |x - x'|, \sqrt{|t - t'|}\}.
    \end{equation*}
    For each $r > 0$, we define the parabolic ball of radius $r$ centered at $X$ to be
    \begin{equation*}
        P_r(X) := \{X'\ | \ |X - X'| <r\} = B_r(x)\times (t- r^2, t+r^2).
    \end{equation*}
\end{definition}
\begin{definition}[Regular/singular points]\label{defintion of regular/singular/conesingualr points}
    Let $\mathcal{M}$ be an integral $d$-Brakke flow in $\mathbf{R}^{d+1}$ with support $\textup{supp}\mathcal{M}$. Then 
    \begin{enumerate}
        \item $X \in \textup{reg}\mathcal{M}$ if there exists $r> 0$ so that $\mathcal{M}\lfloor P_r(X)$ is a smooth, multiplicity one mean curvature flow.
        \item The set of all singular points is given by $\textup{sing}\mathcal{M} := \textup{supp}\mathcal{M}\setminus \textup{reg}\mathcal{M}$.
        \item For a given area-minimizing quadratic cone $\Sigma$ (see Definition \ref{definition of dimension and quadratic cone}), we define $$\textup{sing}_{\Sigma}\mathcal{M} := \{X \in \textup{sing}\mathcal{M}\ | \ \text{ One tangent flow at $X$ is given by $\mathcal{M}^{\Sigma}$}\},$$
        where $\mathcal{M}^{\Sigma} = (\Sigma)_{t \in \mathbf{R}}$ is the static flow corresponding to multiplicity one $\Sigma$. We also define
        $$\textup{sing}_{cone}\mathcal{M} = \bigcup_{\Sigma}\textup{sing}_{\Sigma}\mathcal{M}.$$
    \end{enumerate}
\end{definition}
We now define the class of weak mean curvature flows starting from a smooth closed embedded hypersurface $M^d \subset \mathbf{R}^{d+1}$ that we will be working with. We follow the setting in \cite{chodosh2025mean}.
\begin{definition}[c.f. Definition 1.12 in \cite{chodosh2025mean}]\label{definition of good brakke flows}
Fix any closed embedded hypersurface
$M^d \subset \mathbb{R}^{d+1}$.
\begin{enumerate}
    \item[(a)]
 Let $\hat{\mathfrak{F}}(M)$ denote the set of all integral
    Brakke flows $\mathcal{M}$ that are unit-regular cyclic
    with initial data
    \[
        \mathcal{M}(0)=\mathcal{H}^d\lfloor M.
    \]

    \item[(b)]
 $\mathfrak{F}(M)$ is a set of all
    $\mathcal{M} \in \hat{\mathfrak{F}}(M)$ with the following property: there are closed embedded
    hypersurfaces $M_i\subset\mathbb{R}^{d+1}$ and flows
    $\mathcal{M}_i\in\hat{\mathfrak{F}}(M_i)$ satisfying
    \[
        M_i\cap M=\varnothing,
        \qquad
        M_i\xrightarrow{C^\infty}M,
        \qquad
        \mathcal{M}_i\rightharpoonup\mathcal{M}.
    \]
\end{enumerate}
It is known that $\mathfrak{F}(M)\neq \emptyset$ by \cite{ilmanen1993level, 10.1215/00127094-2009-019} (see also \cite{hershkovits2020nonfattening}).
\end{definition}

We now present our first main theorem on the non-genericity of singularities modeled on the area-minimizing quadratic cones.
\begin{theorem}\label{main theorem1 : nongenericity of minimal quadratic cone}
    Let $M^d \subset \mathbf{R}^{d+1}$ be a smooth closed embedded hypersurface. Then there exist arbitrary small $C^{\infty}$ graphs $M'$ over $M$ so that $\textup{sing}_{cone}(\mathcal{M')} = \emptyset$ for any $\mathcal{M}' \in \mathfrak{F}(M')$. In other words, any `reasonable' flows coming out of the perturbed initial data $M'$ do not encounter singularities modeled on the multiplicity one area-minimizing quadratic cones.
\end{theorem}
\begin{remark}
    By Remark \ref{remark on entropy bound of the quadratic cone}, this result is trivial when $d < 7$ since there are no area-minimizing quadratic cones in low dimensions.  
\end{remark}
The proof of Theorem \ref{main theorem1 : nongenericity of minimal quadratic cone} combines the arguments in \cite{Chodosh2024Improved, chodosh2025mean} with our second main result which classifies low entropy ancient flows that `lies on one side' of the minimal cone $\Sigma$.\\

Ancient flows are flows that are defined for all negative times. These flows play an important role in singularity analysis since they naturally arise as general blowup limits. For instance, tangent flows at a given singular point are prominent examples of blowup limits. However, it is often important to consider all possible blowup limits at a given singular point since tangent flows themselves often provide limited information. As such, the classification of ancient solutions has been one of the main tasks in the study of mean curvature flow and there has been numerous progress in this direction by many different authors (see for instance \cite{daskalopoulos2010classification, bourni2019convex, huisken2015convex, LangfordLynch2020, haslhofer2015uniqueness, haslhofer2016ancient, angenent2019unique, angenent2020uniqueness, BrendleChoi2021, choi2022ancientlowentropy, choi2022bubblesheet, DuZhu2025, bamler2025pde, bamler2025classification, choi2026classification}).\\

In our current setting where we are interested in singularities modeled on the area-minimizing quadratic cones, a reasonable class of ancient flows to study are those that are asymptotic to $\Sigma$ at spacetime infinity. 
\begin{definition}[Asymptotic to $\Sigma$ at infinity]\label{definition of asymptotic to cone at infinity}
 Let $\mathcal{M}= (\mu_t)_{t \in (-\infty, 0)}$ be an ancient unit-regular integral Brakke flow. Then $\mathcal{M}$ is asymptotic to $\Sigma$ at infinity if for \textit{any} sequence of scales $\lambda_i \to \infty$, we have
 \begin{equation*}
     \mathcal{M}^i := \mathcal{D}_{\lambda_i}\mathcal{M} = (\lambda_i^{-1}\mu_{\lambda_i^2t})_{t <0} \to \mathcal{M}^{\Sigma}\lfloor{\{t < 0\}}
 \end{equation*}
 as integral Brakke flows.
\end{definition}
It turns out that we can classify all ancient unit-regular integral Brakke flows $\mathcal{M}$ that are  asymptotic to $\Sigma$ at infinity and `lie on one side of $\Sigma$'. 
\begin{definition}[c.f. Definition 2.9 in \cite{chodosh2025mean}]\label{definition of smoothly crossing}
Let $\mathcal{M}, \mathcal{M}'$ be two integral d-Brakke flows in $\mathbf{R}^{d+1}$. We say that $\mathcal{M}$ and $\mathcal{M}'$ cross smoothly at $X = (x,t) \in \textup{reg}\mathcal{M}\cap \textup{reg}\mathcal{M}'$ if there exists $r > 0$ so that $\mathcal{M}\lfloor P_r(X)$, $\mathcal{M}'\lfloor P_r(X)$ are equal to smooth connected multiplicity one flows $\Gamma_s, \Gamma'_s$ so that $\Gamma_t$ has points on both sides of $\Gamma'_t$ in any small neighborhood of $x$. We say that $\mathcal{M}$, $\mathcal{M}'$ do not cross smoothly if no such $X$ exists. 
\end{definition}
\begin{remark}\label{not smooth crossing preserved under Brake flowlimit }
    By Lemma 2.10 in \cite{chodosh2025mean} or Lemma B.2 in \cite{10.1215/00127094-2023-0034}, the no smooth crossing in Definition \ref{definition of smoothly crossing} is preserved under Brakke flow convergence of sequence of unit-regular integral Brakke flows.
\end{remark}
\begin{remark}\label{genuine one sided}
    No smooth crossing in Definition \ref{definition of smoothly crossing} is weaker than the genuine one-sidedness assumption
    \begin{equation}
        \textup{supp}\mathcal{M} \subset \bigcup_{t\in \mathbf{R}} \overline{\Omega_{*}} \times \{t\} \text{ for some }* = \pm
    \end{equation}
    with $\Omega_*$ being one of the two components of the complement of $\Sigma$ \eqref{complement of cone}. 
    This is because even under the no smooth crossing condition, the two flows can cross through its singular parts.
\end{remark}
\begin{theorem}\label{main theorem2 : classification of ancient flows on one side of cone}
    Let $\mathcal{M} = (\mu_t)_{t \in (-\infty, 0)}$ be an ancient unit-regular integral Brakke flow which is (a) asymptotic to $\Sigma$ at infinity (Definition \ref{definition of asymptotic to cone at infinity}) and is either (b-1) cyclic mod 2 and $\mathcal{M}$, $\mathcal{M}^{\Sigma}\lfloor\{t < 0\}$ do not cross smoothly (Definition \ref{definition of smoothly crossing}) or (b-2) lies on one side of $\Sigma$ (Remark \ref{genuine one sided}). Then, either $\mathcal{M} = \mathcal{M}^{\Sigma}\lfloor \{t < 0\}$ or $\mathcal{M}$ is a static flow corresponding to a multiplicity one Hardt-Simon leaf \cite{hardt1985area}. 
\end{theorem}
\begin{remark}
    Theorem \ref{main theorem2 : classification of ancient flows on one side of cone} can be viewed as a parabolic analog of Hardt-Simon \cite{hardt1985area}.
\end{remark}
\begin{remark}
    Theorem \ref{main theorem2 : classification of ancient flows on one side of cone} is a substantial improvement to the author's previous classification result \cite{park2026ancient} where the author proved similar classification for smooth one-sided mean convex ancient mean curvature flows asymptotic to $\Sigma$ at infinity. In the present work, we are able to remove (i) smoothness assumption, (ii) dimension lower bound, and (iii) mean convexity assumption. Another feature of Theorem \ref{main theorem2 : classification of ancient flows on one side of cone} is that it applies to flows that do not cross $\mathcal{M}^{\Sigma}$ smoothly. This weakened form of one-sidedness assumption turns out to be more suitable for our application purposes. 
\end{remark}
An important observation which connects Theorem \ref{main theorem1 : nongenericity of minimal quadratic cone} and Theorem \ref{main theorem2 : classification of ancient flows on one side of cone} is that being asymptotic to $\Sigma$ at infinity can actually be deduced from an explicit entropy upper bound. 
\begin{corollary}\label{corollary : classification of low entropy one sided flow}
Let $\mathcal{M} = (\mu_t)_{t \in (-\infty, 0)}$ be an ancient unit-regular integral $d$-Brakke flow in $\mathbf{R}^{d+1}$. Suppose that $\mathcal{M}$ satisfies either one of the following assumptions:
\begin{itemize}
    \item $\mathcal{M}$ is cyclic, do not cross $\mathcal{M}^{\Sigma}\lfloor\{t < 0\}$ smoothly, and has entropy $<2$. 
    \item $\mathcal{M}$ lies on one side of $\Sigma$ and has entropy $<2\lambda(\Sigma)$.
\end{itemize}
Then, either $\mathcal{M} = \mathcal{M}^{\Sigma}\lfloor \{t < 0\}$ or $\mathcal{M}$ is a static flow corresponding to a multiplicity one Hardt-Simon leaf. 
\end{corollary}
We now briefly explain the key ideas of the proofs of the main theorems. Proof of Theorem \ref{main theorem2 : classification of ancient flows on one side of cone} follows the main strategies in \cite{park2026ancient}, with several extra modifications in establishing intermediate steps to deal with the a priori broader class of flows. We use the inner self-shrinkers constructed in \cite{park2026ancient} to recover two primary analytical tools in \cite{park2026ancient}, namely the graphical radius estimate (Proposition \ref{graphical radius estimate}) and the inner-outer estimate (Proposition \ref{inner-outer estimate}). \\

The graphical radius estimate in \cite{park2026ancient} optimally estimates the size of the domain in $\Sigma$ on which the given time slice can be written as a smooth normal graph. In \cite{park2026ancient}, this estimate relies on a new form of pseudolocality theorem (Proposition 3.4 in \cite{park2026ancient}) which in turn relies on genuine one-sidedness assumption. In the present paper, we recover the same pseudolocality theorem without the one-sidedness assumption (Theorem \ref{pseudolocality for brakke flows near cones}). This relies on the characterization of $\Sigma$ as a unique $F$-functional minimizer among all perturbations supported in a sufficiently small ball.\\

The inner-outer estimate (Proposition \ref{inner-outer estimate}) is an inverse Poincar\'e type inequality that was initially used in \cite{angenent2019unique} to control the error terms coming from a cutoff function in the study of asymptotically cylindrical ancient flows. In \cite{park2026ancient}, the author was able to prove an analogous inequality that was again used to control the same type of error terms. The proof uses the inner self-shrinker foliation constructed in \cite{park2026ancient} to run a calibration argument. In our case, the argument does not immediately apply since the time slices are potentially singular. To remedy this, we simply cut out the possibly singular part of the flow and paste in a smooth piece of a Hardt-Simon leaf with the proper size. This process introduces an extra error term, but thanks to the graphical radius estimate, such errors remain small. \\

Once the main analytic tools are established, we choose an appropriate cutoff function and establish the unique asymptotics of the truncated normal graph function as $\tau \to -\infty$ (Proposition \ref{unique asymptotics of flows}). The unique asymptotics is due to the `one-sidedness' condition (either Definition \ref{definition of smoothly crossing} or Remark \ref{genuine one sided}).\\

Once we have the unique asymptotics in the parabolic region, we then control other regions. In the previous work \cite{park2026ancient}, the mean convexity of the flow easily implies that the \textit{unrescaled} flow can be written as a global normal graph over some Hardt-Simon leaf with good behavior at spacetime infinity. In the present setting, we instead use the maximum principle and suitable barriers to propagate the information in the parabolic region to other regions and obtain the same conclusion (Proposition \ref{global graph representation of unrescaled flow}). We then use (generalized version of)  Stolarski's Liouville theorems \cite{stolarski2023existencev} (see also \cite{park2026ancient}) to show that the flow has to be stationary, hence has to be a static flow given by one of the Hardt-Simon leaves. \\

The proof of Theorem \ref{main theorem1 : nongenericity of minimal quadratic cone} closely follows the arguments in \cite{chodosh2025mean, Chodosh2024Improved}. We first consider a family of initial data denoted by $\{M^s\}_{s \in S}$ where $M^0 = M$ and $|s - s'| \approx d(M^s, M^{s'})$. We then consider the collection of all `reasonable' flows coming out of any one of the initial data (see Definition \ref{definition of good brakke flows}), and collect all possible singular points of any one of these flows that are modeled on the area-minimizing quadratic cones. If we denote the collection by $\textup{sing}_{cone}(S)$, then by using Corollary \ref{corollary : classification of low entropy one sided flow} together with a blowup argument, we can show that
\begin{equation}\label{key dimension bound of bad spacetime set}
    \textup{dim}_H^{par}(\textup{Sing}_{cone}(S)) \le 2,
\end{equation}
i.e., the set of all `bad' spacetime points has parabolic Hausdorff dimension at most 2 (Proposition \ref{Hausdorff dimension estimate of singcone}). Note that this dimension upper bound would be immediate from White's stratification result \cite{White1997StratificationOM} if one is dealing with a single flow. The key improvement here is that the same dimension bound holds even after considering uncountably many flows at once. We then consider the map
\begin{equation*}
    \textup{Sing}_{cone}(S) \ni X \to s(X) \in S
\end{equation*}
so that we can find some $\mathcal{M} \in \mathfrak{F}(M^{s(X)})$ with $X \in \textup{sing}_{cone}(\mathcal{M})$. Note that this map is well defined due to the avoidance principle. By following some of the arguments in \cite{chodosh2025mean}, we can show that the map $s(X)$ is locally $(2 + \kappa)$-H\"older continuous with $\kappa > 0$ independent of the base-point (Proposition \ref{superquadratic estimate}). Combining with the previously established dimension bound \eqref{key dimension bound of bad spacetime set}, we see that $s(\textup{Sing}_{cone}(S)) \subset S$ has measure zero which immediately implies Theorem \ref{main theorem1 : nongenericity of minimal quadratic cone}. We note that thanks to the dimension bound \eqref{key dimension bound of bad spacetime set}, we can work purely locally when proving the H\"older continuity with one of the points fixed. This is useful since it allows us to bypass the delicate covering arguments in \cite{chodosh2025mean} and deal with the possibility that the set of pairs $(X, \mathcal{M})$ with $X \in \textup{sing}_{cone}(\mathcal{M})$ is not closed under Brakke flow convergence.\\

This paper is organized as follows. In Section \ref{preliminary section}, we collect some further preliminaries that will be used throughout the paper. In Section \ref{unique asymptotics section}, we establish unique asymptotics of the ancient flows in Theorem \ref{main theorem2 : classification of ancient flows on one side of cone} in the parabolic region. In Section \ref{uniqueness section}, we prove Theorem \ref{main theorem2 : classification of ancient flows on one side of cone} and Corollary \ref{corollary : classification of low entropy one sided flow}. Finally in Section \ref{proof of nongenericity section}, we prove Theorem \ref{main theorem1 : nongenericity of minimal quadratic cone}.
\subsection*{Acknowledgment}
The author would like to thank his advisor Nata\v{s}a \v{S}e\v{s}um for her constant support and encouragement. He is grateful to Maxwell Stolarski and Andy Song for the many helpful discussions and pointing out a technical error in the original proof of Theorem \ref{pseudolocality for brakke flows near cones}. He is also grateful to Felix Schulze for the helpful discussion we had during his visit to Rutgers.
\subsection*{AI disclosure}
AI (GPT 6.2) was used for literature review, literature search and proofreading. AI was also used in the development of mathematical ideas and proofs exclusively in the following parts of this paper.
\begin{itemize}
    \item Generalize the Liouville type theorems of \cite{stolarski2023existencev, park2026ancient} to the general case (Lemma \ref{Liouvile type theorems}).
    \item Replace the author's original argument with a slightly simpler proof (Lemma \ref{currents and flat chain mod2}).
    \item Prove a key estimate in Section \ref{uniqueness section} (Lemma \ref{improved decay estimate}, Lemma \ref{unique asymptotics in the outer region}).
\end{itemize}
All AI-generated mathematical arguments have been verified by the author. No AI generated texts are contained in this paper.
\section{Preliminaries}\label{preliminary section}
In this section, we collect some preliminary materials that will be used throughout the rest of the paper. 
\subsection{Basic properties of the area-minimizing quadratic cones}
We first discuss basic properties of the area-minimizing quadratic cones and set up related notation. Details of the results presented here can be found in \cite{huang2025mean, park2026ancient}. 
As in Definition \ref{definition of dimension and quadratic cone}, we set $\Sigma = \Sigma_{n,m}$ to be the $O(n)\times O(m)$-symmetric area-minimizing quadratic cone in $\mathbf{R}^{d+1}$ with $d = n+m-1$. We also consider the complement of $\Sigma$
\begin{equation}\label{complement of cone}
    \mathbf{R}^{d+1} \setminus \Sigma = \Omega_+ \cup \Omega_-,
\end{equation}
where 
$$\Omega_+ := \{(x,y) \in \mathbf{R}^n \times \mathbf{R}^m\ |\ (m-1)|x|^2 < (n-1)|y|^2\}$$
and
$$\Omega_- := \{(x,y) \in \mathbf{R}^n \times \mathbf{R}^m\ |\ (m-1)|x|^2 > (n-1)|y|^2\}.$$
Throughout this paper, we always choose the unit normal vector field on $\Sigma \setminus \{0\}$ denoted by $\nu_{\Sigma}$ so that $\nu_{\Sigma}$ points inward of $\Omega_+$. Moreover, the normal graph of a function $f$ defined in $\mathcal{D}\subset \Sigma \setminus \{0\}$ is given by $\{ x + f(x) \nu_{\Sigma}(x) \ | \ x \in \mathcal{D} \}.$\\

Hardt-Simon \cite{hardt1985area} showed that there exist two complete smooth minimal hypersurfaces $\Sigma^+_1 \subset \Omega_+$ and $\Sigma^-_1 \subset \Omega_-$ that are unique up to dilation. For each $c > 0$, we define
\begin{equation}\label{definition of Hardt-Simon leaf}
    \Sigma^+_c := c\Sigma^+_1, \ \Sigma^-_c := c\Sigma^-_1,
\end{equation}
which are called Hardt-Simon leaves since the collection of all these minimal hypersurfaces foliate $\mathbf{R}^{d+1} \setminus \Sigma$. \\

The leaves are also $O(n)\times O(m)$-symmetric and can be written as normal graphs over the cone outside a compact set. If we denote $\psi^+_1 (\psi^-_1)$ to be the normal graph function of $\Sigma^+_1 (\Sigma^-_1)$ over $\Sigma$ outside some fixed ball, then we can find constants $C^+ > 0\ (C^- < 0)$ so that 
\begin{equation}\label{asymptotic behavior of hardtsimon leaf}
    \|\nabla^k\psi^*_1(x) - \nabla^k(C^*|x|^{\alpha}) \|=   O(|x|^{\alpha -k- \delta}) \text{ for }*= \pm \text{ as }|x| \to \infty
\end{equation}
for each $k = 0,1,2,...$ with 
\begin{equation}\label{definition of alpha}
   \alpha = \alpha(d) =  \frac{-(d-2) + \sqrt{d^2 - 8d+8}}{2} \in [-2, -1), \ d = n+m-1
\end{equation}
and some fixed $\delta > 0$. \\

Since $\Sigma$ is a minimal cone, it can also be viewed as a self-shrinker (Definition \ref{definition of F functional and F stationary varifold}). Therefore, one can consider the linearized rescaled mean curvature operator at $\Sigma$. For each $u \in C^{\infty}(\mathcal{D})$ with $\mathcal{D} \subset \Sigma \setminus \{0\}$, the linearized rescaled mean curvature operator is given by
    \begin{equation}\label{linearzed RMCF at cone}
        Lu := \Delta u - \frac{1}{2}\langle x, \nabla u \rangle + (\frac{1}{2} + \frac{d-1}{|x|^2})u,
    \end{equation}
    where $x \in \mathcal{D} \subset \Sigma$ and  $\Delta$, $\nabla$ denote the Laplacian and covariant derivative with respect to the induced metric on $\Sigma$. Since $\Sigma$ is strictly stable, the operator $L$ is symmetric and coercive in the Gaussian weighted $L^2$ space defined by
     \begin{equation}\label{Gaussian weighted Lw space definition}
        L^2_{w} := \overline{C_c^{\infty}(\Sigma \setminus \{0\})}^{\|\cdot \|_{L^2_{w}}},
    \end{equation}
    where the norm is given by the inner product
    \begin{equation*}
        \langle f, g \rangle_{L^2_{w}} := \int_{\Sigma}f(x)g(x)e^{-\frac{|x|^2}{4}}d\mathcal{H}^{d}(x).
    \end{equation*}
By standard elliptic theory, the space $L^2_w$ admits a spectral decomposition into eigenfunctions of the Friedrichs extension of $L$ satisfying $L\varphi = \lambda \varphi.$
By explicit computation, the first eigenvalue and eigenfunction pair of $L$ is given by 
\begin{equation}\label{first eigenvalue eigenfucntion pair}
    (\frac{1 - \alpha}{2},  |x|^{\alpha}). 
\end{equation}

We now define several domains and norms that we will be using frequently.
\begin{definition}[c.f. Definition 2.7 in \cite{park2026ancient}]\label{definiton of conical domain}
     For each $0 < r < L \leq \infty$, we define
    \begin{equation*}
        \Sigma_{r, L} := \Sigma 
        \cap (B_L(0) \setminus B_r(0)).
    \end{equation*}
    Here, $B_r(0)$ is an open ball in $\mathbf{R}^{d+1}$ of radius $r > 0$ centered at the origin. 
\end{definition}
\begin{definition}[c.f. Definition 2.8 in \cite{park2026ancient}]\label{Weighted Ck norms}
    For any $0 < r < R \leq \infty$, $u \in C^k(\Sigma_{r, R})$, the weighted $C^k$ seminorm is defined by
    \begin{equation}\label{definition of weighted Ck seminorm}
        [u]^*_{C^k(\Sigma_{r, R})} := \sup_{x \in \Sigma_{r, R}}|x|^{k - 1}|\nabla^ku(x)|,
    \end{equation}
    where $\nabla$ denotes the covariant derivative with respect to the induced metric on $\Sigma$. 
    The weighted $C^k$ norm is defined by 
    \begin{equation}\label{definition of weighted ck norm}
        \|u\|^*_{C^k(\Sigma_{r, R})} := \sum_{i = 0}^k[u]^*_{C^i(\Sigma_{r, R})}.
    \end{equation}
\end{definition}
We now recall the foliation by inner self-shrinkers and `trumpets' from the author's previous work \cite{park2026ancient}. These are families of properly embedded $O(n)\times O(m)$-symmetric smooth self-shrinkers with boundaries which together with $\Sigma$, foliate an open neighborhood of the cone $\Sigma$ outside a fixed annulus centered at the origin. Details can be found in Section 7,8 in \cite{park2026ancient} and \cite{park2026foliation}. 
\begin{proposition}[c.f. Theorem 7.7 in \cite{park2026ancient}, Theorem 5.1 in \cite{park2026foliation}]\label{inner and outer self shrinkers}
    There exist $0 < r_0 = r_0(n,m)  <1< R_0 = R_0(n,m) < \infty$, two families of $O(n)\times O(m)$-symmetric smooth embedded self-shrinkers with boundaries denoted by $\{ \Lambda^+_{\theta}\}_{\theta \in (0, \theta_0)}$ and $\{\Lambda^-_{\theta}\}_{\theta \in (0, \theta_0)}$, and another two families of $O(n)\times O(m)$-symmetric smooth embedded self-shrinkers with boundaries denoted by $\{\Gamma^+_{\sigma}\}_{\sigma \in (0, \sigma_0)}$ and $\{\Gamma^-_{\sigma}\}_{\sigma \in (0, \sigma_0)}$ so that 
    \begin{equation*}
        \{ \Lambda^+_{\theta}\}_{\theta \in (0, \theta_0)}, \ \{\Lambda^-_{\theta}\}_{\theta \in (0, \theta_0)}, \ \Sigma \text{ foliate }B_{r_0}(0)
    \end{equation*}
    and
    \begin{equation*}
        \{\Gamma^+_{\sigma}\}_{\sigma \in (0, \sigma_0)},\ \{\Gamma^-_{\sigma}\}_{\sigma \in (0, \sigma_0)}, \ \Sigma \text{ foliate }\mathbf{R}^{d+1}\setminus B_{R_0}(0) \cap \mathcal{N}(\Sigma, 1).
    \end{equation*}
  $\mathcal{N}(\Sigma, 1)$ denote the set of points which are distance less than 1 from the cone $\Sigma$. The inner self-shrinkers $\Lambda^*_{\theta} \subset \Omega_*$ resembles the tip part of the Hardt-Simon leaves \cite{hardt1985area} and the `trumpets' $\Gamma^*_{\theta} \subset \Omega_*$ are $O(n)\times O(m)$-symmetric analogs of the Kleene--M{\o}ller trumpets \cite{kleene2014self}.
\end{proposition}
\begin{proof}[Proof of Proposition \ref{inner and outer self shrinkers}] The rigorous proof of Proposition \ref{inner and outer self shrinkers} is a lengthy computation involving ODE analysis of the profile functions and can be found in \cite{park2026ancient,park2026foliation}, so we briefly mention the main ideas. The first two families  $ \{ \Lambda^+_{\theta}\}_{\theta \in (0, \theta_0)}, \ \{\Lambda^-_{\theta}\}_{\theta \in (0, \theta_0)}$ which we call inner self-shrinkers are obtained from perturbation arguments. These shrinkers are properly embedded in a small ball $B_{r_0}(0)$. In this region, one can interpret the self-shrinker equation as a perturbation of the minimal surface equation. Thus, one can expect to find the desired foliation by perturbing the Hardt-Simon foliation in a small enough ball.\\

The self-shrinkers $ \{\Gamma^+_{\sigma}\}_{\sigma \in (0, \sigma_0)},\ \{\Gamma^-_{\sigma}\}_{\sigma \in (0, \sigma_0)}$ are simply self-shrinkers that are asymptotic to $O(n)\times O(m)$-symmetric cones other than $\Sigma$ obtained by following the ODE analysis in \cite{kleene2014self}. Since the asymptotic cones form a foliation, we can expect these self-shrinkers to also form a foliation, at least sufficiently away from the origin.
\end{proof}
We now extend the Liouville type theorems in \cite{stolarski2023existencev, park2026ancient} to general functions defined on either $\Sigma^+_1$ or $\Sigma \setminus \{0\}$. 
\begin{lemma}[c.f. Theorem 5.2, Corollary 5.5 in \cite{stolarski2023existencev}, Propositions 2.5 and 2.6 in \cite{park2026ancient}]\label{Liouvile type theorems}
Let $u \in C^{\infty}(\Omega \times (-\infty, 0])$ satisfy the linear heat equation
\begin{equation*}
    \partial_tu_t =L_{\Omega}u_t =  \Delta_{\Omega}u_t + |A_{\Omega}|^2u_t.
\end{equation*}
Then, for every $0 < \delta < \frac{1}{100}$, $u \equiv 0$ in the following cases:
\begin{itemize}
    \item $\Omega = \Sigma^+_1$ and
    \begin{equation}\label{decay assumption}
        \sup_{t \leq 0}\sup_{x \in \Sigma^+_1}|u_t(x)|(1 + |x|)^{|\alpha| + \delta} < \infty.
    \end{equation}
    \item $\Omega = \Sigma \setminus \{0\}$ and
    \begin{equation}\label{decay assumption2}
        \sup_{t \leq 0}\sup_{x \in \Sigma \setminus \{0\}}|u_t(x)||x|^{|\alpha| + \delta} < \infty.
    \end{equation}
\end{itemize}
\end{lemma}
\begin{proof}[Proof of Lemma \ref{Liouvile type theorems}]
We first consider $\Omega = \Sigma^+_1$. Choose the unit normal vector field on $\Sigma^+_1$ denoted by $\nu$ so that
\begin{equation*}
    J(x) : = \langle x, \nu(x)\rangle  > 0 \text{ in }\Sigma^+_1.
\end{equation*}
Note that $L_{\Sigma^+_1}J \equiv 0 $. We now define
\begin{equation*}
    v_t := \frac{u_t}{J}.
\end{equation*}
Then by direct computation, we see that
\begin{equation*}
    \partial_tv_t = \Delta_{\Sigma^+_1}v_t + 2\frac{\nabla J}{J}\nabla v_t.
\end{equation*}
Moreover, by \eqref{asymptotic behavior of hardtsimon leaf} together with \eqref{decay assumption}, we see that
\begin{equation}\label{decay estimate of normalized function case1}
    \sup_{t \leq 0}\sup_{x \in \Sigma^+_1}|v_t(x)|( 1 + |x|)^{\delta} < \infty.
\end{equation}
Suppose for the sake of contradiction that $v_t \neq 0$. By possibly considering $-v_t$ instead of $v_t$, we can assume that
\begin{equation}\label{definition of maximum}
    M := \sup_{t \leq 0}\sup_{x \in \Sigma^+_1}v_t > 0.
\end{equation}
Note that by \eqref{decay assumption}, $M$ is a well defined finite number. \\

We now choose $(x_i, t_i) \in \Sigma^+_1 \times (-\infty, 0]$ so that
\begin{equation*}
    v_{t_i}(x_i) \to M.
\end{equation*}
Note that \eqref{decay estimate of normalized function case1} implies that whenever $\delta >0$, $|x_i|$ cannot escape to infinity. Therefore, by possibly passing to a subsequence, we have
\begin{equation*}
    x_i \to x_{\infty} \in \Sigma^+_1, \ v^i_t(x) := v_{t_i + t}(x) \to v^{\infty}_t \in C^{\infty}(\Sigma^+_1\times (-\infty, 0]).
\end{equation*}
By our choice of $(x_i, t_i)$, we see that
\begin{equation*}
    v_t^{\infty} \leq M, \ v^{\infty}_0(x_{\infty}) = M, \ \partial_tv^{\infty}_t = \Delta v^{\infty}_t + 2\frac{\nabla J}{J}\nabla v^{\infty}_t.
\end{equation*}
Then, by the strong maximum principle, $v^{\infty} \equiv M > 0$, which contradicts \eqref{decay estimate of normalized function case1}.\\

Same argument applies to $\Omega=\Sigma \setminus \{0\}$. This time, we set
\begin{equation*}
    J(x) := |x|^{\alpha} + |x|^{-d+2-\alpha} \text{ in }\Sigma \setminus \{0\}.
\end{equation*}
Then,
\begin{equation*}
    \delta_0 := d-2 + 2\alpha > \frac{1}{100}, \ L_{\Sigma \setminus \{0\}}J \equiv 0.
\end{equation*}
As before, we define
\begin{equation*}
    v_t(x) : = \frac{u_t}{J}.
\end{equation*}
Then, by direct computation together with \eqref{decay assumption2}, we have
\begin{equation}\label{assumption of modified functino conecase}
    \partial_tv_t = \Delta v_t + 2\frac{\nabla J}{J}\nabla v_t, \ |v_t(x)| \leq C_0\frac{|x|^{\alpha - \delta}}{|x|^{\alpha} + |x|^{\alpha - \delta_0}}.
\end{equation}
We now suppose that $\delta \in (0, \frac{1}{100})$. Assume for the sake of contradiction that $v_t \neq 0$. Then, without loss of generality, we can assume that
\begin{equation*}
    M := \sup_{t \leq 0}\sup_{x \in \Sigma \setminus \{0\}}v_t(x) > 0,
\end{equation*}
which is well defined in view of \eqref{assumption of modified functino conecase}. Choose a maximizing sequence $(x_i, t_i)$ and set $v^i_t(x) := v_{t_i + t}(x)$. By our choice of $\delta \in (0, \frac{1}{100})$, we see that $|x_i|$ has to be uniformly bounded from both above and below. Thus, by passing to a subsequence, we have
\begin{equation*}
    x_i \to x_{\infty} \in \Sigma\setminus\{0\}, \ v^i_t \to v^{\infty}_t \text{ in }C^{\infty}(\Sigma\setminus \{0\} \times (-\infty, 0]).
\end{equation*}
By the strong maximum principle argument as before, we see that $v^{\infty}_t \equiv M > 0$ which contradicts \eqref{assumption of modified functino conecase}. \\

Combining the previous two proofs implies that Lemma \ref{Liouvile type theorems} holds for any $\delta \in (0, \frac{1}{100})$. 
\end{proof}
We end this subsection by recalling the recent work of Hang-Han \cite{fang2026uniqueness} who proved the uniqueness of tangent flow of smooth properly embedded mean curvature flow given by $\mathcal{M}^{\Sigma}\lfloor \{t < 0\}$. By a slight modification, this implies the same uniqueness of tangent flows for unit-regular integral Brakke flows with finite entropy. 
\begin{proposition}[c.f. Theorem 1.1 in \cite{fang2026uniqueness}]\label{uniquenss of tangent flow}
    Let $\mathcal{M} = (\mu_t)_{t \geq 0}$ be a unit-regular integral $d$-Brakke flow in $\mathbf{R}^{d+1}$ with finite entropy. Let $X_0= (x_0, t_0) \in \textup{supp}\mathcal{M} \cap \{ t > 0\}$ so that there exists one sequence $\lambda_i \to 0$ so that
    \begin{equation*}
        \mathcal{D}_{\lambda_i}(\mathcal{M} \lfloor \{t < t_0\} - X_0) \rightharpoonup \mathcal{M}^{\Sigma}\lfloor\{t < 0\}
    \end{equation*}
    as integral Brakke flows. Then, the same is true for \textit{any} $\lambda_i \to 0$.
\end{proposition}
\begin{proof}[Proof of Proposition \ref{uniquenss of tangent flow}]
    The proof is essentially the same as in \cite{fang2026uniqueness}, except that since we are dealing with integral Brakke flows, one should slightly modify several arguments where the authors used the Brakke flow equality rather than an inequality. If we denote 
    \begin{equation*}
        \Tilde{\mu}_{\tau} : = e^{\frac{\tau}{2}}(\mu_{t_0 - e^{-\tau}} - x_0)
    \end{equation*}
    to be the rescaled Brakke flow centered at $X_0 = (x_0, t_0)$, then the authors in \cite{fang2026uniqueness} used the equality
    \begin{equation*}
        \int \psi e^{-\frac{|x|^2}{4}}d\Tilde{\mu}_{\tau_2} - \int \psi e^{-\frac{|x|^2}{4}}d\Tilde{\mu}_{\tau_1} = \int_{\tau_1}^{\tau_2}\int (D\psi \cdot(\Vec{H} + \frac{x^{\perp}}{2}) - \psi|\Vec{H} + \frac{x^{\perp}}{2}|^2)e^{-\frac{|x|^2}{4}}d\Tilde{\mu}_{\tau}d\tau,
    \end{equation*}
 instead of the inequality
  \begin{equation*}
        \int \psi e^{-\frac{|x|^2}{4}}d\Tilde{\mu}_{\tau_2} - \int \psi e^{-\frac{|x|^2}{4}}d\Tilde{\mu}_{\tau_1} \leq  \int_{\tau_1}^{\tau_2}\int (D\psi \cdot(\Vec{H} + \frac{x^{\perp}}{2}) - \psi|\Vec{H} + \frac{x^{\perp}}{2}|^2)e^{-\frac{|x|^2}{4}}d\Tilde{\mu}_{\tau}d\tau,
    \end{equation*}
    Therefore, the primary modification is to simply apply the inequality twice to test functions $\|\psi\|_{L^{\infty}} \pm \psi$ to get two-sided control on the integral of $\psi$. Note that the finite entropy assumption ensures that the inequality can be applied with all quantities involved being finite even if $\|\psi\|_{L^{\infty}} \pm \psi$ is not compactly supported.
\end{proof}
\subsection{Integral Brakke flows, $F$-functional, and $F$-stationary varifolds}
In this subsection, we briefly recall some basic concepts related to integral Brakke flows and the $F$-functional. \\

We first recall the definition of unit-regular cyclic integral Brakke flows. For details, see \cite{ilmanen1994elliptic, 10.1215/00127094-2009-019}.
A one parameter family of Radon measures $\mathcal{M} = (\mu_t)_{t \in I}$ is an integral $d$-Brakke flow in $\mathbf{R}^{d+1}$ if 
    \begin{itemize}
        \item For almost every $t \in I$, $\mu_t$ is a pushforward of an integral $d$-varifold $V(t)$ with locally bounded first variation and no generalized boundary. 
        \item For any bounded interval $[t_1, t_2]$ and compact $K \subset \mathbf{R}^{d+1}$, 
        \begin{equation}
            \int_{t_1}^{t_2}\int_{K}(1 + |H|^2)d\mu_tdt < \infty.
        \end{equation}
        \item For any $[t_1, t_2] \subset I$, $f \in C^{\infty}_c(\mathbf{R}^{d+1}\times [t_1, t_2] ; \mathbf{R}_+)$, 
        \begin{equation}
            \int f_{t_2}d\mu_{t_2} - \int f_{t_1}d\mu_{t_1} \leq \int_{t_1}^{t_2}\int -|H|^2f_t + \langle H, \nabla f_t\rangle + \partial_tf_td\mu_tdt.
        \end{equation}
    \end{itemize}
We say that an integral Brakke flow $\mathcal{M}$ is 
\begin{itemize}
    \item unit-regular if whenever $\Theta(\mathcal{M}, X) = 1$ (see \eqref{Gaussian density at X}), then $X \in \textup{reg}\mathcal{M}$ (see Definition \ref{defintion of regular/singular/conesingualr points}). 
    \item cyclic (mod 2) if the mod 2 flat chain $\bigl[V_t\bigr]_2$ is a cycle for almost every $t \in I$, i.e., $\partial \bigl[V_t\bigr]_2 = 0$ for almost every $t \in I$.
\end{itemize}
We next recall the definition of the $F$-functional. For a given Radon measure $\mu$ in $\mathbf{R}^{d+1}$, we define the $F$-functional by
    \begin{equation*}
        F(\mu) := \int \frac{1}{(4\pi)^{d/2}}e^{-\frac{|x|^2}{4}}d\mu .
    \end{equation*}
    For hypersurfaces $M^d \subset \mathbf{R}^{d+1}$, we set
    \begin{equation*}
        F(M) = F(\mathcal{H}^d\lfloor M).
    \end{equation*}
Note that Colding-Minicozzi entropy (Definition \ref{definition of entropy}) is the supremum of $F$-functional values for all possible rescaling and recentering of $\mu$, i.e.,
\begin{equation*}
    \lambda(\mu) := \sup_{x_0 \in \mathbf{R}^{d+1}, \\ r>0} F(\frac{1}{r} (\mu - x_0))
\end{equation*}
with 
\begin{equation}\label{parabolic rescaling definition equation}
   (\frac{1}{r}(\mu - x_0))(A) := \frac{1}{r^d}\mu (x_0 + rA).
\end{equation}
The $F$-functional is frequently used in mean curvature flow due to Huisken's monotonicity formula \cite{huisken1990asymptotic} which implies that the density function of $\mathcal{M}$ at $X_0 = (x_0, t_0)$ at scale $r > 0$ defined by
\begin{equation*}
    \Theta(\mathcal{M}, X_0, r) := F(\mathcal{D}_r(\mathcal{M} - X_0)_{-1})
\end{equation*}
 is nondecreasing in $r > 0$. Here, $\mathcal{D}_r(\mathcal{M} - X_0) $ is the rescaling of $\mathcal{M}$ at scale $r > 0$ centered at $X_0$ given by 
\begin{equation*}
    \mathcal{D}_r(\mathcal{M} - X_0)_t := \frac{1}{r}(\mu_{t_0 + r^2t} - x_0).
\end{equation*}
The monotonicity implies that the Gaussian density of $\mathcal{M}$ at $X$ 
\begin{equation}\label{Gaussian density at X}
    \Theta(\mathcal{M}, X) := \lim_{r \to 0}\Theta(\mathcal{M}, X, r)
\end{equation}
is well defined. \\

The monotonicity also has further implications, namely any tangent flow at a given point $X$ has to be self-shrinking. In other words, it has to agree with $\mathcal{M}^V$ for negative times for some integral $F$-stationary varifold $V$. 
\begin{definition}\label{definition of F functional and F stationary varifold}
    An integral $d$-varifold $V$ in $\mathbf{R}^{d+1}$ is $F$-stationary if it is stationary with respect to the conformal metric $g_{ij} = e^{-\frac{|x|^2}{2d}}\delta_{ij}$. For an $F$-stationary integral varifold, we define the associated flow $\mathcal{M}^V$ as follows; if $V$ is a minimal cone, then set
    \begin{equation*}
        \mathcal{M}^V_t \equiv V \text{ for all }t \in \mathbf{R}.
    \end{equation*}
    Otherwise, define
    \begin{equation*}
        \mathcal{M}^V_t :=
        \begin{cases}
            \sqrt{-t}V \text{ if }t < 0 \\
            0 \ \ \ \ \ \ \ \ \text{if }t \geq 0,
        \end{cases}
    \end{equation*}
\end{definition}
\section{Unique asymptotics in the parabolic region}\label{unique asymptotics section}
Throughout this section, we let $\mathcal{M} = (\mu_t)_{t \in (-\infty, 0)}$ be an ancient unit-regular integral Brakke flow which satisfies the assumptions of Theorem \ref{main theorem2 : classification of ancient flows on one side of cone}. The goal of this section is to prove that for all sufficiently negative times, the flow is smooth outside a small region and can be written as a normal graph of some function which has a specific asymptotics as $t \to -\infty$ in the parabolic region (Proposition \ref{unique asymptotics of flows}). The arguments in this section are slight modifications of those in the author's previous work \cite{park2026ancient}. Therefore, the main focus of this section is to recover the key analytical tools developed in \cite{park2026ancient}: namely the graphical radius estimate (Proposition \ref{graphical radius estimate}) and the inner-outer estimate (Proposition \ref{inner-outer estimate}). Once these machineries are available, we localize the flow to regions where the flow is close to $\Sigma$ and run a linearization analysis, using the tools developed so far to control various error terms. By using the Merle-Zaag ODE lemma 
\cite{merle1998optimal} together with the `one-sidedness' assumption (Definition \ref{definition of smoothly crossing} or Remark \ref{genuine one sided}), we can isolate the dynamics of the truncated normal graph function onto the first eigenmode of the linearized operator \eqref{linearzed RMCF at cone} given by \eqref{first eigenvalue eigenfucntion pair}, thus obtaining Proposition \ref{unique asymptotics of flows}. To avoid duplications and highlight the new ideas, we point out the corresponding statements in \cite{park2026ancient} and primarily focus on the required modifications in detail and refer the reader to \cite{park2026ancient} whenever the proof is a straightforward adaptation of the old proof. 
\subsection{Graphical radius estimate}
In this subsection, we recover the graphical radius estimate and the weighted $C^0$ estimate (Proposition \ref{graphical radius estimate}). These two estimates will play an important role in proving the unique asymptotics in the parabolic region. Recall that the proof of the graphical radius estimate in \cite{park2026ancient} uses two ingredients: the inner self-shrinkers (Proposition \ref{inner and outer self shrinkers}) and a new form of pseudolocality theorem (Proposition 3.4 in \cite{park2026ancient}). Therefore, we obtain the graphical radius estimate once we establish the pseudolocality theorem in our current setting. Unfortunately, the old proof does not apply since it heavily uses the genuine one-sidedness assumption, whereas the flow $\mathcal{M}$ need not be a priori one-sided. Instead, we rely on the characterization of the area-minimizing quadratic cones as a strict $F$-functional minimizer with respect to perturbations supported in a sufficiently small ball centered at the origin. This is achieved by a first contact argument due to \cite{firsttouching} using the inner self-shrinker foliation in Proposition \ref{inner and outer self shrinkers} (see also \cite{chodosh2023bernstein}).   \\

We first prove the following small technical lemma. The notation in Lemma \ref{currents and flat chain mod2} follows that in \cite{simon1984lectures,10.1215/00127094-2009-019}.
\begin{lemma}\label{currents and flat chain mod2}
    Let $V = \underline{v}(M, \theta)$ be a cyclic (mod 2) integral $d$-varifold in $\mathbf{R}^{d+1}$ with  entropy bound $\lambda(\mu_V) < 2$. Suppose there exists $r > 0$ so that $V \lfloor \mathbf{R}^{d+1} \setminus B_{r}(0) \equiv \underline{v}(\Sigma_{r,\infty}, 1)$. Then, there exists a locally integral $d$-current $T = \underline{\tau}(M, \theta, \xi)$ in $\mathbf{R}^{d+1}$ so that $\partial T = 0$, $T \lfloor \mathbf{R}^{d+1} \setminus B_{r}(0) \equiv \underline{\tau}(\Sigma_{r, \infty}, 1, \star \nu_{\Sigma})$ where $\nu_{\Sigma}$ is a unit normal vector field along $\Sigma \setminus \{0\}$ given in Section \ref{preliminary section} and $\star$ is the Hodge star operator in $\mathbf{R}^{d+1}$. 
    In other words, $V$ is an integral varifold obtained by forgetting the orientation of $T$ which is boundaryless and agrees with the multiplicity one cone outside $B_r(0)$.
\end{lemma}
\begin{proof}[Proof of Lemma \ref{currents and flat chain mod2}]
The entropy bound $\lambda(V) < 2$ implies that $\theta \equiv 1$, i.e., $V$ has unit multiplicity. This implies that the mod 2 flat chain induced from $V$ is given by
\begin{equation*}
    \bigl[V\bigr]_2 =\bigl[M\bigr]_2.
\end{equation*}
We now define 
\begin{equation*}
    D := \bigl[V\bigr]_2 + \bigl[\Sigma\bigr]_2 = \bigl[M\bigr]_2 + \partial \bigl[\llbracket \Omega_- \rrbracket\bigr]_2
\end{equation*}
where $\llbracket \Omega_- \rrbracket = \underline{\tau}(\Omega_-, 1, e_1 \wedge e_2 \wedge ... \wedge e_{d+1})$ is the locally integral $d+1$-current given by integration on $\Omega_-$ with the induced orientation from $\mathbf{R}^{d+1}$. Since $M \setminus B_{r}(0) \equiv \Sigma \setminus B_{r}(0)$, $D$ is a compactly supported mod 2 flat chain in $\overline{B_{r}(0)}$ with finite mass. Also, by the assumption that $V$ is cyclic (mod 2), we have
\begin{equation*}
    \partial D = 0.
\end{equation*}
Then, after possibly projecting to $\overline{B_{r}(0)}$, we can find a measurable set $E \subset \overline{B_{r}(0)}$ so that $ D =\partial \bigl[\llbracket E\rrbracket\bigr]_2$ \cite{federer2014geometric} (see also \cite{chodosh2012brian}). Moreover, by Proposition 2.3 in \cite{white1979structure} together with the entropy bound, we have
\begin{equation}\label{boundary mass bound of E}
    \mathbb{M}(\partial \llbracket E\rrbracket) \leq \mathbb{M}(D) \leq \mathcal{H}^d((M \cup \Sigma) \cap B_{2r}(0)) < \infty.
\end{equation}
In particular, $E$ has finite perimeter.\\

We now consider the symmetric difference between $E$ and $\Omega_-$
\begin{equation*}
    F := E \Delta \Omega_-,
\end{equation*}
and define the corresponding locally integral $d+1$-current
\begin{equation*}
    S := \llbracket F \rrbracket.
\end{equation*}
By \eqref{boundary mass bound of E}, $T = \partial S $ has locally finite mass; thus, it is a locally integral $d$-current which can be written as $T = \underline{\tau}(\partial^*F, 1, \xi)$ \cite{simon1984lectures}. Also, by our choice of $E$, we have
\begin{equation}
    \bigl [T \bigr ]_2 = \partial \bigl[S\bigr]_2 = \partial \bigl[\llbracket E\rrbracket\bigr]_2 +\partial \bigl[\llbracket \Omega_- \rrbracket\bigr]_2 = D + \bigl[\Sigma\bigr]_2 = \bigl [V \bigr]_2.
\end{equation}
This together with the fact that $V$ has unit multiplicity implies that
\begin{equation*}
    V = v(T).
\end{equation*}
Finally, since $E \subset \overline{B_{r}(0)}$, we have
\begin{equation*}
    T \lfloor \mathbf{R}^{d+1} \setminus\overline{B_{r}(0)} = (\partial\llbracket \Omega_-\rrbracket)\lfloor \mathbf{R}^{d+1} \setminus\overline{B_{r}(0)}  = \underline{\tau}(\Sigma \setminus \overline{B_{r}(0)}, 1, \star \nu_{\Sigma}).
\end{equation*}
Since $\mathcal{H}^d(\Sigma \cap \partial B_r(0)) = 0$ and $M\setminus B_r(0) = \Sigma_{r, \infty}$, above equality extends up to the boundary $\partial B_r(0)$.
This completes the proof of Lemma \ref{currents and flat chain mod2}.
\end{proof}
We are now ready to recover the pseudolocality theorem in \cite{park2026ancient} without the one-sidedness assumption.
\begin{theorem}\label{pseudolocality for brakke flows near cones} For any given $\eta > 0, \ k \geq 2, \ l > 0, \ 0 < \delta <1 < 10 < L$, there exist $\epsilon = \epsilon(n,m,\eta, k, l, \delta, L) > 0$ and $K = K(n,m,\eta, k, l, \delta, L) > 10$ so that the following holds: Let $r > 0$ and suppose a unit-regular cyclic integral $d$-Brakke flow in $\mathbf{R}^{d+1}$ denoted by $\mathcal{M} = (\mu_t)_{t \in [-2lr^2, 2lr^2]}$ has the entropy bound
    \begin{equation}\label{entropy bound proof of pseudolocality}
        \sup_{|t| \leq 2lr^2}\lambda(\mu_t) \leq \lambda(\Sigma) < 2,
    \end{equation} $\mu_t\lfloor B_{Kr}(0) \setminus B_{r}(0)$ is smooth and can be written as a normal graph of $u_t$ over $\mathcal{D}_t \subset \Sigma$ for all $t \in [-2lr^2, 0]$ with 
    \begin{equation*}
       \Sigma_{2r, (K-1)r} \subset \mathcal{D}_t, \ \|u_t\|^{*}_{C^1( \Sigma_{2r, (K-1)r})} \leq \epsilon, \ \|u_t\|^{*}_{C^2( \Sigma_{2r, (K-1)r})} \leq \eta.
    \end{equation*}
    Then, for any $t \in [-lr^2, lr^2]$, $\mu_t\lfloor B_{Lr}(0) \setminus B_{\delta r}(0)$ is smooth and can be written as a normal graph of $u_t$ over $\mathcal{D}_t \subset \Sigma$ with 
    \begin{equation*}
        \Sigma_{2\delta r, (L-1)r} \subset \mathcal{D}_t , \ \|u_t\|^*_{C^k(\Sigma_{2\delta r, (L-1)r})} \leq \eta.
    \end{equation*} \end{theorem}
\begin{remark}
    A key improvement of Theorem \ref{pseudolocality for brakke flows near cones} compared to Proposition 3.4 in \cite{park2026ancient} is that the flow no longer needs to be on one side of the cone $\Sigma$. This is important since the flow in Theorem \ref{main theorem2 : classification of ancient flows on one side of cone} can a priori cross the cone through its singular part.
\end{remark}
\begin{remark}\label{pseudolocality in one-sidedcase}
    Theorem \ref{pseudolocality for brakke flows near cones} also holds with the cyclic assumption replaced with the one-sidedness assumption
    \begin{equation*}
        \textup{supp}\mathcal{M} \subset \bigcup_{t \in [-2lr^2, 2lr^2]} \overline{\Omega_* }\times \{t\} \text{ for }* = \pm
    \end{equation*}
    where $\Omega_*$ is given by \eqref{complement of cone}. The proof in this case follows verbatim from Proposition 3.4 in \cite{park2026ancient}.
\end{remark}
\begin{proof}[Proof of Theorem \ref{pseudolocality for brakke flows near cones}]
 By possibly rescaling the flow at scale $r > 0$ (see \eqref{parabolic rescaling definition equation} for the definition of rescaling), it is enough to prove Theorem \ref{pseudolocality for brakke flows near cones} for some specific $r > 0$. We choose $r = r_1 = \frac{r_0}{100} \in (0, \frac{1}{100})$ with $r_0 = r_0(n,m) > 0$ from Proposition \ref{inner and outer self shrinkers}. Suppose that Theorem \ref{pseudolocality for brakke flows near cones} is false. Then, we can find a sequence of unit-regular cyclic integral $d$-Brakke flows $\mathcal{M}^j = (\mu^j_t)_{t \in [-2lr_1^2, 2lr_1^2]}$ with the following properties:
 \begin{itemize}
     \item $\sup_{|t| \leq 2lr_1^2} \lambda(\mu^j_t) \leq \lambda(\Sigma) < 2$.
     \item $\mu^j_t\lfloor B_{jr_1}(0) \setminus B_{r_1}(0)$ is smooth, graphical over $\Sigma_{2r_1, (j-1)r_1} \subset \mathcal{D}^j_t \subset \Sigma$ for all $t \in [-2lr_1^2, 0]$.
     \item The normal graph function satisfies
     $\|u^j_t\|_{C^1(\Sigma_{2r_1, (j-1)r_1})}^* \leq \frac{1}{j}, \|u^j_t\|_{C^2(\Sigma_{2r_1, (j-1)r_1})}^* \leq \eta$ for all $t  \in [-2lr_1^2, 0]$. 
     \item There exist $t_j \in [-lr_1^2, lr_1^2]$ so that either $\mu^j_{t_j}\lfloor B_{Lr_1}(0)\setminus B_{\delta r_1}(0)$ is not smooth or is not graphical over $\Sigma$ or $\Sigma_{2\delta r_1 , (L-1)r_1} \not\subset \mathcal{D}^j_{t_j}$ or $\|u^j_{t_j}\|^*_{C^k(\Sigma_{2\delta r_1, (L-1)r_1})} \geq \eta$.
 \end{itemize}
 By the uniform entropy bound, we can pass to a subsequence and extract a unit-regular cyclic integral Brakke flow limit
 \begin{equation*}
     \mathcal{M}^j\rightharpoonup\mathcal{M}^{\infty} = (\mu^{\infty}_t)_{t \in [-2lr_1^2, 2lr_1^2]}
 \end{equation*}
 via standard compactness theorem for Brakke flows \cite{ilmanen1994elliptic} together with \cite{10.1215/00127094-2009-019}.\\

 The goal is to show that 
 \begin{equation}\label{desired goal in pseudolocality proof}
     \mu^{\infty}_t \equiv \mathcal{H}^{d}\lfloor\Sigma
 \end{equation}
 for $t \in (-\frac{3}{2}lr_1^2, \frac{3}{2}lr_1^2)$. Once this is shown, we get the desired contradiction to the last assumption on $\mathcal{M}^j$ by standard local regularity theory \cite{brakke2015motion, White2005-nl}; thus, establishing Theorem \ref{pseudolocality for brakke flows near cones}. \\
 
 We first focus on $t < 0$. By the definition of Brakke flow convergence and \cite{10.1215/00127094-2009-019}, for almost every $t \in (-\frac{3}{2}lr_1^2, 0)$, we can find a cyclic integral $d$-varifold $V^{\infty}_t = \underline{v}(M^{\infty}_t, \theta^{\infty}_t)$ so that  $\mu^{\infty}_t = \mu_{V^{\infty}_t}$. We then see that $\lambda(\mu_{V^{\infty}_t}) = \lambda(\mu^{\infty}_t) \leq F(\Sigma) < 2$. Furthermore, by the second and third assumptions on $\mathcal{M}^j$ together with standard interior regularity theory \cite{Ecker1991InteriorEF}, $V^{\infty}_t \lfloor \mathbf{R}^{d+1} \setminus B_{2r_1}(0) \equiv \underline{v}(\Sigma_{2r_1, \infty}, 1)$, i.e., the limit flow is smooth and agrees with the multiplicity one $\Sigma$ outside $B_{2r_1}$. Then, by Lemma \ref{currents and flat chain mod2} with $r = 2r_1$, $\theta^{\infty}_t \equiv1$ on $M^{\infty}_t$ and there exists a locally integral $d$-current $T^{\infty}_t = \underline{\tau}(M^{\infty}_t, 1, \xi_t)$ so that $\partial T^{\infty}_t = 0$ and $T^{\infty}_t \lfloor \mathbf{R}^{d+1} \setminus B_{2r_1}(0) = \underline{\tau}(\Sigma_{2r_1, \infty}, 1. \star \nu_{\Sigma})$.\\

 To establish \eqref{desired goal in pseudolocality proof} for $t < 0$, it is enough to show that $M^{\infty}_t = \Sigma$ globally since the multiplicity is identically one. We consider the current $T^{\infty}_t$ restricted onto $B_{3r_1}(0)$, i.e.,
 \begin{equation*}
     S_t := T^{\infty}_t \lfloor B_{3r_1}(0) = \underline{\tau}(M^{\infty}_t \cap B_{3r_1}(0), 1, \xi_t \lfloor B_{3r_1}(0)).
 \end{equation*}
 Note that 
 \begin{equation}\label{boundary data}
     \partial S_t = \underline{\tau}(\Sigma\cap \partial B_{3r_1}(0), 1, \star (\nu_{\Sigma}\wedge\Vec{n}))
 \end{equation}
 where $\Vec{n}(x) = \frac{x}{3r_1}$ is the outward conormal vector to $\Sigma \cap \partial B_{3r_1}(0)$ and $\star $ is the Hodge star operator in $\mathbf{R}^{d+1}$. Indeed, pick any smooth cutoff $\phi$ so that $\phi \equiv 1$ in $B_{\frac{9r_1}{4}}(0)$ and vanishes outside $B_{\frac{11r_1}{4}}(0)$. Then, for any compactly supported differential $(d-1)$-form $\omega$, we have by the standard Stokes theorem that
 \begin{align*}
     \langle \partial (T^{\infty}_t \lfloor B_{3r_1}(0)), \omega\rangle & = \langle T^{\infty}_t \lfloor B_{3r_1}(0), d( \phi \omega + (1 - \phi)\omega)\rangle  \\ & = \langle T^{\infty}_t \lfloor B_{3r_1}(0), d(\phi \omega)\rangle + \langle T^{\infty}_t \lfloor B_{3r_1}(0), d( ( 1 - \phi)\omega)\rangle \\& = \langle T^{\infty}_t, d(\phi \omega)\rangle + \langle  \underline{\tau}(\Sigma_{2r_1, 3r_1}, 1, \star \nu_{\Sigma}), d((1 - \phi)\omega) \rangle \\& = \langle \partial T^{\infty}_t, \phi \omega\rangle + \langle \underline{\tau}(\Sigma\cap \partial B_{3r_1}(0), 1, \star (\nu_{\Sigma} \wedge \Vec{n})), \omega \rangle \\ & = \langle \underline{\tau}(\Sigma\cap \partial B_{3r_1}(0), 1, \star (\nu_{\Sigma} \wedge \Vec{n})), \omega \rangle. 
 \end{align*}
 Moreover, the entropy bound combined with the fact that $T^{\infty}_t$ agrees with $\Sigma$ outside $B_{2r_1}(0)$ implies that
 \begin{equation}\label{F functional is smaller}
     F(\mu_{S_t}) \leq F(\mathcal{H}^d\lfloor \Sigma \cap B_{3r_1}(0))
 \end{equation}
 with $F$ given by Definition \ref{definition of F functional and F stationary varifold}. 
 We claim that $\hat{S} := \underline{\tau}(\Sigma \cap B_{3r_1}(0), 1, \star \nu_{\Sigma})$ is the \textbf{unique} minimizer of the $F$-functional in the class
 \begin{equation*}
     \mathcal{A} =\{ S \ | \ S \text{ is compactly supported integral $d$-current in $B_{4r_1}(0)$ with }\partial S = \underline{\tau}(\Sigma\cap \partial B_{3r_1}(0), 1, \star (\nu_{\Sigma} \wedge \Vec{n})) \}.
 \end{equation*}
Once we have this statement, \eqref{F functional is smaller} immediately implies that for a.e. $t \in [-lr_1^2, 0]$, $S_t = T^{\infty}_t \lfloor B_{3r_1}(0) \equiv \hat{S} = \underline{\tau}(\Sigma \cap B_{3r_1}(0), 1, \star\nu_{\Sigma})$ since $S_t \in \mathcal{A}$. Combining this with the already established identity $T^{\infty}_t \lfloor \mathbf{R}^{d+1} \setminus B_{2r_1}(0) = \underline{\tau}(\Sigma_{2r_1, \infty}, 1. \star \nu_{\Sigma})$, we have the desired identity \eqref{desired goal in pseudolocality proof} for $t <0$. \\

The existence of an $F$-functional minimizer in the class $\mathcal{A}$ is by direct method (see for instance Lemma 7.2.1 in \cite{simon1984lectures}). Choose a minimizing sequence $Q_i \in \mathcal{A}$. Then, since $\hat{S} \in \mathcal{A}$ and the Gaussian area is uniformly comparable to the usual mass in $B_{4r_1}(0)$, we have the uniform mass bound
\begin{equation*}
    \mathbb{M}(Q_i) + \mathbb{M}(\partial Q_i) \leq C_0(F(\hat{S})+1) + \mathbb{M}( \underline{\tau}(\Sigma\cap \partial B_{3r_1}(0), 1, \star (\nu_{\Sigma} \wedge \Vec{n}))) < \infty.
\end{equation*}
To ensure that $Q_i$ do not wander off to $\partial B_{4r_1}(0)$, we consider the projection onto $\overline{B_{3r_1}(0)}$ denoted by $\pi$. By direct computation, our choice of $r_1>0$ implies that $\pi_{\#}Q_i \in \mathcal{A}$ and  
\begin{equation*}
    F(\pi_{\#}Q_i) \leq F(Q_i).
\end{equation*}
Therefore, by replacing $Q_i$ with the modified minimizing sequence $\pi_{\#}Q_i$, we can obtain a (subsequential) limit $\pi_{\#}Q_i \to Q \in \mathcal{A}$ which is a minimizer. \\

Now take any such minimizer $Q \in \mathcal{A}$. It is clear that $Q$ is $F$-stationary in $B_{4r_1}(0) \setminus \Sigma \cap \partial B_{3r_1}(0)$ since it is an $F$-functional minimizer in $\mathcal{A}$. Moreover, since 
\begin{equation*}
    F(\pi_{\#}Q) < F(Q)
\end{equation*}
whenever $\textup{spt}Q \cap B_{4r_1}(0) \setminus \overline{B_{3r_1}(0)} \neq \emptyset$, we see that any minimizer $Q$ has to be supported inside $\overline{B_{3r_1}(0)}$. \\

We now argue that $\textup{spt}Q \subset \Sigma$. Indeed, if $\textup{spt}Q \setminus \Sigma  \neq \emptyset$, then by Proposition \ref{inner and outer self shrinkers} and our choice of $r_1 = \frac{r_0}{100}$, we can find an inner self-shrinker $\Lambda^*_{\theta}$ for some $* = \pm$ and $\theta > 0$ so that $\textup{spt}Q \cap \Lambda^*_{\theta} \neq \emptyset$ and $\textup{spt}Q$ lies on one side of $\Lambda^*_{\theta}$. Since $\Lambda^*_{\theta}$ is smooth and both $\Lambda^*_{\theta}$ and $Q$ are $F$-stationary near the contact point $q$ (note that $\Lambda^*_{\theta}\cap \textup{spt}Q \subset \overline{B_{3r_1}(0)} \setminus \Sigma$), by the strong maximum principle \cite{32ee7552-680d-393e-a34d-5360fdd521a0}, we see that $\Lambda^*_{\theta} \cap B_{4r_1}(0) \subset \textup{spt}Q$ which contradicts $\textup{spt}Q \subset \overline{B_{3r_1}(0)}$. \\

Now that $\textup{spt}Q \subset \Sigma$, constancy theorem for integral currents (see \cite{simon1984lectures}) together with the boundary condition $\partial Q = \partial \hat{S}$ implies that $Q \equiv \hat{S}$.
Since $Q$ is arbitrary, we conclude that $\hat{S}$ is the unique $F$-functional minimizer in $\mathcal{A}$. By our previous discussions, this implies \eqref{desired goal in pseudolocality proof} for $t < 0$. In particular, we have
\begin{equation}\label{negative time identification}
    \mu^{\infty}_t \equiv \mathcal{H}^{d}\lfloor \Sigma \text{ for }t \in (-\frac{3}{2}lr_1^2, 0). 
\end{equation}

Once we have \eqref{negative time identification}, the same holds for $t \in [0, \frac{3}{2}lr_1^2)$. By using the Hardt-Simon leaves as barriers, the avoidance principle (see Appendix E in \cite{Chodosh2023-yl}) implies that $\textup{spt}\mu^{\infty}_t \subset \Sigma$ for positive times. Combining this with unit-regularity of $\mathcal{M}^{\infty}$, we finally obtain \eqref{desired goal in pseudolocality proof} for all $t \in (-\frac{3}{2}lr_1^2, \frac{3}{2}lr_1^2)$; thus, completing the proof of Theorem \ref{pseudolocality for brakke flows near cones}. 
\end{proof}
Now that the desired form of pseudolocality theorem is recovered in the current setting, we can obtain the graphical radius estimate and the weighted $C^0$ estimate by simply following the arguments in \cite{park2026ancient}. We work with the parabolic rescaling of $\mathcal{M}$ defined by 
\begin{equation}\label{definition of parabolic rescaling}
   \Tilde{\mathcal{M}} :=  (\Tilde{\mu}_{\tau})_{\tau \in (-\infty,0)} = (e^{\frac{\tau}{2}}\mu_{-e^{-\tau}})_{\tau \in (-\infty, 0)}.
\end{equation}We first recall the definition of the graphical radius of the rescaled flow $\Tilde{\mathcal{M}}$. 
\begin{definition}[c.f. Definition 3.6 in \cite{park2026ancient}]\label{definition of graphical radius}
    Let $\Tilde{\mathcal{M}}$ be the rescaled unit-regular integral Brakke flow given by \eqref{definition of parabolic rescaling}. For each sufficiently small $\eta$, we define $ r(\tau;\eta)$ to be the infimum among all $r > 0$ so that for each $s \leq \tau$, $\Tilde{\mu}_{s} \lfloor \mathbf{R}^{d+1} \setminus B_{r}(0)$ is smooth and graphical over $\Sigma_{2r, \infty} \subset \mathcal{D}_{s} \subset \Sigma$ with the normal graph function satisfying $\|u_{s}\|^*_{C^3(\Sigma_{2r, \infty})} \leq \eta$.
\end{definition}
\begin{remark}\label{rough graphicality over Sigma }
    By the same proof as in Lemma 3.1 and Proposition 3.2 in \cite{park2026ancient}, we see that $\lambda(\Tilde{\mathcal{M}}) \leq \lambda(\Sigma)$ and $r(\tau; \eta)$ is well defined for all sufficiently negative times for each $\eta \in (0, \overline{\eta})$ for some $\overline{\eta}(n,m) \in (0, \frac{1}{100})$. Moreover, it converges to $0$ as $\tau \to -\infty$ for each given $\eta$.
\end{remark}
\begin{proposition}[c.f. Propositions 3.8 and 3.9 in \cite{park2026ancient}]\label{graphical radius estimate}
There exist $\overline{r} =\overline{r}(n,m) > 0$, $\overline{\eta} = \overline{\eta}(n,m) \in (0, \frac{1}{100})$ and $c_0 = c_0(n,m) > 0$ so that the following holds: let $\mathcal{M}$ be an ancient unit-regular integral Brakke flow in Theorem \ref{main theorem2 : classification of ancient flows on one side of cone} and let $\Tilde{\mathcal{M}}$ be its parabolic rescaling given by \eqref{definition of parabolic rescaling}. Define 
\begin{equation}\label{initial core body l2 }
    \rho_0(\tau) := \sup_{s \leq \tau}\| u_s\|_{L^2_w(\Sigma_{\overline{r},2 \overline{r}})}
\end{equation}
which is well defined for all sufficiently negative times by Remark \ref{rough graphicality over Sigma }. Then, for any $\eta \in (0, \overline{\eta})$, there exists $C_0  = C_0(n,m, \eta) > 0$ so that for all sufficiently negative $\tau$, we have
\begin{equation*}
    r(\tau;\eta) \leq C_0\rho_0(\tau)^{\frac{1}{1 - \alpha}},
\end{equation*}
where $\alpha\in [-2,-1)$ is given by \eqref{definition of alpha}. Furthermore, for every \begin{equation*}
        x \in \Sigma, \ C_0(\sup_{s \leq \tau}\|u_s\|_{L^2_w(\Sigma_{\frac{\overline{r}}{2}, 2\overline{r}})})^{\frac{1}{1 - \alpha}} \leq |x| \leq \overline{r},
    \end{equation*}
    we have the weighted $C^0$ estimate
    \begin{equation}\label{weighted C0 estimate inner region }
        \frac{|u_{\tau}(x)|}{|x|} \leq c_0\sup_{s \leq \tau}\|u_s\|_{L^2_w(\Sigma_{\frac{\overline{r}}{2}, 2\overline{r}})}|x|^{\alpha - 1}.
    \end{equation}
\end{proposition}
\begin{proof}[Proof of Propositions \ref{graphical radius estimate}]
   The proof is the same as in Proposition 3.8 and 3.9 in \cite{park2026ancient}, except that we use Theorem \ref{pseudolocality for brakke flows near cones} instead of Proposition 3.4 in \cite{park2026ancient}.
\end{proof}
\subsection{Inner-outer estimate}
In this subsection, we prove a slight variant of the inner-outer estimate (Proposition 4.3 in \cite{park2026ancient}) that is applicable without global smoothness. The proof of the original inner-outer estimate uses the inner self-shrinker foliation to run a calibration argument. However, since a calibration argument requires some level of smoothness of the given hypersurface, the usual argument cannot directly apply to the possibly singular setting. As a remedy, we simply cut out the singular region and paste in a smooth piece of the Hardt-Simon leaf \cite{hardt1985area} of the right scale to the remaining regular part, and then go through the integration by parts on the modified hypersurface. The point is that although this will introduce an extra error term proportional to the size of the singular part, we can still compare it with the regular part of the flow and control it using the graphical radius estimate (Proposition \ref{graphical radius estimate}). \\

We precisely state and prove the proposed variant of the inner-outer estimate. Just as in Definition \ref{definition of graphical radius}, we define the graphical radius of an arbitrary Radon measure in $\mathbf{R}^{d+1}$. 
\begin{definition}[c.f. Definition 4.2 in \cite{park2026ancient}]\label{graphical radius estimate for general Radon measure}
Let $\mu$ be a Radon measure in $\mathbf{R}^{d+1}$. Then for each $\eta \in (0, \frac{1}{100})$, we define
\begin{equation*}
    r(\eta ; \mu) := \inf \{ r > 0\ | \ \mu \lfloor \mathbf{R}^{d+1}\setminus B_r(0) \text{ is smooth and graphical over $\Sigma_{2r, \infty} \subset \mathcal{D}$ with $\|u\|^*_{C^1(\Sigma_{2r, \infty})} \leq \eta$} \}.
\end{equation*}
We set $r(\eta ; \mu) = \infty$ if the above set is empty.
\end{definition}
\begin{proposition}[c.f. Proposition 4.3 in \cite{park2026ancient}]\label{inner-outer estimate}There exist $\overline{\eta}(n,m) > 0$, $C(n,m) > 0$ and $\overline{r}(n,m) > 0$ with the following property: suppose $\mu$ is a Radon measure in $\mathbf{R}^{d+1}$ with the entropy bound
\begin{equation}\label{entropy bound condition in inner outer estimate}
    F(\mu) \leq \lambda(\mu) \leq F(\Sigma).
\end{equation}
Then, for any $r > 0$ so that $100r(\eta ; \mu) \leq r \leq 2r \leq \overline{r}$ and $\eta \in (0, \overline{\eta})$, we have
\begin{align*}
           \frac{1}{r^2}&\int_{\Sigma_{r, 2r}}u^2e^{-\frac{|x|^2}{4}}d\mathcal{H}^{d} + \int_{\Sigma_{r, \infty}}|\nabla^{\Sigma}u|^2e^{-\frac{|x|^2}{4}}d\mathcal{H}^{d} 
           \\ & + \int_{\Sigma_{ r, \infty}}u^2(|x|^2 + \frac{1}{|x|^2})e^{-\frac{|x|^2}{4}}d\mathcal{H}^{d} \leq C(n,m)(\int_{\Sigma_{2r,\infty}}u^2e^{-\frac{|x|^2}{4}}d\mathcal{H}^{d} + r(\eta ; \mu)^{d}).
      \end{align*}
Here, $u$ is the normal graph function over $\Sigma$ which is well defined by Definition \ref{graphical radius estimate for general Radon measure} and the choice of $r > 0$.
\end{proposition}
\begin{remark}
    Compared to the original inner-outer estimate in \cite{park2026ancient}, there are two modifications. The first is the extra error term $r(\eta ; \mu)^{d}$ on the right hand side. This is due to the possibility that $\mu$ might not be smooth globally. The second change is that the current inner-outer estimate is valid up to $d = 7$, while in \cite{park2026ancient}, the estimate was valid up to $d = 9$. This is a simple result of sharpening the coefficients. 
\end{remark}
\begin{proof}[Proof of Proposition \ref{inner-outer estimate}] The proof follows the same line of arguments as in \cite{park2026ancient}, except that we sharply estimate the coefficients of various integrals and deal with the possibly singular part of $\mu$ with an additional argument. To find the desired constants $\overline{\eta}$ and $\overline{r}$, we will initially choose any small enough constants and will impose further assumptions on these constants. The final constants will be chosen so that they satisfy all the imposed assumptions.\\

We first set $ \overline{\eta} \in (0, \frac{1}{100})$ and $\overline{r}(n,m) \leq \frac{r_0(n,m)}{100}$ with $r_0(n,m) > 0$ given by Proposition \ref{inner and outer self shrinkers}. For convenience, we setup some notation that will be used in this proof. For a given $l > 0$, we split $\mathbf{R}^{d+1} = \mathbf{R}^n\times \mathbf{R}^m$ into two regions defined by
    \begin{equation*}
        D_{0,l} := \{(x, y) \in \mathbf{R}^n\times \mathbf{R}^m \ | \ |y| + \sqrt{\frac{n-1}{m-1}}|x| \leq (\sqrt{\frac{m-1}{n+m-2}} + \frac{n-1}{\sqrt{(n+m-2)(m-1)}})l \}
    \end{equation*}
    and
    \begin{equation*}
        D_{l,\infty} := \mathbf{R}^{n+m} \setminus D_{0,l}.
    \end{equation*}
    In other words, $D_{0,l}$ is the set of all points whose projections onto the minimal cone $\Sigma$ are contained in $B_l(0)$.\\

    Choose any $r \leq l \leq 2r$ and define 
    \begin{equation*}
        \mu_{0,l} := \mu \lfloor D_{0,l}, \ \mu_{l,\infty} : = \mu \lfloor D_{l, \infty}, 
    \end{equation*}
    and
    \begin{equation*}
        F_{0,l}(\mu):= (4\pi)^{\frac{d}{2}}F(\mu_{0,l}), \ F_{l, \infty}(\mu) := (4\pi)^{\frac{d}{2}}F(\mu_{l, \infty}).
    \end{equation*}
    We also define $F_{0,l}(\Sigma), F_{l, \infty}(\Sigma)$ similarly. The entropy bound \eqref{entropy bound condition in inner outer estimate} implies
    \begin{equation*}
        F_{0,l}(\mu) - F_{0,l}(\Sigma) \leq F_{l, \infty}(\Sigma) - F_{l, \infty}(\mu).
    \end{equation*}
    We first estimate $  F_{l, \infty}(\Sigma) - F_{l, \infty}(\mu)$. Since $100 r(\eta ; \mu) \leq r \leq l$, $\mu \lfloor D_{l, \infty}$ is smooth and graphical over $\Sigma$. Thus, we can repeat the argument in \cite{park2026ancient}. This implies that for every small $\epsilon > 0$, by possibly making $\overline{\eta}(n,m,\epsilon) > 0$ smaller, we have
\begin{align*}
  F_{l,\infty}(\Sigma) - F_{l, \infty}(\mu)  & \leq \int_{\Sigma_{l, \infty}}(\frac{1}{3}u^2 + \frac{d-1+2\epsilon}{2}\frac{u^2}{|x|^2} - (\frac{1}{2} - 2\epsilon)|\nabla u|^2)e^{-\frac{|x|^2}{4}}d\mathcal{H}^{d} 
\end{align*}
whenever $\eta \in (0, \overline{\eta})$. We now use slightly modified versions of the Poincar\'e type inequalities proved in Lemma 4.5 in \cite{park2026ancient}. For any smooth function defined on $\Sigma_{r, \infty}$ denoted by $v$ that has at most polynomial growth in $|x|$ as $|x| \to \infty$, we have 
\begin{equation}\label{first Poincare inequality}
    \begin{aligned}
        \int_{\Sigma_{r, \infty}}\frac{v^2}{|x|^2}e^{-\frac{|x|^2}{4}}d\mathcal{H}^{d} \leq & \frac{1}{d-2}\int_{\Sigma_{r, \infty}}v^2e^{-\frac{|x|^2}{4}}d\mathcal{H}^{d} + \frac{4}{(d-2)^2}\int_{\Sigma_{r, \infty}}|\nabla v|^2e^{-\frac{|x|^2}{4}}d\mathcal{H}^{d} \\ &- \frac{2}{d-2}\int_{\partial \Sigma_{r, \infty}}\frac{v^2}{|x|}e^{-\frac{|x|^2}{4}}d\mathcal{H}^{d-1},
    \end{aligned}
\end{equation}
and
\begin{align}
\label{second Poincare type inequality}
    \int_{\Sigma_{r, \infty}}v^2|x|^2e^{-\frac{|x|^2}{4}}d\mathcal{H}^{d} \leq 4\int_{\partial \Sigma_{r, \infty}}|x|v^2e^{-\frac{|x|^2}{4}}d\mathcal{H}^{d-1} + 4d\int_{\Sigma_{r, \infty}}(v^2 + |\nabla v|^2)e^{-\frac{|x|^2}{4}}d\mathcal{H}^{d}.
\end{align}
These inequalities are proved exactly the same way as in Lemma 4.5 in \cite{park2026ancient}, except that when using Young's inequality in the proof of \eqref{first Poincare inequality}, we use the coefficients
    \begin{equation*}
        |4v\partial_sv s^{d-2}| \leq (d-2)v^2s^{d-3} + \frac{4}{(d-2)}(\partial_sv)^2s^{d-1}
    \end{equation*}
    instead of
    \begin{equation*}
        |4v\partial_sv s^{d-2}| \leq (\frac{3d}{2}-4)v^2s^{d-3} + \frac{8}{3d-8}(\partial_sv)^2s^{d-1}.
    \end{equation*}
By using \eqref{first Poincare inequality}, we obtain
\begin{align*}
  F_{l,\infty}(\Sigma) - F_{l, \infty}(\mu)  & \leq \int_{\Sigma_{l, \infty}}(\frac{1}{3}u^2 + \frac{d-1+2\epsilon}{2}\frac{u^2}{|x|^2} - (\frac{1}{2} - 2\epsilon)|\nabla u|^2)e^{-\frac{|x|^2}{4}}d\mathcal{H}^{d} \\ & \leq (\frac{2(d-1 + 2\epsilon)}{(d-2)^2} - (\frac{1}{2} - 2\epsilon))\int_{\Sigma_{l, \infty}}|\nabla u|^2e^{-\frac{|x|^2}{4}}d\mathcal{H}^{d} \\ & \ \ \ \ + 2\int_{\Sigma_{l, \infty}}u^2e^{-\frac{|x|^2}{4}}d\mathcal{H}^{d} - \frac{d - 1 + 2\epsilon}{d-2}\int_{\partial \Sigma_{l, \infty}}\frac{u^2}{|x|}e^{-\frac{|x|^2}{4}}d\mathcal{H}^{d-1}. 
\end{align*}
Since $d = n+m-1 \geq 7 $, we can choose a small $\epsilon > 0$ depending only on $d \geq 7$ so that
\begin{equation*}
    \frac{2(d-1 + 2\epsilon)}{(d-2)^2} - (\frac{1}{2} - 2\epsilon) < 0, \ \frac{d - 1 + 2\epsilon}{d-2} > 1.
\end{equation*}
Fixing any such $\epsilon > 0$ implies that we can find $\overline{\eta}(n,m) \in (0, \frac{1}{100})$ so that whenever $\eta \in (0, \overline{\eta})$,
\begin{equation}\label{outer integral estimate final form innerouter estiamte}
    F_{l, \infty}(\Sigma) - F_{l, \infty}(\mu) \leq 2\int_{\Sigma_{l, \infty}}u^2e^{-\frac{|x|^2}{4}}d\mathcal{H}^d - c_0\int_{\Sigma_{l, \infty}}|\nabla u|^2e^{-\frac{|x|^2}{4}}d\mathcal{H}^{d}  - (1 + c_0)\int_{\partial \Sigma_{l, \infty}}\frac{u^2}{|x|}e^{-\frac{|x|^2}{4}}d\mathcal{H}^{d-1}
\end{equation}
for some $c_0(n,m) > 0$. \\

We now turn to $F_{0,l}(\mu) - F_{0,l}(\Sigma)$. Under our initial assumption $\overline{r}(n,m) \leq \frac{r_0}{100}$, the inner self-shrinkers together with the cone foliate the ball $B_{100\overline{r}}(0)$. Following the notations in the proof of Proposition 4.3 in \cite{park2026ancient}, we define the unit normal vector field to the inner self-shrinkers $\nu_{fol}$ in $B_{100\overline{r}}(0) \setminus \{0\}$. The idea is to use calibration argument with the inner self-shrinker foliation. However, we do not know if $\mu$ is smooth near the origin. Therefore, we cut out parts of $\mu$ inside $D_{0, 2r(\eta ; \mu)}$ and paste in a smooth cap which is the inner part of a properly chosen Hardt-Simon leaf to create a smooth hypersurface that differs to the original measure $\mu$ by a small factor. To make this more precise, we further decompose $\mu \lfloor D_{0,l}$ into
\begin{equation*}
    \mu_{D_{0,l}} = \mu \lfloor D_{0,l} \setminus D_{0,2r(\eta ; \mu)} + \mu \lfloor D_{0,2r(\eta ; \mu)}.
\end{equation*}
By the definition of $r(\eta ; \mu)$ in Definition \ref{graphical radius estimate for general Radon measure}, the first measure is just the $d$-dimensional Hausdorff measure restricted onto a smooth hypersurface that is a graph of some $u \in C^1(\Sigma_{2r(\eta;\mu), \infty})$ with $\|u\|^*_{C^1} \leq \eta$. We now take any Hardt-Simon leaf $\Sigma^+_c$ (see \eqref{definition of Hardt-Simon leaf}) so that $r( \eta ; \mathcal{H}^d \lfloor H_{\Sigma^+_c}) \leq r(\eta ; \mu)$. Such choice is always possible by choosing $c \approx_{n,m,\eta} r(\eta ; \mu)$. By using a cutoff function to paste $\Sigma^+_c \cap B_{3r(\eta ; \mu)}(0)$ with the normal graph of $u$, we can construct a smooth hypersurface denoted by $\hat{M}$ so that $\mu \lfloor D_{0,l} \setminus D_{0,3r(\eta ; \mu)}$ agrees with $\mathcal{H}^d\lfloor \hat{M}\cap (D_{0,l} \setminus D_{0,3r(\eta ; \mu)})$. Moreover, the entropy bound \eqref{entropy bound condition in inner outer estimate} implies the inner region mass bound
\begin{equation*}
     \mu \lfloor D_{0,2r(\eta ; \mu)}(\mathbf{R}^{d+1}) \leq C(n,m) r(\eta ; \mu)^d.
\end{equation*}
As a consequence, we see that the two measures $\mu_{0, l}$ and $\mathcal{H}^d \lfloor \hat{M} \cap D_{0, l}$ agree outside $D_{0, 3r(\eta ; \mu)}$ and differ by a measure of total mass $\leq C(n,m)r(\eta ; \mu)^d$. In particular, this implies that
\begin{equation}\label{inner integral with extra error}
    F_{0,l}(\hat{M}) - F_{0,l}(\Sigma) \leq F_{0,l}(\mu) - F_{0,l}(\Sigma) + C(n,m)r(\eta ; \mu)^d.
\end{equation}
Now that $\hat{M}$ is smooth, we can apply a calibration argument as in \cite{park2026ancient} to estimate $F_{0,l}(\hat{M}) - F_{0,l}(\Sigma)$ from below. Using the fact that $\hat{M}$ agrees with the original $\mu$ in $D_{3r(\eta ; \mu), \infty}$ and $100r(\eta ; \mu) \leq l \leq \frac{r_0}{100}$ with $r_0$ in Proposition \ref{inner and outer self shrinkers}, the same computation as in \cite{park2026ancient} implies that 
\begin{equation}\label{conseuqence of divergence theorem}
    F_{0,l}(\hat{M}) - F_{0, l}(\Sigma) \geq -\int_{\omega \in T_{n,m}}\int_0^{|u(l\omega)|}|\omega \cdot \nu_{fol}|e^{-\frac{l^2}{4}}l^{d-1}dtd\sigma(\omega),
\end{equation}
where $T_{n,m} = \Sigma \cap \partial B_1(0)$ and $\nu_{fol}$ is evaluated at 
\begin{equation*}
    l\omega \pm t\nu_{\Sigma}(l\omega)
\end{equation*}
for $0 \leq t \leq |u(l\omega)|$. Here, the sign $\pm$ depends on $\omega \in T_{n,m}$ and $\nu_{\Sigma}$ is the unit normal vector field along $\Sigma \setminus \{0\}$ pointing inwards of $\Omega_+$ (see Section \ref{preliminary section}). \\

We now estimate $|\omega \cdot \nu_{fol}|$ in \eqref{conseuqence of divergence theorem} at each $ l\omega \pm t\nu_{\Sigma}(l\omega)$ for $0 \leq t \leq |u(l\omega)|.$ To do so, we recall the asymptotics formulas of inner self-shrinkers (Proposition 7.6 in \cite{park2026ancient}). For a small $\epsilon> 0$ that will be determined later, we can find a $\delta = \delta(n,m, \epsilon) > 0$ so that whenever $x \in \partial\Sigma_{l, \infty}$ and 
\begin{equation*}
    l \leq \delta, \frac{\theta}{l} \leq \delta, 
\end{equation*}
parts of the inner self-shrinker $\Lambda^*_{\theta}$ in Proposition \ref{inner and outer self shrinkers} can be written as a normal graph over $\Sigma$ with the normal graph function $\hat{u}_{\theta}$ defined near $x$. Furthermore, it satisfies the asymptotics formula
 \begin{equation}\label{C0 estimate for inner self shrinker}
        |\hat{u}_{\theta}(x) - c_*\theta^{1 - \alpha}|x|^{\alpha}| \leq \epsilon\theta^{1 - \alpha}|x|^{\alpha},
    \end{equation}
    and
    \begin{equation}\label{C1 estimate for inner self shrinker}
        |\hat{u}_{\theta}'(x) - \alpha c_*\theta^{1 - \alpha}|x|^{\alpha - 1}| \leq \epsilon \theta^{1 - \alpha}|x|^{\alpha - 1},
    \end{equation}
    where $\alpha  \in [-2, -1)$ is given by \eqref{definition of alpha} and $c_* = c_*(n,m) \neq 0$ for $* = \pm$. \\

By possibly shrinking $\overline{r}(n,m,\epsilon) > 0$ and $\overline{\eta}(n,m, \epsilon) \in (0, \frac{1}{100})$, we can find a unique $\theta \in (0, \theta_0)$ so that
\begin{equation*}
    l\omega \pm t \nu_{n,m}(\omega) \in \Lambda^{\pm}_{\theta}
\end{equation*}
 for each $0 < t \leq |u(l\omega)|$. Moreover, by \eqref{C0 estimate for inner self shrinker} and \eqref{C1 estimate for inner self shrinker}, such $\theta$ has to satisfy
\begin{equation*}
    (|c_*| - \epsilon)\theta^{1 - \alpha}l^{\alpha} \leq t, \ |\hat{u}_{\theta}'(l\omega) | \leq  (|\alpha||c_*| + \epsilon)\theta^{1 - \alpha}l^{\alpha-1}.
\end{equation*}
Therefore, at each $l\omega \pm t \nu_{n,m}(\omega)$, we have 
\begin{equation}\label{estimate for integrand in inner integral}
    |\omega \cdot \nu_{fol}|  = \frac{|\hat{u}_{\theta}'|}{\sqrt{1 + (\hat{u}_{\theta}')^2}}(l\omega) \leq (|\alpha||c_*| + \epsilon)(\frac{\theta}{l})^{1-\alpha} \leq \frac{|\alpha||c_*| +\epsilon}{|c_*| -\epsilon}\frac{t}{l}.
\end{equation}
Combining \eqref{estimate for integrand in inner integral} with \eqref{conseuqence of divergence theorem} implies
\begin{equation*}
F_{0,l}(\hat{M}) - F_{0, l}(\Sigma) \geq  - \frac{|\alpha|c + \epsilon}{2c - 2\epsilon}\int_{\partial \Sigma_{l, \infty}}\frac{u^2}{|x|}e^{-\frac{|x|^2}{4}}d\mathcal{H}^{d-1}(x)
\end{equation*}
for some constant $c = c(n,m) > 0$. \\

Combining the above inequality with \eqref{inner integral with extra error} and \eqref{outer integral estimate final form innerouter estiamte} implies that for small $\epsilon > 0$, there exist $\overline{r}(n,m, \epsilon) > 0$ and $\overline{\eta}(n,m,\epsilon)$ so that for all $\eta \in (0, \overline{\eta})$, $100r(\eta ; \mu) \leq  r \leq l \leq 2r \leq \overline{r}$, we have
\begin{align*}
   (1 + c_0 -\frac{|\alpha|c + \epsilon}{2c - 2\epsilon} )\int_{\partial \Sigma_{l, \infty}}\frac{u^2}{|x|}e^{-\frac{|x|^2}{4}}d\mathcal{H}^{d-1} + c_0\int_{\Sigma_{l, \infty}}|\nabla u|^2e^{-\frac{|x|^2}{4}}d\mathcal{H}^{d} \leq 2\int_{\Sigma_{l, \infty}}u^2e^{-\frac{|x|^2}{4}}d\mathcal{H}^d + C r(\eta ; \mu)^d 
\end{align*}
where the positive constants $c, c_0, C$ only depend on $n,m$. Since $\alpha \in [-2, -1)$ and $c > 0$, we can choose some $\epsilon > 0$ only depending on $n,m$ so that
\begin{equation*}
    1 + c_0 -\frac{|\alpha|c + \epsilon}{2c - 2\epsilon}  > 0.
\end{equation*}
Fixing such a constant $\epsilon > 0$ would then fix $\overline{r}(n,m) > 0$ and $\overline{\eta}(n,m) \in (0, \frac{1}{100})$ so that 
\begin{equation}\label{boundary slice integral estimate}
    \int_{\partial \Sigma_{l, \infty}}\frac{u^2}{|x|}e^{-\frac{|x|^2}{4}}d\mathcal{H}^{d-1} + \int_{\Sigma_{l, \infty}}|\nabla u|^2e^{-\frac{|x|^2}{4}}d\mathcal{H}^{d} \leq C(n,m)(\int_{\Sigma_{l, \infty}}u^2e^{-\frac{|x|^2}{4}}d\mathcal{H}^d + r(\eta ; \mu)^d)
\end{equation}
for $r \leq l \leq 2r$. Once the above estimate is obtained, we simply repeat the argument in \cite{park2026ancient} to finish the proof of Proposition \ref{inner-outer estimate}.
\end{proof}
\subsection{Unique asymptotics in the parabolic region}
In this final subsection, we recover the unique asymptotics result (Theorem 1.1 in \cite{park2026ancient}) in our current setting. Since we have recovered the key analytical tools, namely the graphical radius estimate, weighted $C^0$ estimate (Proposition \ref{graphical radius estimate}) and the inner-outer estimate (Proposition \ref{inner-outer estimate}), repeating the arguments in Section 5 in \cite{park2026ancient} recovers the unique asymptotics result in the current more general setting (Proposition \ref{unique asymptotics of flows}).
\begin{definition}\label{definition of cutoff function radius}
    Let $\mathcal{M}$ be an ancient unit-regular integral Brakke flow in Theorem \ref{main theorem2 : classification of ancient flows on one side of cone}. We define for each sufficiently negative $\tau$, 
    \begin{equation*}
        \rho(\tau) := \sup_{s \leq \tau}\|u_s\|_{L^2_{w}(\Sigma_{r_1, R_1})}.
    \end{equation*}
The fixed constants $0 < r_1 < R_1 < \infty$ are chosen as follows. We choose $r_1 = r_1(n,m) = \frac{\overline{r}}{100} > 0$ with $\overline{r}(n,m) > 0$ being the smallest $\overline{r}$ among all those in Proposition \ref{graphical radius estimate} and Proposition \ref{inner-outer estimate} for some fixed $\eta = \overline{\eta}(n,m) \in (0, \frac{1}{100})$. We choose $R_1 = R_1(n,m)> 100$ so that $R_1 > R_0$ with $R_0 > 0$ given by Proposition \ref{inner and outer self shrinkers} and that $\rho(\tau) \geq \rho_0(\tau)$ with $\rho_0(\tau)$ given by \eqref{initial core body l2 }. In particular, we can apply Proposition \ref{graphical radius estimate} with $\rho(\tau) > 0$ instead of $\rho_0$. 
\end{definition}
\begin{remark}
    Note that for any $\tau$ sufficiently negative, the smooth normal graph function $u_s$ is well defined over $\Sigma_{r_1, R_1}$ and is uniformly bounded in $C^3$ for all $s \leq \tau$ by Proposition \ref{graphical radius estimate}. Therefore, $\rho(\tau) < \infty$ is well defined for all sufficiently negative $\tau$.
\end{remark}
We first show that $\rho(\tau)$ is strictly positive for all sufficiently negative $\tau$ unless $\mathcal{M} \equiv \mathcal{M}^{\Sigma}\lfloor \{t < 0\}$. This is a direct consequence of the avoidance principle against self-shrinker barriers in Proposition \ref{inner and outer self shrinkers}.  
\begin{lemma}\label{cutoff radius is positive unless equal to hardt-simon leaf}
Let $\mathcal{M}$ be as in Theorem \ref{main theorem2 : classification of ancient flows on one side of cone} and consider $\rho(\tau)$ in Definition \ref{definition of cutoff function radius}. If there exists $\tau < 0$ so that $\rho(\tau) = 0$, then $\mathcal{M} \equiv \mathcal{M}^{\Sigma}\lfloor \{t < 0\}$.
\end{lemma}
\begin{proof}[Proof of Lemma \ref{cutoff radius is positive unless equal to hardt-simon leaf}]
    Fix any such $\tau < 0$. This means that for all $s \leq \tau$, $u_s$ is well defined over $\Sigma_{r_1, R_1}$ and is identically zero. By the choice of $r_1 < R_1$ in Definition \ref{definition of cutoff function radius}, we have $r_1 < r_0$ and $R_0 < R_1$.
Therefore, one can use any one of the inner self-shrinkers and any one of the `trumpets' in Proposition \ref{inner and outer self shrinkers} as barriers. This implies that for all $s \leq \tau$, $\textup{spt}\mu_s \subset \Sigma$. The avoidance principle with Hardt-Simon leaves as barriers implies that  $\textup{spt}\mu_s \subset \Sigma$ remains true for all time. The unit-regularity together with the fact that $\mathcal{M}$ is asymptotic to a multiplicity one $\Sigma$ implies that $\mathcal{M} \equiv \mathcal{M}^{\Sigma}\lfloor \{t < 0\}$.
\end{proof}
From now on, we shall assume that $\mathcal{M} \neq \mathcal{M}^{\Sigma}\lfloor \{t < 0\}$, i.e., $\rho(\tau) > 0$. We define the cutoff function and the truncated normal graph function as follows. 
\begin{definition}\label{Definition of cutoff and truncated graph function}Let $\mathcal{M}$ be as in Theorem \ref{main theorem2 : classification of ancient flows on one side of cone} with $\mathcal{M} \neq \mathcal{M}^{\Sigma}\lfloor \{t < 0\}$. Define the cutoff function
\begin{equation*}
    \xi_{\tau}(x) := \xi(\frac{|x|}{r(\tau)}), \ r(\tau) := \rho^{\frac{1}{100}}(\tau).
\end{equation*}
Here, $\rho(\tau)$ is given by Definition \ref{definition of cutoff function radius} and $\xi \in C^{\infty}([0, \infty) ; [0,1])$ so that $\xi(r) = 0$ when $r \leq 1$ and $\xi(r) = 1$ when $r \geq 2$. Define the truncated normal graph function 
\begin{equation*}
    \Tilde{u}_{\tau} := u_{\tau}\xi_{\tau}.
\end{equation*}    
\end{definition}
\begin{remark}\label{regularity and derivative estimate of r(tau)}
    Under the assumption $\mathcal{M} \neq \mathcal{M}^{\Sigma}\lfloor \{t < 0\}$, $\rho(\tau) > 0$. This means that for each $\tau$, the supremum in the definition of $\rho(\tau)$ is actually attained. As a consequence, $\rho(\tau)$ is locally Lipschitz. Therefore, $r(\tau)$ is also locally Lipschitz and almost everywhere differentiable with derivative given by
    \begin{equation}\label{derivative of graphical radius function for localization}
    \frac{d}{d\tau}r(\tau) = \frac{d}{ds}(\|u_s\|^{ \frac{1}{100}}_{L^2_w(\Sigma_{r_1, R_1})}),
\end{equation}
where $s \leq \tau$ is where the maximum is attained. Following the arguments in Lemma 5.2 in \cite{park2026ancient}, we can estimate $r'(\tau)$. Using the self-shrinkers in Proposition \ref{inner and outer self shrinkers} as barriers together with standard interior Schauder estimate implies
\begin{equation*}
    \sup_{s \leq \tau}\|u_s\|_{C^{10}(\Sigma_{r_1, R_1})} \leq C_0\rho(\tau).
\end{equation*}
This implies that $ 0 \leq r'(\tau) \leq C_0r(\tau)$ for some $C_0(n,m) > 0$. Furthermore, the proof of Lemma 5.2 in \cite{park2026ancient} also implies 
\begin{equation}\label{weighted C2 estimate for innerouter estimate}
    \|u_{\tau}\|_{C^2_w(\Sigma_{r(\tau),\infty})} \leq C_0\rho^{\frac{1}{4}}(\tau).
\end{equation}
\end{remark}
We are now ready to run the localized linearization argument to compute the asymptotics of the truncated graph function $\Tilde{u}_{\tau}$. Recall from Section \ref{preliminary section} that the linearized rescaled mean curvature operator $L$ in \eqref{linearzed RMCF at cone} is symmetric and coercive in the Gaussian weighted $L^2$ space given by \eqref{Gaussian weighted Lw space definition}. Then, by standard elliptic theory, the function space $L^2_w$ is decomposed into the positive / zero / negative eigenspaces of $L$ denoted by 
\begin{equation*}
    L^2_w = H_+ \oplus H_0 \oplus H_-.
\end{equation*}
We define $U^+_{\tau}, U^0_{\tau}, U^-_{\tau}$ to be the $L^2_w$-orthogonal projection of $\Tilde{u}_{\tau}$ onto $H_+$, $H_0$, $H_-$ respectively. We now compute how each projection evolves in $\tau$.
\begin{proposition}[c.f. Proposition 5.3 in \cite{park2026ancient}]\label{evolution equation of truncated graph function}
    Let $\Tilde{u}_{\tau}$ be the truncated normal graph function defined in Definition \ref{Definition of cutoff and truncated graph function} and let $U^+_{\tau}, U^0_{\tau}, U^-_{\tau}$ be the $L^2_w$-projections of $\Tilde{u}_{\tau}$ onto $H_+$, $H_0$,  $H_-$ respectively. Then, there exist $p = p(n,m) > 0$, $\lambda_0(n,m) < 0$ so that for all sufficiently negative $\tau$, 
    \begin{equation}
        \|\partial_{\tau}U^*_{\tau} - LU^*_{\tau}\|_{L^2_w} \leq C_0\rho^{p}(\tau)(\rho(\tau) + \|U^+_{\tau}\|_{L^2_w}+ \|U^0_{\tau}\|_{L^2_w}+ \|U^-_{\tau}\|_{L^2_w}) \text{ for }* = +,0,
    \end{equation}
    and
    \begin{equation}
        \partial_{\tau}\|U^-_{\tau}\|^2_{L^2_w} \leq \lambda_0 \|U^-_{\tau}\|^2_{L^2_w} +  C_0\rho^{2p}(\tau)(\rho^2(\tau) + \|U^+_{\tau}\|^2_{L^2_w}+ \|U^0_{\tau}\|^2_{L^2_w}+ \|U^-_{\tau}\|^2_{L^2_w}).
    \end{equation}
    Here, $\rho(\tau)$ is given by Definition \ref{definition of cutoff function radius}.
\end{proposition}
\begin{proof}[Proof of Proposition \ref{evolution equation of truncated graph function}] For simplicity, we let $d\nu = e^{-\frac{|x|^2}{4}}d\mathcal{H}^d \lfloor\Sigma$. By direct computation, we have
\begin{equation}
    \partial_{\tau} \Tilde{u}_{\tau} = L\Tilde{u}_{\tau} + \xi_{\tau}Qu_{\tau} + E_{\tau},
\end{equation}
with
\begin{equation}\label{structure on error term from cutoff fucntion}
    E_{\tau} = -u_{\tau}\Delta \xi_{\tau} -2\nabla u_{\tau} \nabla \xi_{\tau} + \frac{1}{2}x \cdot\nabla \xi_{\tau} u_{\tau} + \partial_{\tau}\xi_{\tau}u_{\tau}.
\end{equation}
We first show the first inequality. 
Pick any $\phi \in H_+ \oplus H_0$ with $\|\phi \|_{L^2_w} = 1$. The first inequality is obtained once we have the following error term estimate:
\begin{equation}\label{first nonlinear error term estimate}
    | \langle \xi_{\tau}Qu_{\tau} + E_{\tau} , \phi \rangle| \leq C\rho^p(\tau)(\rho(\tau) + \| \Tilde{u}_{\tau} \|_{L^2_w})
\end{equation}
for some $C_0 , p > 0$. In what follows, the constants $C, p > 0$ can change from line to line as long as they only depend on $n,m$.\\

We first consider $\langle  E_{\tau}, \phi \rangle$. By \eqref{structure on error term from cutoff fucntion}, we have
\begin{align*}
    |\langle  E_{\tau}, \phi \rangle| & \leq |\int_{\Sigma}u_{\tau} \Delta \xi_{\tau} \phi d\nu| + |\int_{\Sigma}2 \nabla u_{\tau }\nabla \xi_{\tau} \phi d\nu| + |\int_{\Sigma}\frac{1}{2}x\nabla \xi_{\tau} u_{\tau}\phi d\nu| + |\int_{\Sigma} \partial_{\tau}\xi_{\tau}u_{\tau}\phi d\nu|\\& = I_1 + I_2 + I_3 + I_4.
\end{align*}
We estimate each term separately. For $I_1$, we use Proposition \ref{graphical radius estimate} together with the definition of $\xi_{\tau}$ and $r(\tau)$ in Definition \ref{Definition of cutoff and truncated graph function} to see that 
\begin{align*}
    I_1 & \leq \int_{\Sigma_{r(\tau), 2r(\tau)}}|u_{\tau}|\frac{C}{|x|^2} |\phi| d \nu \leq C(\int_{\Sigma_{r(\tau), 2r(\tau)}} \frac{|u_{\tau}|^2}{|x|^2}d\nu)^{\frac{1}{2}}(\int_{\Sigma}\frac{\phi^2}{|x|^2}d\nu)^{\frac{1}{2}} \\&\leq C(\int_{\Sigma_{r(\tau), 2r(\tau)}} \rho^2(\tau) |x|^{2\alpha - 2}d\nu)^{\frac{1}{2}} \\& \leq C\rho(\tau)r^{\frac{1}{2}}(\tau) = C\rho(\tau)^{1 + p}. 
\end{align*}
Here, we used the fact that $H_+\oplus H_0$ is finite dimensional, $\|\phi\|_{L^2_w} = 1$ and $2\alpha -2 + d-1 \geq 0$ whenever $d \geq 7$. \\

As for $I_2$, we do integration by parts once and proceed in a similar way. 
\begin{align*}
    I_2 &\leq C|\int_{\Sigma_{r(\tau), 2r(\tau)}} u_{\tau}\Delta\xi_{\tau} \phi d\nu| + C|\int_{\Sigma_{r(\tau), 2r(\tau)}}u_{\tau}\nabla \xi_{\tau}\nabla \phi d\nu| + C|\int_{\Sigma_{r(\tau), 2r(\tau)}}u_{\tau}x \nabla \xi_{\tau} \phi d\nu|\\& \leq C(\int_{\Sigma_{r(\tau), 2r(\tau)}}\frac{u_{\tau}^2}{|x|^2}d\nu)^{\frac{1}{2}}(\int_{\Sigma_{r(\tau), 2r(\tau)}} \phi^2(|x|^2 + \frac{1}{|x|^2}) + |\nabla \phi|^2 d\nu)^{\frac{1}{2}} \\& \leq C\rho(\tau) r^{\frac{1}{2}}(\tau) = C\rho(\tau)^{1 + p}. 
\end{align*}
For $I_3$, we get
\begin{align*}
    I_{3}&\leq C(\int_{\Sigma_{r(\tau), 2r(\tau)}}\frac{u_{\tau}^2}{|x|^2}d\nu)^{\frac{1}{2}}(\int_{\Sigma_{r(\tau), 2r(\tau)}} |x|^2\phi^2 d\nu)^{\frac{1}{2}} \leq C\rho(\tau)^{1 + p}.
\end{align*}
For $I_4$, we use Remark \ref{regularity and derivative estimate of r(tau)} to get
\begin{align*}
    I_4 \leq C\int_{\Sigma_{r(\tau), 2r(\tau)}}|u_{\tau}||\phi| d\nu \leq  C(\int_{\Sigma_{r(\tau), 2r(\tau)}}\frac{u_{\tau}^2}{|x|^2}d\nu)^{\frac{1}{2}}(\int_{\Sigma_{r(\tau), 2r(\tau)}} \phi^2|x|^2 d\nu)^{\frac{1}{2}} \leq C\rho(\tau)^{1 + p}
\end{align*}
As for the term $\langle \xi_{\tau}Qu_{\tau}, \phi \rangle$, one can proceed exactly the same as in the proof of Proposition 5.3 in \cite{park2026ancient}, using \eqref{weighted C2 estimate for innerouter estimate} together with the inner-outer estimate (Proposition \ref{inner-outer estimate}) to gain the desired control. Note that the current version of the inner-outer estimate generates an extra error term
\begin{equation*}
C\rho(\tau)^{\frac{1}{4}}r(\tau ; \eta)^{\frac{d}{2}}
\end{equation*}
for some fixed $\eta \in (0, \frac{1}{100})$. Note that $r(\tau ; \eta)$ is the graphical radius estimate, not our cutoff radius $r(\tau)$. Then, by Proposition \ref{graphical radius estimate} together with the choice of $\rho(\tau)$, we see that 
\begin{equation*}
    C\rho(\tau)^{\frac{1}{4}}r(\tau ; \eta)^{\frac{d}{2}} \leq C\rho(\tau)^{\frac{d}{2(1 - \alpha) }+ \frac{1}{4}} = C\rho(\tau)^{1 + p},
\end{equation*}
in particular, this extra error term is still under control. Combining all the integral estimates proves the first inequality in Proposition \ref{evolution equation of truncated graph function}. \\

We now move on to the second inequality. The goal is to obtain the following estimate for the nonlinear error terms:
\begin{equation}\label{full nonlinear error term estimate in stable part}
    |\langle \xi_{\tau}Qu_{\tau} + E_{\tau}, U^-_{\tau} \rangle |\leq C\rho^{2p}(\tau)(\rho^2(\tau) + \|\Tilde{u}\|^2_{L^2_w} + \|U^-\|_{H^1_w}^2),
\end{equation}
where $H^1_w$ is the Gaussian weighted Sobolev space up to first derivative. \\

We first estimate $\langle E_{\tau}, U^-_{\tau} \rangle$. Note that we can write
\begin{equation*}
    U^-_{\tau} = \Tilde{u}_{\tau} - U^+_{\tau} - U^0_{\tau}. 
\end{equation*}
Then, by \eqref{first nonlinear error term estimate}, we have
\begin{equation*}
    |\langle E_{\tau}, U^-_{\tau}\rangle | \leq |\langle E_{\tau}, \Tilde{u}_{\tau}\rangle| + C\rho^p(\tau)(\rho(\tau) + \|\Tilde{u}\|_{L^2_w})\|\Tilde{u}\|_{L^2_w}.
\end{equation*}
We use \eqref{structure on error term from cutoff fucntion} to estimate $|\langle E_{\tau}, \Tilde{u}_{\tau}\rangle|$ as we did in the proof of the first inequality. Estimating the integral corresponding to each term in \eqref{structure on error term from cutoff fucntion} separately gives us the following estimates.
\begin{align*}
  |\int_{\Sigma_{r(\tau), 2r(\tau)}}u_{\tau}\Delta \xi_{\tau}\Tilde{u}_{\tau} d\nu| &\leq C\int_{\Sigma_{r(\tau), 2r(\tau)}} \frac{|u_{\tau}|^2}{|x|^2}d\nu\leq C\int_{\Sigma_{r(\tau), 2r(\tau)}} \rho^2(\tau) |x|^{2\alpha - 2}d\nu  \leq C\rho^2(\tau)r(\tau) = C\rho(\tau)^{2 + 2p}. 
\end{align*}
\begin{align*}
  |\int_{\Sigma_{r(\tau), 2r(\tau)}}2 \nabla u_{\tau} \nabla \xi_{\tau}\Tilde{u}_{\tau}d\nu|& =  |\int_{\Sigma_{r(\tau), 2r(\tau)}} \nabla (u_{\tau})^2 \nabla \xi_{\tau}\xi_{\tau}d\nu| \\ & \leq \int_{\Sigma_{r(\tau), 2r(\tau)}}u^2_{\tau} (|\xi_{\tau}\Delta \xi_{\tau}| + |\nabla \xi_{\tau}|^2)d\nu + C\int_{\Sigma_{r(\tau), 2r(\tau)}}u^2_{\tau}|\nabla \xi_{\tau}||\xi_{\tau}||x|d\nu  \\& \leq C\int_{\Sigma_{r(\tau), 2r(\tau)}} \frac{u^2_{\tau}}{|x|^2}d\nu \leq C\rho^2(\tau)r(\tau) = C\rho^{2 + 2p}(\tau).
\end{align*}
\begin{align*}
    |\int_{\Sigma_{r(\tau), 2r(\tau)}}\frac{1}{2}x\nabla \xi_{\tau} u_{\tau} \Tilde{u}_{\tau}d\nu| &  \leq  C\int_{\Sigma_{r(\tau), 2r(\tau)}}u^2_{\tau} d\nu \leq C\rho^{2 + 2p}(\tau).
\end{align*}
\begin{align*}
    |\int_{\Sigma_{r(\tau), 2r(\tau)}} \partial_{\tau}\xi_{\tau}u_{\tau}\Tilde{u}_{\tau} d\nu| \leq C \int_{\Sigma_{r(\tau), 2r(\tau)}}u^2_{\tau} d\nu \leq C\rho^{2 + 2p}(\tau). 
\end{align*}
Therefore, adding all these estimates together gives us
\begin{equation}\label{estimate for error term coming from cutoff stable part estimate}
    |\langle E_{\tau}, U^-_{\tau} \rangle | \leq C\rho^{2p}(\tau)(\rho^2(\tau) + \|\Tilde{u}\|_{L^2_w}^2).
\end{equation}
As for $|\langle \xi_{\tau}Qu_{\tau}, U^-_{\tau}\rangle |$, one proceeds exactly as in \cite{park2026ancient}, using \eqref{weighted C2 estimate for innerouter estimate}, the inner-outer estimate (Proposition \ref{inner-outer estimate}) and the Poincar\'e type inequalities \eqref{first Poincare inequality}, \eqref{second Poincare type inequality} to get
\begin{align*}
    |\langle \xi_{\tau}Qu_{\tau}, U^-_{\tau}\rangle | &\leq C\rho^{2p}(\tau)\|\Tilde{u}\|_{L^2_w}\|U^-_{\tau}\|_{H^1_w} +C\rho(\tau)^{\frac{1}{4}}r(\tau ; \eta)^{\frac{d}{2}}\|U^-_{\tau}\|_{H^1_w}\\&\leq C\rho^{2p}(\tau)\|\Tilde{u}\|^2_{L^2_w} + C\rho^{2p}(\tau)\|U^-_{\tau}\|^2_{H^1_w}+C\rho(\tau)^{2 + 2p}.
\end{align*}
Once again, note that the extra error term in Proposition \ref{inner-outer estimate} generates an extra error term that can be estimated by
\begin{equation*}
    C\rho(\tau)^{\frac{1}{4}}r(\tau ; \eta)^{\frac{d}{2}}\|U^-_{\tau}\|_{H^1_w} \leq C\rho^{\frac{1}{4}}(\tau)\|U^-_{\tau}\|^2_{H^1_w} + C\rho(\tau)^{2 + 2p}
\end{equation*}
thanks to the graphical radius estimate (Proposition \ref{graphical radius estimate}).\\

Thus, combining the above estimates with \eqref{estimate for error term coming from cutoff stable part estimate} implies \eqref{full nonlinear error term estimate in stable part}.\\

Once \eqref{full nonlinear error term estimate in stable part} is obtained, we have
\begin{align*}
    \partial_{\tau}\|U^-_{\tau}\|^2_{L^2_w} \leq 2\langle LU^-_{\tau}, U^-_{\tau} \rangle + C\rho^{2p}(\tau)\|U^-\|^2_{H^1_w} +C\rho^{2p}(\tau)(\rho^2(\tau) + \|\Tilde{u}\|^2_{L^2_w}).
\end{align*}
Since $U^-_{\tau} \in H_-$, we can find the largest negative eigenvalue $\lambda_0(n,m) < 0$. Since $\rho(\tau) \to 0$ as $\tau \to -\infty$, coercivity of the operator $L$ allows us to absorb $\|U^-_{\tau}\|_{H^1_w}$-term into the remaining two terms. This implies the desired second inequality, thus proving Proposition \ref{evolution equation of truncated graph function}.
\end{proof}
Now that we have the desired evolution inequalities for the orthogonal projection of the truncated normal graph function onto the eigenspaces of $L$, we can follow the remaining arguments in Section 5 in \cite{park2026ancient}, namely repeatedly apply Merle-Zaag ODE lemma \cite{merle1998optimal} together with either the no smooth crossing assumption (Definition \ref{definition of smoothly crossing}) or the one-sided assumption (Remark \ref{genuine one sided}). This
implies that $\Tilde{u}_{\tau}$ is dominated by its projection onto the first eigenmode \eqref{first eigenvalue eigenfucntion pair}, thus proving the desired unique asymptotics result. This in turn leads to further description of the given flow $\mathcal{M}$ which we summarize in the following proposition.
\begin{proposition}[Theorem 1.1 in \cite{park2026ancient}]\label{unique asymptotics of flows}
    Let $\mathcal{M}$ be an ancient unit-regular integral Brakke flow in Theorem \ref{main theorem2 : classification of ancient flows on one side of cone}. Let $\Tilde{\mathcal{M}}$ be its parabolic rescaling given by \eqref{definition of parabolic rescaling}. Then either $\mathcal{M} \equiv \mathcal{M}^{\Sigma}\lfloor \{t < 0\}$, or there exist constants $A \neq 0$, $p > 0$, $\overline{\eta} \in(0, \frac{1}{100})$ so that for every $\eta \in (0, \overline{\eta})$, there exists a constant $\underline{R} > 0$ so that for all sufficiently negative $\tau$, 
    \begin{enumerate}
        \item $\Tilde{\mu}_{\tau} \lfloor \mathbf{R}^{d+1} \setminus B_{\underline{R}e^{\frac{\tau}{2}}}(0)$ is smooth and can be written as a normal graph over $\Sigma$ with $\|u_{\tau}\|^*_{C^{10}(\Sigma_{\underline{R}e^{\frac{\tau}{2}}, \infty})} \leq \eta$. 
        \item The normal graph function satisfies the asymptotics formula
        \begin{equation}
            u_{\tau}(x) = Ae^{\frac{1 - \alpha}{2}\tau}|x|^{\alpha} + O(e^{\frac{1 - \alpha + p}{2}\tau}) \text{ as }\tau \to -\infty
        \end{equation}
        in every $C^k$ in each annulus region $\Sigma_{r, R}$ for every $0 < r < R < \infty$.
     \item The flow is one-sided, i.e., \begin{equation}
        \textup{supp}\mathcal{M} \subset \bigcup_{t < 0} \overline{\Omega_{*} }\times \{t\} \text{ for some }* = \pm
    \end{equation}
    with $\Omega_*$ being one of the two components of the complement of $\Sigma$ \eqref{complement of cone}. 
    \end{enumerate}
\end{proposition}
\begin{proof}[Proof of Proposition \ref{unique asymptotics of flows}]
The proof of item 2 is the same as in Section 5 in \cite{park2026ancient}. As for item 1, the unique asymptotics implies that $\rho(\tau) \approx e^{\frac{1 - \alpha}{2}\tau}$. Combining this with the graphical radius estimate (Proposition \ref{graphical radius estimate}) together with the standard interior Schauder estimate implies item 1.\\

    Item 3 is an immediate consequence of item 2 and the avoidance principle with the self-shrinker barriers in Proposition \ref{inner and outer self shrinkers}. Since the leading order term in item 2 does not change sign, we can choose one of $\Omega_{\pm}$ which contains the normal graph function of $Ae^{\frac{1- \alpha}{2}\tau}|x|^{\alpha}$. Without loss of generality, suppose $\Omega_+$ is such a domain. Then, item 2 implies that inside any fixed annulus region, $\textup{spt}\Tilde{\mu}_{\tau}$ lies inside $\Omega_+$ for all $\tau \leq \overline{\tau}$ for some $\overline{\tau}$. Then, after fixing a sufficiently large annulus region and using any one of inner self-shrinkers $\Lambda^-_{\theta}$ and `trumpets' $\Gamma^-_{\sigma}$ in Proposition \ref{inner and outer self shrinkers} as barriers, the avoidance principle implies that the support has to be entirely contained in $\overline{\Omega}_+$ for all $\tau \leq \overline{\tau}$. Then, the avoidance principle with any one of the Hardt-Simon leaves lying in $\Omega_-$ ensures that this containment remains true for all later times, thus proving item 3.  
\end{proof}
\section{Proof of Theorem \ref{main theorem2 : classification of ancient flows on one side of cone}}\label{uniqueness section}
In this section, we prove Theorem \ref{main theorem2 : classification of ancient flows on one side of cone} and Corollary \ref{corollary : classification of low entropy one sided flow}. Let $\mathcal{M}$ be an ancient unit-regular integral Brakke flow in Theorem \ref{main theorem2 : classification of ancient flows on one side of cone}. The top level strategy remains the same as in \cite{park2026ancient}. We first show that $\mathcal{M}$ can be written as a \textup{global} normal graph over a Hardt-Simon leaf \cite{hardt1985area} which decays towards the leaf at the polynomial rate $|x|^{\alpha}$ as $|x| \to \infty$ uniformly in all sufficiently negative $t$ (Proposition \ref{global graph representation of unrescaled flow}). The Hardt-Simon leaf is precisely the unique backwards limit of the unrescaled flow $\mathcal{M}$. Once this representation of $\mathcal{M}$ is obtained, by using a Liouville theorem for ancient solutions to the homogeneous heat equation corresponding to the Jacobi operator of the Hardt-Simon leaf (see for instance \cite{stolarski2023existencev, park2026ancient}), we conclude that $\mathcal{M}$ is static, which proves Theorem \ref{main theorem2 : classification of ancient flows on one side of cone}. \\

Therefore, the primary focus is to obtain the global normal graph representation of $\mathcal{M}$ with desired decay properties. In the author's previous work \cite{park2026ancient}, this was immediate thanks to the mean convexity assumption. In our current setting, we take a different approach. In Section \ref{unique asymptotics section}, we successfully obtained the unique asymptotics of $\mathcal{M}$ in the parabolic region together with the graphical radius estimate and the one-sidedness of $\mathcal{M}$ (Proposition \ref{unique asymptotics of flows}). We use suitable barriers to propagate the precise information in the parabolic region given by Proposition \ref{unique asymptotics of flows} to the other regions, namely when $|x| \gg 1$, by the maximum principle. This precise control suffices to prove the desired graphical representation. \\

For simplicity, let us make some reductions. We first assume that $\mathcal{M} \neq \mathcal{M}^{\Sigma}\lfloor \{t < 0\}$. We also assume that the coefficient $A \neq 0$ in Proposition \ref{unique asymptotics of flows} is given by
\begin{equation}\label{coefficient A reduction}
    A = C^+ > 0
\end{equation}
where $C^+$ is the coefficient of the leading order term of the normal graph function of the Hardt-Simon leaf $\Sigma^+_1$ as $|x| \to \infty$ (see Section \ref{preliminary section}). Indeed, we can always assume that $A > 0$ by possibly reflecting across the cone. Then, \eqref{coefficient A reduction} can be managed by scaling $\mathcal{M}$ by some fixed scale. \\

Since we will work with the unrescaled flow $\mathcal{M}$, we first summarize various properties of $\mathcal{M}$ that follows from Proposition \ref{unique asymptotics of flows}.
\begin{proposition}[c.f. Proposition \ref{unique asymptotics of flows}]\label{unique asymptotics in the unrescaled setting}
Let $\mathcal{M}$ be an ancient unit-regular integral Brakke flow given in Theorem \ref{main theorem2 : classification of ancient flows on one side of cone} that is not identical to $\mathcal{M}^{\Sigma}\lfloor \{t < 0\}$. Then, after possibly rescaling and reflecting $\mathcal{M}$, there exist $ p > 0$ and $\overline{\eta} \in (0, \frac{1}{100})$ so that for every $\eta \in (0, \overline{\eta})$, there exists $\underline{R} > 0$ so that for all sufficiently negative $t$, 
\begin{enumerate}
    \item $\mu_t \lfloor \mathbf{R}^{d+1} \setminus B_{\underline{R}}(0)$ is smooth and can be written as a normal graph over $\Sigma$ with $\|v_t\|^*_{C^{10}(\Sigma_{\underline{R},\infty})} \leq \eta$. 
    \item The normal graph function satisfies the asymptotics formula
    \begin{equation*}
         |\nabla^kv_t(x)-\nabla^k\psi^+_1(x)| = O(|x|^{\alpha - k-p})
    \end{equation*}
   in $r\sqrt{-t} \leq |x| \leq R\sqrt{-t}$ as $t \to -\infty$ for each $k = 0,1,2...$ and each $0 < r < R < \infty$. Here, $\psi^+_1$ is the normal graph function of $\Sigma^+_1$ over $\Sigma$ given by \eqref{asymptotic behavior of hardtsimon leaf}.
    \item $$\textup{supp}\mathcal{M} \subset \overline{\Omega}_+ \times \mathbf{R}.$$
    In other words, $\mathcal{M}$ lies on one side of the cone $\Sigma$.
    \item There exists $\overline{t} <0$ so that for each $L \geq 10$, 
    \begin{equation}
        \sup_{t \leq \overline{t}}\sup_{\underline{R} \leq |x| \leq L\sqrt{-t}}|x|^{-\alpha}|v_t(x)| \leq C_L < \infty.
    \end{equation}
\end{enumerate}
\begin{remark}
    Item 4 has a slightly different flavor compared to item 2. The key point of item 4 is that the time $\overline{t}$ can be uniformly chosen in $L > 10$. 
\end{remark}
\end{proposition}
\begin{proof}[Proof of Proposition \ref{unique asymptotics in the unrescaled setting}]
    Item 1 and Item 3 are immediate after rewriting Proposition \ref{unique asymptotics of flows} in the unrescaled setting. Note that under our reduction \eqref{coefficient A reduction}, the domain $\Omega_+$ is determined in item 3. As for item 2, the case when $k =0$ is immediate from combining item 2 in Proposition \ref{unique asymptotics of flows} together with the asymptotics formula of $\psi^+_1$ given by \eqref{asymptotic behavior of hardtsimon leaf}. Then, by a standard rescaling argument together with the interior Schauder estimate, we obtain item 2 for each $k= 0,1,2,...$.  Note that item 1 supplies the required smallness of $v_t$ to control the coefficients of the linear parabolic PDE that $v_t - \psi^+_1$ satisfies. \\

    As for item 4, first choose $\overline{t} = -e^{-\overline{\tau}}$ so that item 2 in Proposition \ref{unique asymptotics of flows} holds for all $\tau \leq \overline{\tau}$ with $r = \frac{r_0}{2}$, $R = 2R_0$ where $0 < r_0 < R_0 < \infty$ are given by Proposition \ref{inner and outer self shrinkers}. Then, one can use inner self-shrinkers and `trumpets' as barriers (see Lemma 5.2 in \cite{park2026ancient}) to show that 
    \begin{equation}\label{inner region estimate}
        \frac{u_{\tau}(x)}{|x|} \leq C_0e^{\frac{1 - \alpha}{2}\tau}|x|^{\alpha - 1} \text{ for all }\underline{R}e^{\frac{\tau}{2}} \leq |x| \leq r_0, 
    \end{equation}
    and
     \begin{equation}\label{outer region c0 rough control}
        \frac{u_{\tau}(x)}{|x|} \leq C_0e^{\frac{1 - \alpha}{2}\tau} \text{ for all }R_0 \leq |x| 
    \end{equation}
    for every $\tau \leq \overline{\tau}$. Then, item 4 follows from rewriting \eqref{inner region estimate} and \eqref{outer region c0 rough control} in the unrescaled variables. 
\end{proof}
In view of item 1 in Proposition \ref{unique asymptotics in the unrescaled setting}, we can decompose the evolution equation of $v_t$ defined over $\Sigma_{\underline{R}, \infty}$ into its linear part and nonlinear part. 
\begin{lemma}\label{evolution equation for unrescaled graph function}
There exists $\overline{t} < 0$ so that for all $t \leq \overline{t}$, item 1 in Proposition \ref{unique asymptotics in the unrescaled setting} holds for all $t \leq \overline{t}$ for a small but fixed $\eta \in (0, \overline{\eta})$. $v_t$ satisfies the equation
    \begin{equation}
        \partial_tv_t = \Delta v_t + \frac{d-1}{|x|^2}v_t + Q_0(x,v_t, \nabla v_t, \nabla^2v_t)v_t + Q_1(x,v_t, \nabla v_t, \nabla^2v_t)\cdot \nabla v_t
    \end{equation}
    for $|x| \geq \underline{R}$, $t \leq \overline{t}$. 
    Furthermore, the nonlinear error terms satisfy
    \begin{equation}\label{scaling behavior of errorterm1 unrescaled}
      |x|^{2 +i+ j -l}|\nabla^i_x\nabla^j_z\nabla^k_q\nabla^l_AQ_0(x,z,q,A)|\leq C(n,m,i)(\frac{|z|}{|x|} + |q| + |x||A|)^{\max(0, 1 - j-k-l)},
  \end{equation}
  \begin{equation}\label{scaling behavior of errorterm2 unrescaled}
      |x|^{1 +i + j -l}|\nabla^i_x\nabla^j_z\nabla^k_q\nabla^l_AQ_1(x,z,q,A)|\leq C(n,m,i)(\frac{|z|}{|x|} + |q| + |x||A|)^{\max(0, 1 - j-k-l)},
  \end{equation}
\end{lemma}
\begin{proof}[Proof of Lemma \ref{evolution equation for unrescaled graph function}] The linear part is standard. The nonlinear error term estimate is due to the scaling behavior of the mean curvature.
\end{proof}
We are now ready to prove the desired global graph representation of $\mathcal{M}$. We first improve the decay estimate (item 4 in Proposition \ref{unique asymptotics in the unrescaled setting}) so that the bound holds independently of $L > 10$. 
\begin{lemma}\label{improved decay estimate}
Let $\mathcal{M}$ be an ancient unit-regular integral Brakke flow given in Theorem \ref{main theorem2 : classification of ancient flows on one side of cone} that is not identical to $\mathcal{M}^{\Sigma}\lfloor \{t < 0\}$. Then, for each $k = 0,1,2,...$, there exists constants $\overline{t} < 0$ and $C_k < \infty$ so that  
\begin{equation*}
    \sup_{t \leq \overline{t}}\sup_{|x| \geq \underline{R}}|x|^{k-\alpha}|\nabla^kv_t(x)| \leq C  < \infty.
\end{equation*}
\end{lemma}
\begin{proof}[Proof of Lemma \ref{improved decay estimate}]
We choose $\underline{R} > 0$ and $\overline{t} < 0$ from item 1 and item 4 in Proposition \ref{unique asymptotics in the unrescaled setting}. We first focus on $k = 0$ case. Suppose Lemma \ref{improved decay estimate} is false. Then, the function 
\begin{equation*}
    w_t(x) := |x|^{-\alpha}v_t(x), \ (x,t) \in \Sigma_{\underline{R}, \infty} \times (-\infty, \overline{t}]
\end{equation*}
is unbounded. Choose any $m > 1 - \alpha$ and any increasing sequence $Q_i \to \infty$. Define
\begin{equation}\label{truncated auxilery function equation in proof of improved decay}
    N_i : = \sup_{(x,t) \in \Sigma_{\underline{R}, \infty} \times (-\infty, \overline{t}]} \frac{|w_t(x)|}{(1 + \frac{|x|}{Q_i})^{m}} \to  \infty \text{ as }i \to \infty.
\end{equation}
Note that by item 1 in Proposition \ref{unique asymptotics in the unrescaled setting}, $|v_t(x)| \leq \eta |x| < |x|$ for all $(x,t) \in \Sigma_{\underline{R}, \infty} \times (-\infty, \overline{t}] $. Therefore, our choice of $m > 1 - \alpha$ ensures that $N_i$ is a well defined finite number for each $i$. Moreover, since $w_t$ is unbounded, $N_i \to \infty$ as $i \to \infty$. We select $(x_i, t_i) \in \Sigma_{\underline{R}, \infty} \times (-\infty, \overline{t}]$ so that
\begin{equation}\label{choice of basepoint in improved decay estimate}
    |w_{t_i}(x_i)| \geq \frac{1}{2}N_i(1 + \frac{|x_i|}{Q_i})^m,
\end{equation}
and define the rescaled function
\begin{equation}\label{rescaled function sequence}
    W^i_t(x) := \frac{1}{|w_{t_i}(x_i)|}w_{t_i + |x_i|^{2}t}(|x_i|x) \text{ for }(x,t) \in \Sigma_{\frac{1}{2}, 2} \times [-1, 0].
\end{equation}
We first check that the sequence of functions \eqref{rescaled function sequence} is well defined for $i$ sufficiently large. We claim that
\begin{equation}\label{escaping parabolic region of basepoints}
    \lim_{i \to \infty}\frac{|x_i|}{\sqrt{-t_i}} = \infty.
\end{equation}
If there were some $L < \infty$ so that $\frac{|x_i|}{\sqrt{-t_i}} \leq L$ for large $i$, then by item 4 in Proposition \ref{unique asymptotics in the unrescaled setting} and \eqref{choice of basepoint in improved decay estimate}, we have
\begin{equation*}
    \frac{1}{2}N_i \leq |w_{t_i}(x_i)| = |x_i|^{-\alpha}|v_{t_i}(x_i)| \leq C_L < \infty,
\end{equation*}
which contradicts \eqref{truncated auxilery function equation in proof of improved decay}. This in particular implies that $|x_i| \to \infty$, thus $W^i$ is well defined on $\Sigma_{\frac{1}{2}, 2}\times [-1, 0]$.\\

We now extract a (subsequential) limit and strive for a contradiction. First, by our choice of basepoints \eqref{choice of basepoint in improved decay estimate} and \eqref{truncated auxilery function equation in proof of improved decay}, we have
\begin{equation}\label{C0 estimate of rescaled sequence
}
 |W^i_t(x)| \leq \frac{2}{(1 + \frac{|x_i|}{Q_i})^m}\frac{|w_{t_i + |x_i|^2t}(|x_i|x)|}{N_i} \leq C_0 < \infty
\end{equation}
for all $i$ large, $(x,t) \in \Sigma_{\frac{1}{2}, 2}\times [-1,0]$ for some fixed $C_0 > 0$. Moreover, by using item 1 in Proposition \ref{unique asymptotics in the unrescaled setting} together with the nonlinear error term estimate Lemma \ref{evolution equation for unrescaled graph function}, one can see that $W^i_t$ are solutions to a linear second order parabolic equation
\begin{equation*}
    \partial_t W^i_t = \mathcal{L}^iW^i_t
\end{equation*}
on $\Sigma_{\frac{1}{2}, 2}\times [-1, 0]$, where the operator $\mathcal{L}^i$ are uniformly elliptic with its coefficients being uniformly bounded in $C^k$ for each $k$ for all $i$ large. Therefore, the uniform $C^0$ estimate \eqref{C0 estimate of rescaled sequence } together with the interior Schauder estimate implies that $W^i_t$ has uniform derivative estimates in a slightly smaller region $\Sigma_{\frac{3}{4}, \frac{3}{2}}\times [-\frac{1}{2}, 0]$. Thus, by possibly passing to a subsequence, we obtain a limit
\begin{equation}\label{smooth limit function}
    W^{\infty}_t = \lim_{i \to \infty} W^i_t \text{ in }C^5(\Sigma_{\frac{3}{4}, \frac{3}{2}}\times [-\frac{1}{2}, 0]).
\end{equation}
We can also pass to a further subsequence and define
\begin{equation*}
    x_{\infty} := \lim_{i \to \infty}\frac{x_i}{|x_i|}.
\end{equation*}
We now show that $W^{\infty}$ is not continuous near $(x_{\infty}, 0)$ which contradicts \eqref{smooth limit function}. First, by \eqref{rescaled function sequence}, we have
\begin{equation}\label{basepoint limit is one}
    W^{\infty}_0(x_{\infty}) = \lim_{i \to \infty}W^i_{0}(\frac{x_i}{|x_i|}) = 1.
\end{equation}
On the other hand, for each $t \in [-\frac{1}{2}, 0)$, because of \eqref{escaping parabolic region of basepoints}, we see that for $i$ sufficiently large, we have 
\begin{equation*}
    2|x_i| \leq C_t\sqrt{|t_i + |x_i|^2t|} 
\end{equation*}
for some fixed constant $C_t > 0$ that can depend on $t$. Then, item 4 in Proposition \ref{unique asymptotics in the unrescaled setting} implies that 
\begin{equation*}
    |W^i_t(\frac{x_i}{|x_i|})| \leq  \frac{2}{N_i}|w_{t_i + |x_i|^2t}(x_i)| \leq \frac{2}{N_i}C_t \to 0 \text{ as }i \to \infty.
\end{equation*}
In particular, for every $t \in [-\frac{1}{2}, 0)$, we have 
\begin{equation*}
    W^{\infty}_t(x_{\infty}) \equiv 0.
\end{equation*}
In view of \eqref{basepoint limit is one}, this proves the discontinuity of $W^{\infty}_t$ at $(x_{\infty}, 0) \in \Sigma_{\frac{1}{2}, 2}\times [-\frac{1}{2}, 0]$ which contradicts \eqref{smooth limit function}. This proves Lemma \ref{improved decay estimate} when $k = 0$. For the general $k \geq 0$ case, one simply uses standard rescaling argument together with the interior Schauder estimate. Note that item 1 in Proposition \ref{unique asymptotics in the unrescaled setting} supplies the required smallness to apply the Schauder estimate. This implies Lemma \ref{improved decay estimate} by possibly replacing the initial $\underline{R}$ to $2\underline{R}$. 
\end{proof}
With the improved decay estimate at spatial infinity, we can now establish the unique asymptotics of $v_t$ outside the parabolic region.  
\begin{lemma}\label{unique asymptotics in the outer region}
    Let $\mathcal{M}$ be an ancient unit-regular integral Brakke flow given in Theorem \ref{main theorem2 : classification of ancient flows on one side of cone} that is not identical to $\mathcal{M}^{\Sigma}\lfloor \{t < 0\}$. Then, after possibly rescaling and reflecting $\mathcal{M}$, there exist $\overline{t} < 0$, $\underline{R} > 0$, $\delta > 0$ so that for all $x \in \Sigma_{\underline{R}, \infty}$, $t \leq \overline{t}$, 
    \begin{equation*}
        \sup_{t \leq \overline{t}}|\nabla^kv_t(x) - \nabla^k \psi^+_1(x)|\leq C_k |x|^{\alpha - k - \delta}
    \end{equation*}
    for some $C_k > 0$ for all $k = 0,1,2,...$.
\end{lemma}
\begin{proof}[Proof of Lemma \ref{unique asymptotics in the outer region}]
The case $k = 0$  is a straightforward maximum principle argument. The key technical point is that thanks to Lemma \ref{improved decay estimate}, we get a stronger control on the nonlinear error terms in Lemma \ref{evolution equation for unrescaled graph function}, allowing a finer control of $v_t$. \\

We initially set $\underline{R} > 0$ and $\overline{t} < 0$ be the constants from Lemma \ref{improved decay estimate}. Define 
\begin{equation}\label{function we work with in outer region control proof}
    h_t(x) : = r^{-\alpha}(v_t(x) - \psi^+_1(x)), \ r(x) = |x|, \  (x,t) \in \Sigma_{\underline{R}, \infty}\times (-\infty, \overline{t}]. 
\end{equation}
By \eqref{asymptotic behavior of hardtsimon leaf} and Lemma \ref{improved decay estimate}, we see that
\begin{equation}\label{c0 bound of h}
    \sup_{t \leq \overline{t}}\sup_{x \in \Sigma_{\underline{R}, \infty}}|h_t(x)| \leq M < \infty
\end{equation}
for some $M < \infty$. Moreover, by item 2 in Proposition \ref{unique asymptotics in the unrescaled setting}, we have 
\begin{equation}\label{smallness of h in parabolic region}
    \lim_{t \to -\infty}\sup_{\Lambda^{-1} \sqrt{-t} \leq |x| \leq \Lambda \sqrt{-t}}|h_t(x)| = 0
\end{equation}
for every $\Lambda > 1$. \\

The goal is to use suitable barriers to propagate the above smallness of $h_t$ to other regions. To do so, we first derive the evolution equation of $h_t$. By using Lemma \ref{evolution equation for unrescaled graph function} together with Lemma \ref{improved decay estimate}, we see that
\begin{equation}\label{evolution equation of auxilery h}
    \partial_t h_t = \mathcal{L}_th_t = \Delta h_t+ \frac{2\alpha}{r}\partial_rh_t + a^{ij}\nabla^2_{ij}h_t + b^i\nabla_ih_t + ch_t,
\end{equation}
where 
\begin{equation}\label{estimate of coefficients in outer region asymptotics}
    |a^{ij}| \leq Cr^{\alpha - 1}, \ |b^i| \leq Cr^{\alpha - 2}, \ |c| \leq Cr^{\alpha - 3}
\end{equation}
for some fixed $C > 0$. \\

The possibility that the zeroth order term might have the wrong sign prevents us from applying the weak maximum principle. So, we further modify the function $h_t$ so that the differential operator corresponding to the modified function has a negative zeroth order term, allowing us to apply the maximum principle. Set
\begin{equation*}
    \phi(x) : = 1 + \frac{1}{\sqrt{r}} \text{ with }r \geq \underline{R}.
\end{equation*}
Then, by direct computation using \eqref{evolution equation of auxilery h} and \eqref{estimate of coefficients in outer region asymptotics}, we have
\begin{equation}\label{Ltphi estimate }
    \mathcal{L}_t\phi = (\frac{5}{4} - \alpha - \frac{d}{2} + o_{\underline{R}}(1))r^{-\frac{5}{2}}
\end{equation}
uniformly in $t \leq \overline{t}$ as $r \to \infty$. Since $\frac{5}{4} - \alpha - \frac{d}{2} < 0$, by possibly increasing $\underline{R} > 0$, we can assume that 
\begin{equation}\label{correct auxilery behavior of phi}
    \mathcal{L}_t\phi < 0 \text{ for all }(x,t) \in \Sigma_{\underline{R}, \infty} \times (-\infty, \overline{t}]. 
\end{equation}
Then, if we define 
\begin{equation}\label{further modified function w}
    w_t := \frac{h_t}{\phi} \textup{ for }(x,t) \in \Sigma_{\underline{R}, \infty}\times (-\infty, \overline{t}],
\end{equation}
then $w_t$ also satisfies both \eqref{c0 bound of h} and \eqref{smallness of h in parabolic region}. Moreover, by using the original evolution equation of $h_t$ together with \eqref{estimate of coefficients in outer region asymptotics} and \eqref{correct auxilery behavior of phi}, we see that
\begin{equation}\label{evolution equation of modified function w}
 \partial_tw_t = \hat{\mathcal{L}_t}w_t = \frac{1}{\phi}\mathcal{L}_t(\phi w_t)=\Delta w_t + (\frac{2\alpha}{r} + \frac{2\phi'}{\phi})\partial_rw_t + \frac{\mathcal{L}_t\phi}{\phi}w_t + \hat{a}^{ij}\nabla^2_{ij}w_t + \hat{b}^i\nabla_iw_t ,   
\end{equation}
with $\hat{a}^{ij}$, $\hat{b}^i$ satisfying the same estimates as in \eqref{estimate of coefficients in outer region asymptotics}. In particular, the zeroth order term coefficient is negative by \eqref{Ltphi estimate }, i.e., $\hat{\mathcal{L}}_t$ is admissible to the weak maximum principle. \\

We now construct suitable barrier functions. All our barrier functions are radial, hence with abuse of notation, we write
\begin{equation*}
    f(x) = f(r), \ r(x) = |x|.
\end{equation*}
For any radial functions, the operator $\hat{\mathcal{L}}_t$ simplifies to
\begin{equation}\label{acting on radial functions}
    \hat{\mathcal{L}}_tf = (1 + A)f'' + (\frac{d - 1 + 2\alpha}{r} + B)f' + \frac{\mathcal{L}_t\phi}{\phi}f,
\end{equation}
where
\begin{equation}\label{coefficient of modifeid operator on radial functions}
    |A(r)| \leq Cr^{\alpha - 1}, \ |B(r)| \leq Cr^{-\frac{3}{2}}, \ \frac{\mathcal{L}_t\phi}{\phi}<0.
\end{equation}
First, consider the function 
\begin{equation*}
    f(r) = r^{2 - 2\alpha - d}(1 - r^{-\frac{1}{2}}).
\end{equation*}
Then, by direct computation together with \eqref{estimate of coefficients in outer region asymptotics}, we obtain
\begin{equation}
    \mathcal{L}_tf = -\frac{1}{2}(d - \frac{3}{2} + 2\alpha + o_{\underline{R}}(1))r^{-\frac{1}{2}-2\alpha - d} < 0
\end{equation}
after possibly enlarging $\underline{R} > 0$. This implies that
\begin{equation*}
    \hat{\mathcal{L}}_t(\frac{f}{\phi}) = \frac{1}{\phi}\mathcal{L}_tf < 0.
\end{equation*}
Therefore, if we define
\begin{equation}\label{barrier1}
    p(r) : = \frac{f(r)/\phi(r)}{f(\underline{R})/\phi(\underline{R})},
\end{equation}
then we have
\begin{equation}\label{properties of first barrier}
    p(\underline{R}) = 1, \ (\partial_t - \hat{\mathcal{L}}_t)p > 0 \text{ in }\Sigma_{\underline{R}, \infty} \times (-\infty, \overline{t}].
\end{equation}
Next, let $\Lambda > 1$ be the constant given by \eqref{smallness of h in parabolic region}, and choose any $Q > \max\{10, \Lambda^2\underline{R}^2\}$. For convenience, we introduce the following two quantities
\begin{equation}\label{translated time variable}
    \tau(t) : = t - \overline{t}+ Q, \ s = s(r,t) := \frac{Q}{\Lambda^2} + r^2 + \tau,
\end{equation}
and define the following barriers
\begin{equation}\label{second and third barrier}
    F(r, t) := (\frac{Q}{\Lambda^2s})^{\frac{1}{8}}, \ G(r,t) : = \frac{r^2 + 4d\tau}{Q\Lambda^2}
\end{equation}
defined on $\Sigma_{\underline{R}, \infty}\times [\overline{t} - Q, \overline{t}]$.
Then, by directly computing the heat operator \eqref{acting on radial functions} to the functions in \eqref{second and third barrier} and using \eqref{Ltphi estimate }, one can see that
\begin{equation*}
      (\partial_t - \hat{\mathcal{L}_t})F\geq (\frac{1}{16s}  - \frac{\mathcal{L}_t\phi}{\phi} + \frac{rB}{4s} - \frac{5A}{16s})F\geq  (\frac{1}{16s} {\phi} + \frac{rB}{4s} - \frac{5A}{16s})F.
\end{equation*}
In view of the coefficients estimate \eqref{coefficient of modifeid operator on radial functions}, we see that by possibly enlarging $\underline{R}$ \textup{independently} of $Q, \Lambda$ so that
\begin{equation*}
    \frac{1}{16}\phi +  \frac{rB}{4} - \frac{5A}{16} >0,
\end{equation*}
we obtain
\begin{equation*}
    (\partial_t - \hat{\mathcal{L}_t})F > 0 \text{ in }\Sigma_{\underline{R}, \infty}\times [\overline{t} - Q, \overline{t}].
\end{equation*}
Likewise, computing the evolution of $G$, we get
\begin{equation*}
    (\partial_t - \hat{\mathcal{L}_t})G\geq \frac{2d - 4\alpha - 2A - 2rB}{Q\Lambda^2}.
\end{equation*}
Once again, in view of the coefficient estimate \eqref{coefficient of modifeid operator on radial functions}, we can, by possibly  enlarging $\underline{R}$ \textup{independently} of $Q, \Lambda$, obtain the following:
\begin{equation*}
    (\partial_t - \hat{\mathcal{L}_t})G > 0 \text{ in }\Sigma_{\underline{R}, \infty}\times [\overline{t} - Q, \overline{t}].
\end{equation*}
Therefore, we see that by possibly enlarging $\underline{R} > 0$, the three functions $P$ in \eqref{barrier1} and $F, G$ in \eqref{second and third barrier} are all supersolutions to the operator $(\partial_t - \hat{\mathcal{L}_t})$ in $\Sigma_{\underline{R}, \infty}\times [\overline{t} - Q, \overline{t}]$ for any $ Q > \max\{10, \Lambda^2\underline{R}^2\}$, $\Lambda > 1$.\\

We are now ready to run the maximum principle argument. For each $Q > \max\{10, \Lambda^2\underline{R}^2\}$, $\Lambda >1$, we set 
\begin{equation}\label{initial data controllerconstant}
    \delta_{\Lambda, Q} : = \sup_{\Lambda^{-1}\sqrt{Q} \leq |x| \leq \Lambda \sqrt{Q}}|w_{\overline{t} - Q}|.
\end{equation}
We define
\begin{equation}\label{comparison function}
    W = W_{\Lambda, Q}(x,t) := M(p + 2F + G) + \delta_{Q, \Lambda}
\end{equation}
with $M > 0$ given by \eqref{c0 bound of h}. Then, by previous discussions, we have
\begin{equation}\label{correct comparison principle inequality}
    (\partial_t - \hat{\mathcal{L}}_t)(W_t(x) \pm w_t(x)) \geq 0 \text{ in }\Sigma_{\underline{R}, \infty} \times [\overline{t} - Q, \overline{t}].
\end{equation}
We compare $W$ to $\pm w$ on the parabolic boundary of the domain
\begin{equation*}
    \Omega_{ \Lambda, Q} : = \Sigma_{\underline{R}, \Lambda\sqrt{Q}} \times [\overline{t} - Q, \overline{t}].
\end{equation*}
At $t = \overline{t} - Q$, we have
\begin{equation*}
    \pm w_t \leq \delta_{\Lambda, Q} \leq W_t \text{ in }\Sigma_{\Lambda^{-1}\sqrt{Q}, \Lambda\sqrt{Q}},
\end{equation*}
and
\begin{equation*}
  \pm w_t \leq M \leq 2M(\frac{Q}{Q + \Lambda^2r^2})^{\frac{1}{8}} \leq W \text{ in }\Sigma_{\underline{R}, \Lambda^{-1}\sqrt{Q}}.  
\end{equation*}
When $|x| = \underline{R}$, we have
\begin{equation*}
    \pm w_t(x) \leq M = Mp(\underline{R}) \leq W_t(\underline{R}).
\end{equation*}
Finally, when $|x| = \Lambda\sqrt{Q}$, $t \in [\overline{t} - Q, \overline{t}]$, we have
\begin{equation*}
    \pm w_t(x) \leq M \leq M \frac{Q\Lambda^2 + 4d\tau}{Q\Lambda^2} \leq W.
\end{equation*}
Thus, we see that
\begin{equation*}
    \pm w \leq W \text{ on }\partial_{par}\Omega_{\Lambda, Q},
\end{equation*}
thus combining with \eqref{correct comparison principle inequality}, we have
\begin{equation*}
    |w| \leq W \text{ in }\Omega_{\Lambda, Q}
\end{equation*}
for any $\Lambda > 1$, $Q > \max\{10, \Lambda^2\underline{R}^2\}$. Fix any $\Lambda > 1$, and let $Q \to \infty$. By \eqref{smallness of h in parabolic region}, we see that $\delta_{\Lambda, Q} \to 0$ as $Q \to \infty$. Moreover, we have
\begin{equation*}
    F(r,t) = (\frac{Q}{Q + \Lambda^2r^2 + \Lambda^2\tau})^{\frac{1}{8}} \to (\frac{1}{\Lambda^2 +1})^{\frac{1}{8}}, \ G(r,t) = \frac{r^2 + 4d\tau}{Q\Lambda^2} \to \frac{4d}{\Lambda^2} \text{ as }Q \to \infty.
\end{equation*}
Then, we send $\Lambda \to \infty$. This ultimately implies that 
\begin{equation*}
    |w_t(x)| \leq Mp(x) \leq C_0r^{2 - 2\alpha - d} \text{ in }\Sigma_{\underline{R}, \infty} \times (-\infty, \overline{t}].
\end{equation*}
Setting $\delta := d + 2\alpha -2 > 0$ implies Lemma \ref{unique asymptotics in the outer region} with $k = 0$. The general $k \geq 0$ is obtained by a standard rescaling argument together with the interior Schauder estimate. This completes the proof. 
\end{proof}
With the key estimate (Lemma \ref{unique asymptotics in the outer region}) established, we are now ready to prove the desired global graph representation of $\mathcal{M}$.
\begin{proposition}\label{global graph representation of unrescaled flow}
Let $\mathcal{M}$ be an ancient unit-regular integral Brakke flow given in Theorem \ref{main theorem2 : classification of ancient flows on one side of cone} that is not identical to $\mathcal{M}^{\Sigma}\lfloor \{t < 0\}$. Then, after possibly rescaling and reflecting $\mathcal{M}$, there exists $\overline{t}$ so that for all $t \leq \overline{t}$, $\mu_t$ is smooth and is globally graphical over $\Sigma^+_1$. Moreover, if we let $h_t \in C^{\infty}(\Sigma^+_1)$ to be the normal graph function, then there exists $\delta \in (0, \frac{1}{100})$ so that
\begin{equation}\label{estimate for the normal graph function}
    \sup_{t \leq \overline{t}}\sup_{x \in \Sigma^+_1}(1 + |x|)^{k - \alpha + \delta}|\nabla ^kh_t(x)| \leq C_k < \infty
\end{equation}
for all $k = 0,1,2,...$.
\end{proposition}
\begin{proof}[Proof of Proposition \ref{global graph representation of unrescaled flow}]
    In view of Lemma \ref{unique asymptotics in the outer region}, it is enough to show that for any $t_i \to -\infty$, the sequence of flows
    \begin{equation}\label{unique backward limit of unrescaled flow}
        \mathcal{M}^i := (\mu_{t_i + t})_{t \in (-\infty, -t_i)} \rightharpoonup(\Sigma^+_1)_{t \in \mathbf{R}}
    \end{equation}
    as integral Brakke flows. Indeed, once this is known, then by Brakke's local regularity theory \cite{brakke2015motion}, $\mathcal{M}$ is smooth for all sufficiently negative times, say $t \leq \overline{t}$. Also, if we write $\mu_t = \mathcal{H}^d\lfloor M_t$ for all $t \leq \overline{t}$, then $M_t \to \Sigma^+_1$ locally smoothly as $t \to -\infty$. This implies that $M_t$ can be written as a normal graph over $\Sigma^+_1$ inside $B_{100\underline{R}}(0)$ for all sufficiently negative times. Combining this with Lemma \ref{unique asymptotics in the outer region} and the asymptotic behavior of $\Sigma^+_1$ given by \eqref{asymptotic behavior of hardtsimon leaf}, we see that $M_t$ has to be a global normal graph over $\Sigma^+_1$ and the normal graph function has to satisfy \eqref{estimate for the normal graph function} for all sufficiently negative times.\\

    We focus on proving \eqref{unique backward limit of unrescaled flow}. Let $\overline{t} < 0$ be from Lemma \ref{unique asymptotics in the outer region}. For each $t \leq \overline{t}$, we define the upper and lower squeezing numbers. Let $A \subset \overline{\Omega_+}$ be any closed set, and $\Sigma^+_c$ be a Hardt-Simon leaf. We say that $A$ lies below $\Sigma^+_{c_0}$ if 
    \begin{equation}\label{def of lying below a leaf}
        A \subset \bigcup_{0 \leq c \leq c_0}\Sigma^+_c,
    \end{equation}
    and lies above $\Sigma^+_{c_0}$ if
    \begin{equation}\label{definition of lying above a leaf}
        A \subset \bigcup_{c_0 \leq c < \infty}\Sigma^+_c.
    \end{equation}
    By abuse of notation, we interpret $\Sigma^+_0 = \Sigma$. We then define the upper and lower squeezing numbers as follows:
\begin{equation}\label{upper squeezing}
        s_+(t;\mathcal{M}) : = \inf \{ c\geq 0 \ |  \ 
        \textup{supp}\mathcal{M}(t) \text{ lies below }\Sigma^+_c\},
\end{equation}
and
\begin{equation}\label{lower squezzing}
    s_-(t;\mathcal{M}) : = \sup \{ c \geq 0\ | \ \textup{supp}\mathcal{M}(t) \text{ lies above }\Sigma^+_c\}.
\end{equation}
 First note that \eqref{upper squeezing} and \eqref{lower squezzing} are well defined and uniformly bounded by some constant $C_0 > 0$ for all $t \leq \overline{t}$ in view of the asymptotic behavior at farfield given by Lemma \ref{unique asymptotics in the outer region}. Moreover, by the avoidance principle (see Appendix E  in \cite{Chodosh2023-yl}), $s_+(t;\mathcal{M})$ is nonincreasing in $t$ and $s_-(t;\mathcal{M})$ is nondecreasing in $t$. This means we can take unique backward limits
\begin{equation}\label{backward limit of squezzing numbers}
        s_+(-\infty) : = \lim_{t \to -\infty}s_+(t;\mathcal{M}), \ s_-(-\infty) := \lim_{t \to -\infty} s_-(t;\mathcal{M}).
 \end{equation}
Now, take any $t_i \to -\infty$ and consider
\begin{equation*}
    \mathcal{M}^i:= (\mu^i_t)_{t \in (-\infty, -t_i)} = (\mu_{t_i + t})_{t \in (-\infty, -t_i)}.
\end{equation*}
By the entropy bound $\leq F(\Sigma)$, by possibly passing to a subsequence, there exists a Brakke flow limit
\begin{equation*}
    \mathcal{M}^i \rightharpoonup \mathcal{M}^{\infty} = (\mu^{\infty}_t)_{t \in \mathbf{R}}.
\end{equation*}
Furthermore, by Lemma \ref{unique asymptotics in the outer region}, for any bounded interval $I \subset \mathbf{R}$, $\mathcal{M}^i$ is smooth, graphical over $\Sigma$ outside $B_{10\underline{R}}(0)$ with the normal graph function satisfying the asymptotics formula in Lemma \ref{unique asymptotics in the outer region} for all sufficiently large $i$. Therefore, by possibly passing to a further subsequence, we can assume that $\mathcal{M}^{\infty}$ is smooth and graphical over $\Sigma$ outside $B_{10\underline{R}}(0)$ with its normal graph function satisfying the asymptotics formula in Lemma \ref{unique asymptotics in the outer region} for all $t \in\mathbf{R}$.\\

We now claim that
\begin{equation}\label{limit flow has constant squezzing number}
    s_+(t;\mathcal{M}^{\infty}) \equiv s_+(-\infty), \ s_-(t;\mathcal{M}^{\infty}) \equiv s_-(-\infty).
\end{equation}
We first show 
\begin{equation*}
      s_+(t;\mathcal{M}^{\infty}) \leq s_+(-\infty), \ s_-(t;\mathcal{M}^{\infty}) \geq s_-(-\infty).
\end{equation*}
This is immediate from Brakke flow convergence. In view of \eqref{def of lying below a leaf} and \eqref{definition of lying above a leaf}, we see that
\begin{equation*}
    \textup{supp}\mathcal{M}^i \subset \bigcup_{s_-(-\infty) \leq c\leq s_+(-\infty)}\Sigma^+_c, 
\end{equation*}
for all $i$. Therefore, the above containment remains true with $i = \infty$; hence, 
\begin{equation}\label{one sided inequalityof squzzing number comparison}
    s_+(t;\mathcal{M}^{\infty}) \leq s_+(-\infty), \ s_-(t;\mathcal{M}^{\infty}) \geq s_-(-\infty).
\end{equation}
We now prove the reverse inequality
\begin{equation}\label{remaining one sided inequality for suqezzing number}
    s_+(t;\mathcal{M}^{\infty}) \geq s_+(-\infty), \ s_-(t;\mathcal{M}^{\infty}) \leq s_-(-\infty).
\end{equation}
Fix any $t \in \mathbf{R}$. First, note that $s_+(t;\mathcal{M}^{i}) \geq 1$, $s_-(t;\mathcal{M}^{i})\leq 1$ due to Lemma \ref{unique asymptotics in the outer region} for all $i$ sufficiently large (including $i = \infty$). Choose any $\epsilon > 0$. We first show that
\begin{equation}\label{s+ onesided inequalty with epsilon}
    s_+(-\infty) \leq s_+(t;\mathcal{M}^{\infty}) + \epsilon.
\end{equation}
In view of Lemma \ref{unique asymptotics in the outer region}, we can find some $R_{\epsilon} > 0$ so that for all $i$ sufficiently large,
\begin{equation*}
    \textup{supp}\mathcal{M}^i(t) \setminus B_{R_{\epsilon}}(0) \subset \bigcup_{0 \leq c \leq 1 + \epsilon}\Sigma^+_c \subset \bigcup_{0 \leq c \leq s_+(t;\mathcal{M}^{\infty}) + \epsilon}\Sigma^+_c
\end{equation*}
At the same time, since $\mathcal{M}^i \rightharpoonup \mathcal{M}^{\infty}$, we see that
\begin{equation*}
    \textup{supp}\mathcal{M}^i(t) \cap B_{2R_{\epsilon}}(0)  \subset \bigcup_{0 \leq c \leq s_+(t;\mathcal{M}^{\infty}) + \epsilon}\Sigma^+_c
\end{equation*}
for $i$ sufficiently large. Indeed, if this is not the case, then we can find a sequence of $|x_i| \leq R_{\epsilon}$ so that
\begin{equation*}
    \Theta(\mathcal{M}^i, (x_i, t)) \geq 1, \ x_i \notin \bigcup_{0 \leq c \leq s_+(t;\mathcal{M}^{\infty}) + \epsilon}\Sigma^+_c.
\end{equation*}
However, after possibly passing to a subsequence, we have $x_i \to x_{\infty} \notin \textup{supp}\mathcal{M}^{\infty}(t)$ which contradicts the upper semicontinuity of Gaussian density. 
Therefore, we see that for all $i$ large, we have
\begin{equation*}
    \textup{supp}\mathcal{M}^i(t) \subset \bigcup_{0 \leq c \leq s_+(t;\mathcal{M}^{\infty}) + \epsilon}\Sigma^+_c,
\end{equation*}
which implies \eqref{s+ onesided inequalty with epsilon}. Letting $\epsilon \to 0$ proves the first inequality in \eqref{remaining one sided inequality for suqezzing number}. The second inequality can also be established similarly. When $s_-(t;\mathcal{M}^{\infty}) = 0$, then the inequality trivially holds, so we assume that $ 0 < s_-(t;\mathcal{M}^{\infty})\leq 1$. Choose any $0 < \epsilon < s_-(t;\mathcal{M}^{\infty})$. In view of Lemma \ref{unique asymptotics in the outer region}, we can find some $R_{\epsilon} > 0$ so that
\begin{equation*}
    \textup{supp}\mathcal{M}^i(t)  \setminus B_{R_{\epsilon}}(0)\subset \bigcup_{s_-(t;\mathcal{M}^{\infty}) - \epsilon \leq c }\Sigma^+_c
\end{equation*}
for all $i$ sufficiently large. Also, by the convergence $\mathcal{M}^i \rightharpoonup \mathcal{M}^{\infty}$, we have for $i$ sufficiently large,
\begin{equation*}
    \textup{supp}\mathcal{M}^i(t)  \cap B_{2R_{\epsilon}}(0) \subset \bigcup_{s_-(t;\mathcal{M}^{\infty}) - \epsilon \leq c }\Sigma^+_c.
\end{equation*}
Combining the above two observations together and letting $\epsilon \to 0$ implies the second inequality in \eqref{remaining one sided inequality for suqezzing number}. Both \eqref{one sided inequalityof squzzing number comparison} and \eqref{remaining one sided inequality for suqezzing number} then implies \eqref{limit flow has constant squezzing number}. \\

We now show that $s_+(-\infty) = s_-(-\infty) = 1$. We already know from Lemma \ref{unique asymptotics in the outer region} that
\begin{equation*}
    s_+(-\infty) \geq 1, \ s_-(-\infty) \leq 1,
\end{equation*}
so it is enough to exclude the strict inequality. Suppose $s_+(-\infty) = 1 + \delta > 1$. Then, by \eqref{backward limit of squezzing numbers} together with Lemma \ref{unique asymptotics in the outer region}, this implies that 
\begin{equation*}
    \textup{supp}\mathcal{M}^{\infty} \subset \bigcup_{0\leq c \leq 1 + \delta}\Sigma^+_c \times \mathbf{R},
\end{equation*}
and $\textup{supp}\mathcal{M}^{\infty}(t)  \cap \Sigma^+_{1 + \delta} \neq \emptyset$ for each $t \in \mathbf{R}$. By the strong maximum principle for integral Brakke flows (Theorem 3.4 in \cite{ancientasymptotical}), this implies that $\Sigma^+_{1 + \delta} \subset \textup{supp}\mathcal{M}^{\infty}(t) $ which contradicts Lemma \ref{unique asymptotics in the outer region}. Similar argument holds for $s_-(-\infty)$, except that we have to be a bit more careful when dealing with the possibility that $s_-(-\infty)=0$. This is because the flow $\mathcal{M}^{\infty}$ can touch $\Sigma$ at the vertex. In this case, by the entropy bound $\leq F(\Sigma) < 2$, we can argue as in the proof of Corollary \ref{corollary : classification of low entropy one sided flow} that the tangent flow of $\mathcal{M}^{\infty}$ at the touching point has to be $\mathcal{M}^{\Sigma}$. Then by Huisken's monotonicity formula \cite{huisken1990asymptotic}, $\mathcal{M}^{\infty} = \mathcal{M}^{\Sigma}$ which contradicts Lemma \ref{unique asymptotics in the outer region}.\\

Our discussion so far implies that 
\begin{equation*}
    \textup{supp}\mathcal{M}^{\infty} \subset \Sigma^+_1 \times \mathbf{R}.
\end{equation*}
Since for almost every $t \in \mathbf{R}$, $\mu^{\infty}_t = \mu_{V^{\infty}_t}$ for some integral varifold $V^{\infty}_t$ with $\|\delta V^{\infty}_t\| \ll \mu^{\infty}_t$ and $\Vec{H}_t \in L^2_{loc}(\mu^{\infty}_t)$, by Sch\"atzle's constancy theorem (see Theorem 4.3 in \cite{constancy}) together with Lemma \ref{unique asymptotics in the outer region}, we conclude that
\begin{equation*}
    \mathcal{M}^{\infty} \equiv (\Sigma^+_1)_{t \in \mathbf{R}}.
\end{equation*}
Since $t_i \to -\infty$ is arbitrary, this implies \eqref{unique backward limit of unrescaled flow}, thus proving Proposition \ref{global graph representation of unrescaled flow}.
\end{proof}
Now that we have Proposition \ref{global graph representation of unrescaled flow}, we can repeat the argument in \cite{park2026ancient} to complete the proof of Theorem \ref{main theorem2 : classification of ancient flows on one side of cone}. The intuition behind the proof is as follows. By the uniform in time polynomial decay of the normal graph function $h \in C^{\infty}(\Sigma^+_1 \times (-\infty, \overline{t}])$ for some sufficiently negative $\overline{t}$, essentially by Lemma \ref{evolution equation for unrescaled graph function}, $h$ satisfies the evolution equation
\begin{equation}\label{evolution equation of global normal graph voer hardtsimon leaf}
    \partial_th_t = L_{h_t}h_t = \Delta_{\Sigma^+_1}h_t + |A_{\Sigma^+_1}|^2h_t + E_{h_t}(h_t),
\end{equation}
with 
\begin{equation}\label{structure of error term for global normal graph}
    E_{h_t}(f) = a^{ij}(x, h_t, \nabla h_t, \nabla^2h_t)\nabla^2_{ij}f + b^i(x, h_t, \nabla h_t, \nabla^2h_t)\nabla_if + c(x, h_t, \nabla h_t, \nabla^2h_t)f.
\end{equation}
The coefficients depend smoothly on its arguments and satisfies
\begin{equation}\label{coefficient control}
    |a^{ij}(x;h)| \leq C(n,m)\eta, \ |  b^i(x;h)| \leq \frac{C(n,m)\eta}{1 + |x|}, \ |c(x;h)| \leq \frac{C(n,m)\eta}{(1 + |x|)^2}
\end{equation}
whenever
\begin{equation}\label{weightedc2normboundfor graph functin over simons cone}
    \sup_{x \in \Sigma^+_1}(\frac{|h(x)|}{1 + |x|} + |\nabla h(x)| + (1 + |x|)|\nabla^2h(x)|) \leq \eta 
\end{equation}
for any sufficiently small $0 < \eta \leq \overline{\eta}(n,m)$.
In view of Proposition \ref{global graph representation of unrescaled flow}, the extra term $E_{h_t}(h_t)$ is extremely small compared to the main linear terms in \eqref{evolution equation of global normal graph voer hardtsimon leaf} for sufficiently negative times. So, if we \textit{pretend} that $E_{h_t}(h_t) \equiv 0$, then the polynomial decay of $h_t$ given by Proposition \ref{global graph representation of unrescaled flow} together with the Liouville type theorem (Lemma \ref{Liouvile type theorems}) immediately implies that $h \equiv 0$; i.e., $\mathcal{M}$ has to be a stationary flow given by $\Sigma^+_1$ for all sufficiently negative times.\\

We first recall the weighted norm used in \cite{park2026ancient}.
\begin{definition}[c.f. Definition 6.3 in \cite{park2026ancient}]\label{finalweightednorm}
    Let $f \in C^{\infty}(\Sigma^+_1 \times (-\infty, \overline{t}]) $ for some $\overline{t} < 0$. For each $k = 0,1,2,...$, $\gamma > 0$, and $\hat{t} \leq \overline{t}$, define
    \begin{equation}
        \|f\|_{k ; \gamma,\hat{t}} = \sup_{t \leq \hat{t}}\sup_{0 \leq i \leq k}\sup_{x \in \Sigma^+_1}|\nabla ^if_t(x)|(1 + |x|)^{\gamma + i}
    \end{equation}
    whenever it is finite. 
\end{definition}
We are now ready to prove Theorem \ref{main theorem2 : classification of ancient flows on one side of cone}.
\begin{proof}[Proof of Theorem \ref{main theorem2 : classification of ancient flows on one side of cone}]
    Let $\mathcal{M}$ be an ancient unit-regular integral Brakke flow given in Theorem \ref{main theorem2 : classification of ancient flows on one side of cone}. If $\mathcal{M} =\mathcal{M}^{\Sigma}\lfloor \{t < 0\}$, then there is nothing to prove, so we assume that $\mathcal{M} \neq \mathcal{M}^{\Sigma}\lfloor \{t < 0\}$. Then, Theorem \ref{main theorem2 : classification of ancient flows on one side of cone} follows if we can show that after possibly rescaling and reflecting $\mathcal{M}$ across $\Sigma$, $\mathcal{M}$ agrees with the static flow given by $\Sigma^+_1$.\\

    Let $\eta > 0$ be a small number that will be determined. By Proposition \ref{global graph representation of unrescaled flow}, we can find $\overline{t}<0$ so that for all $t\leq \overline{t}$, $\mathcal{M}$ is smooth and graphical over $\Sigma^+_1$. If we let $h_t$ denote the global normal graph function, then by possibly shrinking $\overline{t}<0$, we can further assume that
    \begin{equation*}
        \sup_{t \leq \overline{t}}\sup_{x \in \Sigma^+_1}|h_t(x)|(1 + |x|)^{|\alpha| + \delta} < \infty
    \end{equation*}
    for some $\delta \in (0, \frac{1}{100})$. 
    By the above decay estimate, we can repeat the argument in Lemma 6.4 in \cite{park2026ancient}, using the generalized Liouville theorem (Lemma \ref{Liouvile type theorems}) instead of those in \cite{stolarski2023existencev, park2026ancient}, and take $g = h$. This implies that for any $\hat{t} \leq \overline{t}$,
    \begin{equation}
        \|h\|_{2;|\alpha| + \delta , \hat{t}}\leq C \|E_{h_t}h\|_{0;|\alpha| + \delta + 2, \hat{t}}.
    \end{equation}
   By Proposition \ref{global graph representation of unrescaled flow}, we can always find $\hat{t}$ so that
    \begin{equation*}
         \sup_{t \leq \hat{t}}\sup_{x \in \Sigma^+_1}(\frac{|h_t(x)|}{1 + |x|} + |\nabla h_t(x)| + (1 + |x|)|\nabla^2h_t(x)|) \leq \eta  
    \end{equation*}
    for any given small $\eta > 0$. Then by \eqref{coefficient control}, we have $\|E_{h_t}h\|_{0;|\alpha| + \delta + 2, \hat{t}}\leq C(n,m)\eta \|h\|_{2;|\alpha| + \delta , \hat{t}}.$
    This implies that $\|h\|_{2;|\alpha| + \delta , \hat{t}} \leq C\eta \|h\|_{2;|\alpha| + \delta , \hat{t}}.$
    Thus, if we choose $\eta > 0$ small enough so that $C\eta \leq \frac{1}{2}$, then we have $\|h\|_{2;|\alpha| + \delta , \hat{t}} = 0$, i.e., $h \equiv 0$ for all sufficiently negative times. This implies that 
    \begin{equation*}
        \mu_t = \mathcal{H}^d\lfloor \Sigma^+_1 \text{ for all }t\leq\hat{t}.
    \end{equation*}
    To control $\mathcal{M}$ forward in time, we first use the avoidance principle (Appendix E in \cite{Chodosh2023-yl}) with nearby Hardt-Simon leaves as barriers to see that
\begin{equation*}
    \textup{spt}\mu_t \subset \Sigma^+_1 \text{ for all }t\geq \hat{t}.
\end{equation*}    
Unit-regularity of $\mathcal{M}$ then implies that $\mathcal{M}$ has to be a smooth static flow given by $\Sigma^+_1$ for all $t \in (-\infty, 0)$. This finishes the proof of Theorem \ref{main theorem2 : classification of ancient flows on one side of cone}.
\end{proof}
We finish this section by proving Corollary \ref{corollary : classification of low entropy one sided flow}. 
\begin{proof}[Proof of Corollary \ref{corollary : classification of low entropy one sided flow}]
It is enough to show that in either case, $\mathcal{M}$ is asymptotic to $\Sigma$ at infinity (Definition \ref{definition of asymptotic to cone at infinity}). Take any $\lambda_i \to \infty$. By the entropy bound in either case, we can always pass to a subsequence and extract a self-shrinking integral Brakke flow limit 
\begin{equation*}
    \mathcal{D}_{\lambda_i}\mathcal{M} \rightharpoonup \mathcal{M}^V\lfloor \{t < 0\}.
\end{equation*}
It remains to show that $\mathcal{M}^V\lfloor\{ t < 0\} = \mathcal{M}^{\Sigma}\lfloor \{ t< 0\}$. When $\mathcal{M}$ has entropy $< 2\lambda(\Sigma)$ and lies on one side of $\Sigma$ (Remark \ref{genuine one sided}), by the Frankel property for self-shrinkers (c.f. Corollary D.4 in \cite{Chodosh2024-qv}), we have
    \begin{equation*}
        \textup{spt}V \cap \Sigma \neq \emptyset.
    \end{equation*}
    Since $\textup{dim}_{H}(\textup{sing}\Sigma) =0$, by the strong maximum principle for stationary integral varifolds \cite{Wickramasekera2013ASS}, we see that $\textup{spt}V$ has to be equal to $\Sigma$. Then, constancy theorem for stationary integral varifolds \cite{simon1984lectures} together with the entropy bound implies that $V= \Sigma$. \\

We next consider when $\mathcal{M}$ is cyclic, has entropy $<2$ and does not cross $\mathcal{M}^{\Sigma}\lfloor \{t < 0\}$ smoothly (Definition \ref{definition of smoothly crossing}). Then, by Lemma 2.10 in \cite{chodosh2025mean}, both $V$ and $\Sigma$ are cyclic integral $F$-stationary varifolds with entropy $<2$ that do not cross each other smoothly. Then, Lemma 2.12 in \cite{chodosh2025mean} implies that $V = \Sigma$. Since $\lambda_i \to \infty$ is arbitrary in both cases, this implies that $\mathcal{M}$ is asymptotic to $\Sigma$ at infinity in either case. Then, Theorem \ref{main theorem2 : classification of ancient flows on one side of cone} applies, thus proving Corollary \ref{corollary : classification of low entropy one sided flow}.
\end{proof}
\section{Proof of Theorem \ref{main theorem1 : nongenericity of minimal quadratic cone}}\label{proof of nongenericity section}
In this last section, we prove Theorem \ref{main theorem1 : nongenericity of minimal quadratic cone}. The main idea follows \cite{Chodosh2024Improved, chodosh2025mean}. For a given closed embedded hypersurface $M \subset\mathbf{R}^{d+1}$, we can find a smooth foliation $\{M^s\}_{s \in S=(-\epsilon, \epsilon)}$ and some constant $\Lambda_0 > 0$ so that 
\begin{equation}\label{uniform entropy bound for all initial foliation data}
    \sup_{s \in S}\lambda(M^s) \leq \Lambda_0
\end{equation}
with $M^0 = M$ and $d(M^{s_1}, M^{s_2}) \geq |s_1 - s_2|$ for every $s_1, s_2 \in S$. We then consider the collection of all `good Brakke flows' (see Definition \ref{definition of good brakke flows}) starting from any one of the surfaces $M^s$, i.e.,
\begin{equation}\label{globalflowfamilyforfoliation}
    \mathcal{F}:= \bigcup_{s \in S}\mathfrak{F}(M^s).
\end{equation}
We define $\textup{Sing}_{\Sigma}(S)$ and $\textup{Sing}_{cone}(S)$ to be the collection of all singular points of any one of the `good flows' that are modeled on the multiplicity one area-minimizing quadratic cones, i.e., 
\begin{equation}\label{rigourous defintiion of singcone}
  \textup{Sing}_{\Sigma}(S)  := \bigcup_{\mathcal{M} \in \mathcal{F}}\textup{sing}_{\Sigma}(\mathcal{M}), \  \textup{Sing}_{cone}(S)  := \bigcup_{\mathcal{M} \in \mathcal{F}}\textup{sing}_{cone}(\mathcal{M}),  
\end{equation}
with $\textup{sing}_{\Sigma}(\mathcal{M}),\ \textup{sing}_{cone}(\mathcal{M})$ given by Definition \ref{defintion of regular/singular/conesingualr points}.\\

We first show that $\textup{Sing}_{cone}(S) $ is very small; namely, it has parabolic Hausdorff dimension $\leq 2$ (Proposition \ref{Hausdorff dimension estimate of singcone}). Then, to see which $M^s$ runs into one of these bad singularities along the flow, we consider the map
$$ \textup{Sing}_{cone}(S) \ni X \to s(X) \in S$$ 
which maps each bad singular point $X$ to the parameter $s$ corresponding to the initial data. Then, Theorem \ref{main theorem1 : nongenericity of minimal quadratic cone} is proved if we show that the image of $s$ is very small. This will be achieved by a super-quadratic H\"older estimate of $s$ (Proposition \ref{superquadratic estimate}). Once such an estimate is obtained, the smallness of $\textup{Sing}_{cone}(S) $ implies that its image has measure $0$ in $S$, thus proving Theorem \ref{main theorem1 : nongenericity of minimal quadratic cone}.\\

We first establish the parabolic Hausdorff dimension estimate of $\textup{Sing}_{cone}(S) $.
\begin{proposition}\label{Hausdorff dimension estimate of singcone}
Let $\textup{Sing}_{cone}(S) $ be given by \eqref{rigourous defintiion of singcone}. Then,
\begin{equation*}
    \textup{dim}_H^{par}(\textup{Sing}_{cone}(S) ) \leq 2.
\end{equation*}
Here, parabolic Hausdorff dimension means the usual Hausdorff dimension in spacetime $\mathbf{R}^{d+1} \times \mathbf{R}$ with the parabolic distance given in Definition \ref{definition of parabolic balls}.
\end{proposition}
Proposition \ref{Hausdorff dimension estimate of singcone} follows from the following lemma which restricts how two nearby points in $\textup{Sing}_{cone}(S) $ can be placed. \\

To state Lemma \ref{local version of hausdorff dimension estimate}, we first decompose $\textup{Sing}_{cone}(S)$ further according to how much the Gaussian density drops. Note that one can find a fixed constant $\epsilon_0 > 0$ so that 
\begin{equation*}
    \sup_{\Sigma}\lambda(\Sigma) \leq 2 - 2\epsilon_0
\end{equation*}
where $\Sigma$ is any area-minimizing quadratic cone in any dimensions (see Section \ref{preliminary section}).
\begin{definition}\label{definition of further decomposition of singcone}Let $\Sigma$ be an area-minimizing quadratic cone. For each $l \in \mathbf{N}$, we define
\begin{equation*}
    \textup{Sing}_{\Sigma}^l(S) := \{ X =(x,t)\in \textup{Sing}_{\Sigma}(S)\ | \ t > \frac{1}{l^2}, \ \Theta(X, \mathcal{M}, \frac{1}{l}) \leq 2- \epsilon_0 < 2 \text{ for some }\mathcal{M} \in \mathcal{F} \text{ with }T_X\mathcal{M }=\mathcal{M}^{\Sigma}\}.
\end{equation*}
Likewise, we define
\begin{equation*}
    \textup{Sing}_{cone}^l(S):= \bigcup_{\Sigma}\textup{Sing}_{\Sigma}^l(S).
\end{equation*}
\end{definition}
\begin{remark}
    By Huisken's monotonicity formula, we have
    \begin{equation*}
        \textup{Sing}_{\Sigma}(S) = \bigcup_{l \in \mathbf{N}}\textup{Sing}_{\Sigma}^l(S), \ \textup{Sing}_{cone}(S) = \bigcup_{l \in \mathbf{N}}\textup{Sing}_{cone}^l(S).
    \end{equation*}
\end{remark}
\begin{lemma}\label{local version of hausdorff dimension estimate}
    Let $X_0  = (x_0, t_0)\in \textup{Sing}^l_{cone}(S) $ for some $l \in \mathbf{N}$. Then, for every $\epsilon > 0$, there exists $r = r_{\epsilon, X_0,l} > 0$ so that 
    \begin{equation*}
        \textup{Sing}^l_{cone}(S)  \cap P_{r}(X_0) \subset \{ (x,t) \in P_r(X_0)\ | \ |x - x_0| \leq \epsilon \sqrt{|t - t_0|}\}.
    \end{equation*}
\end{lemma}
\begin{remark}
    Intuitively, Lemma \ref{local version of hausdorff dimension estimate} asserts that at very small scales centered at $X_0$, $\textup{Sing}^l_{cone}(S) $ has to look like the time axis $\{x_0\} \times \mathbf{R}$. Note that this is can also be expected if we think about the area-minimizing quadratic cone and its nearby Hardt-Simon leaves as Brakke flows. 
\end{remark}
\begin{proof}[Proof of Lemma \ref{local version of hausdorff dimension estimate}]
    Suppose Lemma \ref{local version of hausdorff dimension estimate} is false. Then, for some fixed $\epsilon  > 0$, $X_0 \in \textup{Sing}^l_{cone}(\mathcal{M}) $ with $\mathcal{M} \in \mathcal{F}$, we can find a sequence of flows $\mathcal{M}^j \in \mathcal{F}$, $X_j = (x_j, t_j) \in \textup{Sing}_{cone}^l(S)  \cap \textup{supp}\mathcal{M}^j\cap P_{1/j}(X_0)$ with $|x_0 - x_j| >\epsilon\sqrt{|t_0 - t_j|}$. We then consider the rescaled sequence of flows
    \begin{equation}\label{rescaled sequence in proof of local picture}
        \hat{\mathcal{M}}^j := \mathcal{D}_{|X_j - X_0|}(\mathcal{M}^j - X_0), \ \mathcal{N}^j:= \mathcal{D}_{|X_j - X_0|}(\mathcal{M} - X_0).
    \end{equation}
By the entropy bound \eqref{uniform entropy bound for all initial foliation data}, by passing to a subsequence, we can extract two limit flows
\begin{equation*}
    \hat{\mathcal{M}}^j \rightharpoonup \hat{\mathcal{M}}^{\infty}, \ \mathcal{N}^j \rightharpoonup \mathcal{N}^{\infty}.
\end{equation*}
Also, because of the assumption $|x_j - x_0| \geq \epsilon\sqrt{|t_0 - t_j|}$, by passing to a further subsequence, we can extract a limit
\begin{equation*}
    \hat{X}_j =\mathcal{D}_{|X_j - X_0|}(X_j - X_0) \to \hat{X}_{\infty} \notin \{0\} \times \mathbf{R}, \ |\hat{X}_{\infty}| = 1.
\end{equation*}
We now determine these two limit flows. We first consider $\mathcal{N}^{\infty}$. By the assumption that $X_0 \in \textup{Sing}_{cone}(\mathcal{M})$, uniqueness of tangent flow at $X_0$ given by Proposition \ref{uniquenss of tangent flow} implies that
\begin{equation*}
    \mathcal{N}^{\infty} \lfloor \{t < 0\} = \mathcal{M}^{\Sigma}\lfloor \{t < 0\}
\end{equation*}
for some area-minimizing quadratic cone $\Sigma$. Then, since $\mathcal{N}^{\infty}$ is unit-regular for all later times, we have
\begin{equation*}
    \mathcal{N}^{\infty} \equiv \mathcal{M}^{\Sigma}.
\end{equation*}
We now consider $\hat{\mathcal{M}}^{\infty}$. Since $\hat{\mathcal{M}}^{\infty}$ is a Brakke flow limit of a sequence of cyclic unit-regular integral Brakke flows, so is $\hat{\mathcal{M}}^{\infty}$. Also, since $X_j \in \textup{Sing}_{cone}^l(S)$, we have after rescaling, 
\begin{equation*}
    \sup_{j}\Theta( \hat{\mathcal{M}}^j,\hat{X}_j, \frac{1}{l |X_j - X_0|}) \leq 2 - \epsilon_0 < 2.
\end{equation*}
The uniform entropy bound \eqref{uniform entropy bound for all initial foliation data} together with the monotonicity of the Gaussian density implies that for each $r > 0$
\begin{equation*}
 \Theta( \hat{\mathcal{M}}^{\infty},\hat{X}_{\infty}, r) \leq \limsup_{j \to \infty}\Theta( \hat{\mathcal{M}}^j, \hat{X}_j,\frac{1}{l |X_j - X_0|}) \leq 2 - \epsilon_0 < 2. 
\end{equation*}
Therefore, 
$\hat{\mathcal{M}}^{\infty}$ has entropy $<2$. Finally, by Lemma 2.11 in \cite{chodosh2025mean}, $\mathcal{M}^j$ and $\mathcal{M}$ do not cross smoothly (Definition \ref{definition of smoothly crossing}). Therefore, $\hat{\mathcal{M}}^j$, $\mathcal{N}^j$ also do not cross smoothly. Then, Remark \ref{not smooth crossing preserved under Brake flowlimit } implies that $\hat{\mathcal{M}}^{\infty}$ and $\mathcal{N}^{\infty} = \mathcal{M}^{\Sigma}$ do not cross smoothly. Then, by Corollary \ref{corollary : classification of low entropy one sided flow} together with unit-regularity implies that either $\hat{\mathcal{M}}^{\infty} \equiv \mathcal{M}^{\Sigma}$ or $\hat{\mathcal{M}}^{\infty}$ is a static flow given by a multiplicity one Hardt-Simon leaf. \\

We claim that this is a contradiction. Note that $\hat{X}_{\infty} \notin \{0\} \times \mathbf{R}$.
However, since $X_j \in \textup{sing}_{cone}(\mathcal{M}^j)$ and $\hat{\mathcal{M}}^{\infty}$ is always smooth away from $\{0\} \times \mathbf{R}$, the upper semi-continuity of Gaussian density implies that
\begin{equation*}
    1 = \Theta(\hat{\mathcal{M}}^{\infty},\hat{X}_{\infty}) \geq \limsup_{j \to \infty}\Theta(\hat{\mathcal{M}^j},  \hat{X}^j) = \limsup_{j \to \infty}\Theta(\mathcal{M}^j, X^j)> 1
\end{equation*}
which is a contradiction. 
This proves Lemma \ref{local version of hausdorff dimension estimate}.
\end{proof}
By `adding up' this local picture in Lemma \ref{local version of hausdorff dimension estimate}, we obtain Proposition \ref{Hausdorff dimension estimate of singcone}.
\begin{proof}[Proof of Proposition \ref{Hausdorff dimension estimate of singcone}]
Using Lemma \ref{local version of hausdorff dimension estimate}, we decompose the set $\textup{Sing}_{cone}(S)$ into
\begin{equation*}
    \textup{Sing}_{cone}(S) = \bigcup_{n,l = 1}^{\infty}C_{n,l}, \ C_{n,l} := \{ X \in \textup{Sing}^l_{cone}(S) \ | \ \text{Lemma \ref{local version of hausdorff dimension estimate} holds for $r = \frac{1}{n}$ with $\epsilon = \frac{1}{2}$}\}.
\end{equation*}
We now look at individual $C_{n,l}$. Take any spacetime point $X_0$ and consider the map
\begin{equation*}
    C_{n,l} \cap P_{1/2n}(X_0) \ni X= (x,t) \to
\pi(X) := (0,t) \in \{0\} \times \mathbf{R}.
\end{equation*}
Then, for any $X = (x,t), Y = (y,s) \in C_{n,l} \cap P_{1/2n}(X_0)$, we see that
\begin{equation*}
    |\pi(X) - \pi(Y)| = \sqrt{|t - s|} = |X- Y|
\end{equation*}
since $|x - y| \leq\frac{1}{2}\sqrt{|t - s|}$ by Lemma \ref{local version of hausdorff dimension estimate} applied to either $X$ or $Y$ as the basepoint. This means that the set $C_{n,l} \cap P_{1/2n}(X_0)$ maps isometrically onto a subset of $\{0\} \times \mathbf{R}$. This implies that
\begin{equation*}
    \textup{dim}_{H}^{par}(C_{n,l} \cap 
    P_{1/2n}(X_0)) \leq 2.
\end{equation*}
By taking countable covering of $C_{n,l}$ with $P_{1/2n}(X_i)$ and then taking the union of all $C_{n,l}$, this proves Proposition \ref{Hausdorff dimension estimate of singcone}. 
\end{proof}
We now establish the super-quadratic H\"older estimate of the map $s$. 
\begin{definition}\label{definition of initial data map s}
    We define the initial data map 
    \begin{equation*}
        \textup{Sing}_{cone}(S) \ni X \to s(X) \in S
    \end{equation*}
    if there exists $\mathcal{M} \in \mathfrak{F}(M^{s(X)})$ so that $X \in \textup{supp}(\mathcal{M})$.
\end{definition}
\begin{remark}\label{well definedness of initial time map}
    The avoidance principle implies that there can be only one such $s(X)$; hence, the map $s$ is well defined. 
\end{remark}
\begin{proposition}[c.f. Theorem 1.7 in \cite{Chodosh2024Improved}, Proposition 5.10 in \cite{chodosh2025mean}]\label{superquadratic estimate}
For every $0 < \kappa < -\alpha - 1$, an area-minimizing quadratic cone $\Sigma$ and $l \in \mathbf{N}$, the following property holds: let $X_0 = (x_0, t_0) \in \textup{Sing}^l_{\Sigma}(S)$. Then, there exist $r = r_{X_0} > 0$ and $C = C_{X_0} >0$ so that for any $X \in \textup{Sing}^l_{\Sigma}(S)\cap P_{r}(X_0)$, 
\begin{equation*}
    |s(X) - s(X_0)| \leq C|X - X_0|^{2 + \kappa}.
\end{equation*}
\end{proposition}
The proof of Proposition \ref{superquadratic estimate} is a direct adaptation of the ideas in \cite{chodosh2025mean} to our setting; namely, we first prove a decay estimate for the `distance' between two flows as one moves from one scale to the next (Lemma \ref{decay estimate for distance}). Iterating this estimate then yields Proposition \ref{superquadratic estimate}.\\

We first record the basic spectral properties of $\Sigma$.
\begin{lemma}\label{basic regularity and spectral properties of cone}
    Let $\Sigma$ be an area-minimizing quadratic cone in $\mathbf{R}^{d+1}$ and $\kappa \in (0, -\alpha - 1)$. Then, there exist $c_0 = c_0(\Sigma, \kappa) \in (0,\frac{1}{100})$ and $r_0 = r_0(\Sigma, \kappa) > 0$ so that 
        \begin{equation*}
            2\mu(\Sigma_{c_0r_0, r_0})  +2< -\kappa.
        \end{equation*}
        Here, 
        \begin{equation}\label{definition of muOmega}
            \mu(\Sigma_{c_0r_0, r_0}) : = \inf \{ \int_{\Sigma_{c_0r_0, r_0}}(|\nabla f|^2 - |A|^2f^2 - \frac{1}{2}f^2)e^{-\frac{|x|^2}{4}}d\mathcal{H}^d\ | \ f \in C^{\infty}_c(\Sigma_{c_0r_0, r_0}), \ \int_{\Sigma_{c_0r_0, r_0}}f^2e^{-\frac{|x|^2}{4}}d\mathcal{H}^d = 1\}.
        \end{equation}
\end{lemma}
\begin{proof}[Proof of Lemma \ref{basic regularity and spectral properties of cone}]
Note that $2\mu(\Sigma\setminus \{0\}) = \alpha - 1< -\kappa $. This is because the formula \eqref{definition of muOmega} captures the first eigenvalue of the linearized rescaled mean curvature operator \eqref{linearzed RMCF at cone}. Since
\begin{equation*}
    \bigcup_{r_0 > 0, c_0 \in (0,1)}\Sigma_{c_0r_0, r_0} = \Sigma \setminus \{0\},
\end{equation*}
we can find some large $r_0 = r_0(\Sigma, \kappa)>0$ and a small $c_0(\Sigma, \kappa) > 0$ so that $2\mu(\Sigma_{c_0r_0, r_0})+2 <  - \kappa$. 
\end{proof}
To establish the decay estimate for our nonlinear problem (Lemma \ref{decay estimate for distance}), we first consider the model linear equation.
\begin{lemma}\label{growth lemma for linear equation}
Let $\varphi > 0$ denote the first eigenfunction of the operator \eqref{linearzed RMCF at cone} on $\Sigma_{c_0r_0, r_0}$ with Dirichlet boundary conditions. Suppose that $\Tilde{u} \in C^{\infty}(\Sigma_{c_0r_0, r_0} \times [\tau_0, \tau_1])$ satisfies
\begin{equation*}
    \partial_{\tau}\Tilde{u} = L\Tilde{u}, \ \Tilde{u} \geq 0.
\end{equation*}
Then, for all $\tau \in [\tau_0, \tau_1]$, so that
\begin{equation*}
    \int_{\Sigma_{c_0r_0, r_0}}\Tilde{u}_{\tau}\varphi e^{-\frac{|x|^2}{4}}d\mathcal{H}^d \geq e^{-\mu(\Sigma_{c_0r_0, r_0})(\tau - \tau_0)}\int_{\Sigma_{c_0r_0, r_0}}\Tilde{u}_{\tau_0}\varphi e^{-\frac{|x|^2}{4}}d\mathcal{H}^d.
\end{equation*} 
Moreover, there exists $H= H(\Sigma, \kappa) > 0$ so that for any $\Tilde{u} \in C^{\infty}(\Sigma_{\frac{c_0r_0}{4}, 4r_0} \times [\tau_0-2, \tau_0])$, $\partial_{\tau}\Tilde{u} = L\Tilde{u}, \ \Tilde{u} \geq 0$, we have
\begin{equation*}
    \sup_{\Sigma_{\frac{c_0r_0}{3}, 3r_0}}\Tilde{u}_{\tau_0 -1}\leq H\inf_{\Sigma_{\frac{c_0r_0}{3}, 3r_0}}\Tilde{u}_{\tau_0}.
\end{equation*}
\end{lemma}
\begin{proof}[Proof of Lemma \ref{growth lemma for linear equation}]
The first inequality is obtained by differentiating the integral in $\tau$ and doing integration by parts, using the boundary condition of $\varphi$ and the sign of $\Tilde{u}$ to control the boundary terms. This yields
\begin{equation*}
    \frac{d}{d\tau}\int_{\Sigma_{c_0r_0, r_0}}\Tilde{u}_{\tau}\varphi e^{-\frac{|x|^2}{4}}d\mathcal{H}^d \geq -\mu(\Sigma_{c_0r_0, r_0})\int_{\Sigma_{c_0r_0, r_0}}\Tilde{u}_{\tau}\varphi e^{-\frac{|x|^2}{4}}d\mathcal{H}^d .
\end{equation*}
Integrating in $\tau$ proves the first part of Lemma \ref{growth lemma for linear equation}. The second part is just the usual parabolic Harnack inequality. 
\end{proof}
We are now ready to prove the key decay estimate (Lemma \ref{decay estimate for distance}).
\begin{lemma}[c.f. Proposition 4.12 in \cite{chodosh2025mean}]\label{decay estimate for distance}
    Fix any $\Lambda_0 > 0$, $l \in \mathbf{N}$ and $\kappa \in (0, -\alpha-1)$. Let $r_0, c_0 >0$ be from Lemma \ref{basic regularity and spectral properties of cone}. There exists $\gamma = \gamma( \kappa, \Sigma) \in (0,1)$ so that the following holds: 
    let $(X, \mathcal{M})$ be an unit-regular cyclic integral Brakke flow in $\mathbf{R}^{d+1}$ so that $X = (x, t) \in \textup{supp}\mathcal{M}$ with $t > 0$, $\lambda(\mathcal{M}) \leq\Lambda_0$ and
    \begin{equation*}
        T_{X}\mathcal{M} = \mathcal{M}^{\Sigma},
    \end{equation*}
    i.e., the tangent flow of $\mathcal{M}$ at $X$ is $\mathcal{M}^{\Sigma}$. Then, there exists $r_1 > 0$ so that if $(X', \mathcal{M}')$ where $\mathcal{M}'$ is an unit-regular cyclic integral Brakke flow with $X' \in \textup{supp}\mathcal{M}'$ so that 
    \begin{enumerate}
        \item $T_{X'}\mathcal{M}' = \mathcal{M}^{\Sigma}$, $\lambda(\mathcal{M}') \leq \Lambda_0$, $\Theta(X', \mathcal{M}' , \frac{1}{l}) \leq 2 - \epsilon_0$,
        \item $X' \in P_{r\gamma}(X)$ for some $0 < r \leq r_1$,
        \item $\mathcal{M}$, $\mathcal{M}'$ do not cross smoothly,
    \end{enumerate}
    then, 
    \begin{enumerate}
        \item $\mathcal{R}_{r_0, c_0}(-1;\mathcal{N}) :=\textup{supp}\mathcal{N}(-1) \cap (B_{2r_0}(0) \setminus B_{\frac{1}{2}c_0r_0}(0))\neq \emptyset$, smooth, and is graphical over some $\Sigma_{c_0r_0, r_0} \subset \Omega_{\mathcal{N}} \subset \Sigma \setminus \{0\}$ with weighted $C^{10}$ norm (Definition \ref{Weighted Ck norms}) of the graph function $\leq \frac{1}{1000}$ for $\mathcal{N} = \mathcal{D}_r(\mathcal{M} - X), \ \mathcal{D}_{r\gamma}(\mathcal{M} - X), \ \mathcal{D}_r(\mathcal{M}' - X), \ \mathcal{D}_{r\gamma}(\mathcal{M}' - X)$. 
        \item  
        \begin{align*}
       d(\mathcal{R}_{r_0, c_0}&(-1;\mathcal{D}_{r}(\mathcal{M} - X)), \mathcal{R}_{r_0, c_0}(-1;\mathcal{D}_{r}(\mathcal{M}' - X))) \\ &\leq \gamma^{2 + \kappa}d(\mathcal{R}_{r_0, c_0}(-1;\mathcal{D}_{r\gamma}(\mathcal{M} - X)), \mathcal{R}_{r_0, c_0}(-1;\mathcal{D}_{r\gamma}(\mathcal{M}' - X))) .
   \end{align*}
    \end{enumerate}

\end{lemma}
\begin{proof}[Proof of Lemma \ref{decay estimate for distance}]
    The proof is an adaptation of the proof of Proposition 4.12 in \cite{chodosh2025mean}. Suppose Lemma \ref{decay estimate for distance} is false for some $\gamma \in (0,1)$ to be determined. Then, there exists a sequence $(X_j', \mathcal{M}_j')$ and $r_j \to 0$ so that 
    \begin{enumerate}
        \item \label{entropy bound}$X_j' \in \textup{supp}\mathcal{M}_j', \ T_{X_j'}\mathcal{M}_j' = \mathcal{M}^{\Sigma}, \ \lambda(\mathcal{M}_j') \leq\Lambda_0$, $\Theta(X'_j, \mathcal{M}_j' , \frac{1}{l}) \leq 2 - \epsilon_0$.
        \item \label{closeness of basepoints} $|X_j' - X| \leq \gamma r_j$.
        \item \label{nosmoothcrossingassumption}$\mathcal{M}$, $\mathcal{M}_j'$ do not cross smoothly.
        \item One of the conclusions in Lemma \ref{decay estimate for distance} fail. 
   
    \end{enumerate}
    We define the rescaled sequence of flows
    \begin{equation*}
        \hat{\mathcal{M}}_j := \mathcal{D}_{r_j}(\mathcal{M} - X), \ \hat{\mathcal{M}}_j' := \mathcal{D}_{r_j}(\mathcal{M}_j' - X).
    \end{equation*}
    By the entropy bound \eqref{entropy bound}, we can extract Brakke flow limits
    \begin{equation*}
        \hat{\mathcal{M}}_j \rightharpoonup \mathcal{M}^{\Sigma}, \ \hat{\mathcal{M}}_j' \rightharpoonup\hat{\mathcal{M}}_{\infty}'
    \end{equation*}
    by possibly passing to a subsequence. Note that the limit $\hat{\mathcal{M}}_j \rightharpoonup\mathcal{M}^{\Sigma}$ is by the assumption that the tangent flow of $\mathcal{M}$ at $X$ is given by $\mathcal{M}^{\Sigma}$ together with the uniqueness of such tangent flows (Proposition \ref{uniquenss of tangent flow}).\\

    We claim that the second limit is also $\mathcal{M}^{\Sigma}$. The assumptions \eqref{entropy bound} and \eqref{nosmoothcrossingassumption} together with $t > 0$ condition imply that $\hat{\mathcal{M}}_{\infty}'$ is an ancient unit-regular cyclic integral Brakke flow that does not cross $\mathcal{M}^{\Sigma}$ smoothly. Moreover, by repeating the arguments in the proof of Lemma \ref{local version of hausdorff dimension estimate}, assumption \eqref{entropy bound} implies that $\lambda(\hat{\mathcal{M}}_{\infty}') \leq 2 - \epsilon_0 < 2$. Therefore, Corollary \ref{corollary : classification of low entropy one sided flow} implies that either $\hat{\mathcal{M}}_{\infty}' = \mathcal{M}^{\Sigma}$ or $\hat{\mathcal{M}}_{\infty}'$ is a static flow given by a multiplicity one Hardt-Simon leaf. By assumption \eqref{closeness of basepoints}, by passing to a further subsequence, we can also assume that
    \begin{equation*}
        \hat{X}_j' : = \frac{X_j' -X}{r_j} \to \hat{X}_{\infty}' \in \overline{P_{\gamma}(0)}.
    \end{equation*}
    Since $\hat{X}_j' \in \textup{sing}(\hat{\mathcal{M}}_j')$ by assumption \eqref{entropy bound}, we see that $\hat{X}_{\infty}' \in \textup{sing}(\hat{\mathcal{M}}_{\infty}')$. This rules out the second case, thus proving $\hat{\mathcal{M}}_{\infty}' = \mathcal{M}^{\Sigma}$. \\

Since $\mathcal{D}_{r_j}(\mathcal{M} - X), \ \mathcal{D}_{r_j}(\mathcal{M}_j' - X) \rightharpoonup \mathcal{M}^{\Sigma}$, so do $\mathcal{D}_{\gamma r_j}(\mathcal{M} - X), \ \mathcal{D}_{\gamma r_j}(\mathcal{M}_j' - X)$. Then, Brakke's local regularity theory \cite{brakke2015motion} implies that the first conclusion holds for all sufficiently large $j$.\\

We thus see that 
\begin{align}\label{reverse inequality }
       d(\mathcal{R}_{r_0, c_0}&(-1;\mathcal{D}_{r_j}(\mathcal{M} - X)), \mathcal{R}_{r_0, c_0}(-1;\mathcal{D}_{r_j}(\mathcal{M}_j' - X))) \\ &> \gamma^{2 + \kappa}d(\mathcal{R}_{r_0, c_0}(-1;\mathcal{D}_{r_j\gamma}(\mathcal{M} - X)),\mathcal{R}_{r_0, c_0}(-1;\mathcal{D}_{r_j\gamma}(\mathcal{M}_j' - X))) .\notag
   \end{align}
   for all sufficiently large $j$. Let us rewrite the above inequality using the sequence of rescaled Brakke flows
   \begin{equation*}
       \Tilde{\mathcal{M}}_j(\tau) : = e^{\frac{\tau}{2}}\mathcal{D}_{r_j}(\mathcal{M} - X)(-e^{-\tau}), \ \Tilde{\mathcal{M}}_j'(\tau) : = e^{\frac{\tau}{2}}\mathcal{D}_{r_j}(\mathcal{M}_j' - X)(-e^{-\tau}).
   \end{equation*}
   Then, \eqref{reverse inequality } becomes
   \begin{align}\label{reverse inequality in rescaled variabls}
       d(\mathcal{R}_{r_0, c_0}&(0;\Tilde{\mathcal{M}}_j), \mathcal{R}_{r_0, c_0}(0;\Tilde{\mathcal{M}}_j')) \\ &> \gamma^{2 + \kappa}d(\mathcal{R}_{r_0, c_0}(-2\ln \gamma;\Tilde{\mathcal{M}}_j),  \mathcal{R}_{r_0, c_0}(-2\ln \gamma;\Tilde{\mathcal{M}}_j')) := \gamma^{2 + \kappa}\Tilde{d}_j,\notag
   \end{align}
   where the sets are given by $\mathcal{R}_{r_0, c_0}(\tau;\Tilde{\mathcal{N}}) :=\textup{supp}\Tilde{\mathcal{N}}(\tau) \cap (B_{2r_0}(0) \setminus B_{\frac{1}{2}c_0r_0}(0))$.\\

   By our previous discussion, we have $\Tilde{\mathcal{M}}_j, \Tilde{\mathcal{M}}_j' \rightharpoonup \Tilde{\mathcal{M}}^{\Sigma}$ and that they do not cross each other smoothly. Therefore, there exist an exhaustion $\Tilde{W}_j$ of $\Sigma \setminus \{0\} \times \mathbf{R}$ and smooth functions $\Tilde{w}_j, \Tilde{w}_j' \in C^{\infty}(\Tilde{W}_j)$ so that by possibly switching the choice of unit normal on $\Sigma$, they satisfy
   \begin{equation*}
       (\partial_{\tau} - L_j)(\Tilde{w}_j - \Tilde{w}_j') = 0 \text{ in }\Tilde{W}_j, \ \Tilde{w}_j - \Tilde{w}_j' \geq 0
   \end{equation*}
   with $L_j$ being uniformly elliptic operators so that $L_j \to L$ in $C^{\infty}_{loc}(\Sigma \setminus\{0\} \times \mathbf{R})$ with $L$ being the linearized rescaled mean curvature operator given by \eqref{linearzed RMCF at cone}. \\

   We now define
   \begin{equation*}
       \Tilde{u}_j := \frac{1}{\Tilde{d}_j}(\Tilde{w}_j - \Tilde{w}_j'),
   \end{equation*}
   where $\Tilde{d}_j$ is given by \eqref{reverse inequality in rescaled variabls}. Note that $\Tilde{d}_j > 0$ for all sufficiently large $j$, or else strong maximum principle implies that both sides of \eqref{reverse inequality in rescaled variabls} has to vanish which is a contradiction. By a standard geometric argument, one can see that 
   \begin{equation*}
       \inf_{\Sigma_{\frac{c_0r_0}{3}, 3r_0}}\Tilde{u}_j(\cdot, -2\ln \gamma) \leq 1 + o(1) \text{ as }j \to \infty.
   \end{equation*}
   Moreover, the operator $L_j$ can be made arbitrarily close to $L$ in $\Sigma_{\frac{c_0r_0}{4}, 4r_0}$. Thus, Lemma \ref{growth lemma for linear equation} implies that for all $j$ large, we have
   \begin{equation}\label{uniform upper bound}
       \sup_{\Sigma_{\frac{c_0r_0}{3}, 3r_0}}\Tilde{u}_j(\cdot, -2\ln \gamma-1) \leq 2H.
   \end{equation}
   In fact, by using the parabolic Harnack inequality on a chain of balls and the interior Schauder estimates, we have analogous local uniform $C^k$ bounds in $\Sigma \setminus \{0\} \times (-\infty, -2\ln \gamma)$. Thus, by passing to a subsequence, we can extract a local smooth limit $\Tilde{u}_j \to \Tilde{u} \in C^{\infty}(\Sigma \setminus \{0\} \times (-\infty, -2\ln\gamma))$ which satisfies
   \begin{equation*}
       (\partial_{\tau} - L)\Tilde{u} = 0, \ \sup_{\Sigma_{\frac{c_0r_0}{3}, 3r_0}}\Tilde{u}(\cdot, -2\ln \gamma-1) \leq 2H.
   \end{equation*}
   Moreover, by dividing both sides of \eqref{reverse inequality in rescaled variabls} by $\Tilde{d}_j$, standard geometric argument implies
  $$\inf_{\Sigma_{c_0r_0, r_0}}\Tilde{u}(\cdot, 0) \geq \gamma^{2 + \kappa}.$$
   We now apply the integral inequality in Lemma \ref{growth lemma for linear equation} with the eigenfunction $\varphi > 0$ satisfying $\int_{\Sigma_{c_0r_0, r_0}}\varphi e^{-\frac{|x|^2}{4}}d\mathcal{H}^d = 1$. Then, we have
   \begin{align*}
       \gamma^{2 + \kappa} & \leq \int_{\Sigma_{c_0r_0, r_0}}\Tilde{u}_0\varphi e^{-\frac{|x|^2}{4}}d\mathcal{H}^d  \\ & \leq e^{-\mu(\Sigma_{c_0r_0, r_0})(1 + 2\ln \gamma)}\int_{\Sigma_{c_0r_0, r_0}}\Tilde{u}_{-2\ln\gamma - 1}\varphi e^{-\frac{|x|^2}{4}}d\mathcal{H}^d \\ & \leq C(\Sigma, \kappa)\gamma^{-2\mu(\Sigma_{c_0r_0, r_0})}\sup_{\Sigma_{c_0r_0, r_0}}\Tilde{u}(\cdot, -2\ln\gamma - 1) \\& \leq C(\Sigma, \kappa)\gamma^{-2\mu(\Sigma_{c_0r_0, r_0})}\sup_{\Sigma_{\frac{c_0r_0}{3}, 3r_0}}\Tilde{u}(\cdot, -2\ln \gamma-1) \leq C(\Sigma, \kappa)\gamma^{-2\mu(\Sigma_{c_0r_0, r_0})}.
   \end{align*}
   Therefore, we see that
   \begin{equation*}
       \gamma^{\kappa + 2 +2\mu(\Sigma_{c_0r_0, r_0})} \leq C(\Sigma, \kappa).
   \end{equation*}
   However, since $\kappa + 2 +2\mu(\Sigma_{c_0r_0, r_0})<0$ by Lemma \ref{basic regularity and spectral properties of cone}, we can choose $\gamma = \gamma(\Sigma, \kappa) \in (0,1)$ so that $\gamma^{\kappa + 2 +2\mu(\Sigma_{c_0r_0, r_0})} > 2C(\Sigma, \kappa)$ which gives the desired contradiction; hence, proving Lemma \ref{decay estimate for distance}.
\end{proof}
We are now ready to prove Proposition \ref{superquadratic estimate}.
\begin{proof}[Proof of Proposition \ref{superquadratic estimate}]
    Fix any $\kappa \in (0, -1-\alpha)$ and $l \in \mathbf{N}$. By the entropy bound \eqref{uniform entropy bound for all initial foliation data}, we have
    \begin{equation*}
        \sup_{s \in S}\lambda(M^s) \leq\Lambda_0.
    \end{equation*}
Choose any $\mathcal{M} \in \mathfrak{F}(M^{s(X_0)})$ so that $T_{X_0}\mathcal{M} = \mathcal{M}^{\Sigma}$, and set $r_{X_0} := r_1\gamma > 0$ with $r_1, \gamma > 0$ from Lemma \ref{decay estimate for distance} with the chosen $\kappa, \Lambda_0$ at the basepoint $X_0$. Note that since $X_0 = (x_0, t_0) \in  \textup{sing}^l_{\Sigma}(S)$, $t_0 > 0$; hence, Lemma \ref{decay estimate for distance} is applicable. Choose any $X \in P_{r_{X_0}}(X_0)\cap \textup{sing}^l_{\Sigma}(S)$. Since $\gamma \in (0,1)$, we can find $m \in \mathbf{N}$ so that
    \begin{equation*}
        r_1\gamma^{m+1} \leq |X - X_0| \leq r_1 \gamma^{m}.
    \end{equation*}
    Pick $\mathcal{M}' \in \mathfrak{F}(M^{s(X)})$ with $X \in \textup{supp}\mathcal{M}'$ so that (i) $T_{X}\mathcal{M}' = \mathcal{M}^{\Sigma}$ and (ii) $\Theta(X, \mathcal{M}', \frac{1}{l}) \leq 2 - \epsilon_0$. We apply Lemma \ref{decay estimate for distance} with $r = r_1\gamma^j$ for $j = 0,1,2,...,m-1$. This implies 
      \begin{align*}
       d(\mathcal{R}_{r_0, c_0}&(-1;\mathcal{D}_{r_1\gamma^j}(\mathcal{M} - X_0)),\mathcal{R}_{r_0, c_0}(-1;\mathcal{D}_{r_1\gamma^j}(\mathcal{M}' - X_0))) \\ &\leq \gamma^{2 + \kappa}d(\mathcal{R}_{r_0, c_0}(-1;\mathcal{D}_{r_1\gamma^{j+1}}(\mathcal{M} - X_0)), \mathcal{R}_{r_0, c_0}(-1;\mathcal{D}_{r_1\gamma^{j+1}}(\mathcal{M}' - X_0))) .
   \end{align*}
   Combining the above estimates together for all $j = 0,1,2,...,m-1$, we have
    \begin{align*}
       d(\mathcal{R}_{r_0, c_0}&(-1;\mathcal{D}_{r_1}(\mathcal{M} - X_0)),\mathcal{R}_{r_0, c_0}(-1;\mathcal{D}_{r_1}(\mathcal{M}' - X_0))) \\ &\leq \gamma^{(2 + \kappa)m}d(\mathcal{R}_{r_0, c_0}(-1;\mathcal{D}_{r_1\gamma^m}(\mathcal{M} - X_0)), \mathcal{R}_{r_0, c_0}(-1;\mathcal{D}_{r_1\gamma^m}(\mathcal{M}' - X_0))) .
   \end{align*}
   The left hand side can be estimated from below by
   \begin{equation*}
       |s(X) - s(X_0)| \leq C(r_1)d(\mathcal{R}_{r_0, c_0}(-1;\mathcal{D}_{r_1}(\mathcal{M} - X_0)),\mathcal{R}_{r_0, c_0}(-1;\mathcal{D}_{r_1}(\mathcal{M}' - X_0))) 
   \end{equation*}
   due to the avoidance principle. On the other hand, since both sets on the right hand side are contained in $B_{10r_0}(0)$, the right hand side is bounded from above by $20r_0\gamma^{(2+ \kappa)m}$.\\

   Therefore, we obtain the estimate
   \begin{equation*}
       |s(X) - s(X_0)| \leq C(X_0)\gamma^{(2 + \kappa)m}.
   \end{equation*}
   Replacing $\gamma^m \leq \frac{|X - X_0|}{r_1\gamma}$ implies
   \begin{equation*}
       |s(X) - s(X_0)| \leq C(X_0)|X - X_0|^{2 + \kappa}.
   \end{equation*}
   Since $X \in P_{r_{X_0}}(X_0)\cap \textup{Sing}_{\Sigma}^l(S)$ is arbitrary, this proves Proposition \ref{superquadratic estimate}.
\end{proof}
We finally prove Theorem \ref{main theorem1 : nongenericity of minimal quadratic cone} using Proposition \ref{Hausdorff dimension estimate of singcone} and Proposition \ref{superquadratic estimate}. 
\begin{proof}[Proof of Theorem \ref{main theorem1 : nongenericity of minimal quadratic cone}]
We consider a smooth closed embedded hypersurface $M \subset \mathbf{R}^{d+1}$. Then, we can find a local foliation $(M^s)_{s \in (-\epsilon, \epsilon) = S}$ and a constant $\Lambda_0 > 0$ so that (i) $M^0 = M$, (ii) $|s_1 - s_2|\leq d(M^{s_1}, M^{s_2}) \leq C_0|s_1 - s_2| $, and
\begin{equation*}
    \textup{(iii)}\ \sup_{s \in S}\lambda(M^s) \leq \Lambda_0.
\end{equation*}
 We now consider the image of $\textup{sing}_{cone}(S)$ under the map $X \to s(X)$ given in Definition \ref{definition of initial data map s}
\begin{equation}\label{definition of Sbad}
    S_{bad} := s(\textup{sing}_{cone}(S)). 
\end{equation}
We claim that $|S_{bad}| = 0$, i.e., $S_{bad} \subset S$ has zero Lebesgue measure in the interval $S$. \\

Pick any $d$-dimensional area-minimizing quadratic cone $\Sigma$ and $\kappa \in (0, -1-\alpha)$. By Proposition \ref{superquadratic estimate}, we get the decomposition
\begin{equation*}
    \textup{sing}_{\Sigma}(S) = \bigcup_{n,l =1}^{\infty}C_{n,l,\Sigma}, \ C_{n,l,\Sigma} := \{X \in \textup{sing}^l_{\Sigma}(S)\ | \ \textup{Proposition \ref{superquadratic estimate} holds with }r = \frac{1}{n}, C = n \textup{ and }\kappa > 0\}.
\end{equation*}
Then, Proposition \ref{superquadratic estimate} implies that 
\begin{equation*}
    s : C_{n,l,\Sigma} \ni X \to s(X) \in S_{bad}
\end{equation*}
is locally $2 + \kappa$-H\"older continuous. Since $C_{n,l,\Sigma}$ has parabolic Hausdorff dimension $\leq 2$ due to Proposition \ref{Hausdorff dimension estimate of singcone}, we see that $s(C_{n,l,\Sigma})$ has Hausdorff dimension $\leq \frac{2}{2 + \kappa} < 1$. Taking the union of all $s(C_{n,l,\Sigma})$ for $n,l \in \mathbf{N}$ and $\Sigma$ implies that $S_{bad}$ has Hausdorff dimension $\leq \frac{2}{2 + \kappa}$, in particular $|S_{bad}| = 0$.\\

Since $|S_{bad}| = 0$, by choosing arbitrarily small $s \in S \setminus S_{bad}$, we see that 
\begin{equation*}
    \textup{supp}\mathcal{M} \cap \textup{sing}_{cone}(S) = \emptyset, \ \forall \mathcal{M} \in \mathfrak{F}(M^s),
\end{equation*}
thus proving Theorem \ref{main theorem1 : nongenericity of minimal quadratic cone}.
\end{proof}

\bibliographystyle{alpha}
\bibliography{ref}
\end{document}